\documentclass[a4paper]{amsart}
\usepackage[utf8]{inputenc}
\usepackage[T1]{fontenc}

\usepackage{times}

\usepackage[pagebackref,colorlinks=true,pdfpagemode=none,urlcolor=blue,
linkcolor=blue,citecolor=blue]{hyperref}

\usepackage{amsmath,amsfonts,amssymb,amsthm} 
\usepackage{amsthm, amssymb, amsmath, amsfonts, mathrsfs}

\usepackage{mathrsfs}
\usepackage{MnSymbol}
\usepackage{scalerel} % for scaling the cube

\usepackage{color}
\usepackage{accents}
\newcommand{\ubar}[1]{\underaccent{\bar}{#1}}

\usepackage{tabularx}
\usepackage{array}

\usepackage{bbm}

\definecolor{labelkey}{gray}{.8}
\definecolor{refkey}{gray}{.8}

\definecolor{darkred}{rgb}{0.9,0.1,0.1}
\definecolor{darkgreen}{rgb}{0,0.5,0}
\definecolor{orange}{rgb}{1,0.5,0}

\newcommand{\tnorm}[1]{{\left\vert\kern-0.25ex\left\vert\kern-0.25ex\left\vert #1 
    \right\vert\kern-0.25ex\right\vert\kern-0.25ex\right\vert}}

\newtheorem{theorem}{Theorem}[section]
\newtheorem{lemma}[theorem]{Lemma}
\newtheorem{definition}[theorem]{Definition}
\newtheorem{corollary}[theorem]{Corollary}
\newtheorem{proposition}[theorem]{Proposition}

\newtheorem{example}[theorem]{Example} 
\newtheorem{remark}[theorem]{Remark}

\renewenvironment{proof}[1][Proof]{ {\itshape \noindent {#1.}} }{$\Box$
\medskip}

\numberwithin{equation}{section}
\newcommand{\cal}{\mathcal}

\newcommand{\R}{\mathbb{R}}

\newcommand{\bbP}{\mathbb{P}}
\newcommand{\bbE}{\mathbb{E}}

\newcommand{\F}{\mathcal{F}}

\newcommand{\si}{\sigma}

\newcommand{\Om}{\Omega}
\newcommand{\M}{\mathbf{M}}

\newcommand{\I}{\mathcal{I}}

\newcommand{\eps}{\varepsilon}

\newcommand{\y}{\mathbf{y}}

\begin{document}

\title[Tails of Gaussian Exponential Functionals]
{Tails of Gaussian Exponential Functionals:
Kernel Matching in the Quadratic Regime}

\author{Tomasz Komorowski, Maciej Wi\'sniewolski}

\address[Tomasz Komorowski]{Institute of Mathematics, Polish Academy of Sciences, ul.
Śniadeckich 8, 00-636 Warsaw, Poland, tkomorowski@impan.pl}

\address[Maciej Wiśniewolski]{University
of Warsaw, Institute of Mathematics\\
  Banacha 2, 02-097 Warszawa, Poland \\
 e-mail:  {\tt  wisniewolski@mimuw.edu.pl }}

\begin{abstract}
We study lower tails and high-order negative moments of exponential
functionals of continuous Gaussian fields with nonnegative covariance.
Building on \cite{KomorowskiWisniewolski2026}, we develop a reinforced
kernel-matching procedure that retains the spatial profile of the
Poisson configurations generating the Cameron--Martin shifts.
We identify the sharp quadratic rate through a covariance-energy
minimization and show how the associated equilibrium profile is selected
under the matching-induced Poisson tilt. We also characterize when a
scalar envelope suffices to recover the sharp rate.
On compact metric spaces, under uniform density of the Gaussian RKHS
and a finite-entropy assumption, we obtain an order-\(t\) correction
to the logarithm of the lower-tail probability at level \(e^{-t}\).
The correction is expressed through the relative entropy of the
equilibrium measure with respect to the normalized reference measure
and remains valid for nonconstant equilibrium profiles.
\end{abstract}

\maketitle



\section{Introduction}
\label{sec:introduction}

Let \(X\) be a compact metric space, let \(\sigma\) be a finite,
nonzero measure defined on \( {\cal B}(X)\) - the $\si$-algebra
of   Borel subsets. Let
\(\bar b=(\bar b(x))_{x\in X}\) be a centered, continuous trajectory, real valued Gaussian
field, defined over a probability space $(\Om_{\bar b},{\cal F}_{\bar b},\bbP_{\bar b})$,  with  the covariance kernel
\begin{equation}
  \label{Cov}
C(x,y):=\mathbb E _{\bar b}[\bar b(x)\bar b(y)],\quad x,y\in X.
\end{equation}

The main aim of this paper is to study the behavior of continuous Gaussian fields, with particular emphasis on their asymptotic properties. In our setting, the two fundamental objects are the covariance kernel \(C\) and a finite reference measure \(\sigma\) supported on \(S\). We develop a new approach, called matching kernel method, based on a parametrization in terms of an associated Poisson point process.
We ilustrate our approach by particular results concerning the lower tail and the large negative moments of the
exponential functional
\begin{equation}
\label{eq:introduction-exponential-functional}
E:=\int_Xe^{\bar b(x)}\,\sigma(dx).
\end{equation}
In the last context, our principal objective is not only to estimate these quantities, but
to identify from the covariance kernel which   mechanism
determines their asymptotic behavior.

Exponential functionals of Gaussian processes arise in several areas
of probability and mathematical physics.  The theory is particularly
developed for Brownian motion and related Markov processes; see, for
example, \cite{Yor2001,MatsumotoYor2005} and the references therein.
For general continuous Gaussian processes, bounds for distribution
functions and moments may be obtained from Gaussian concentration,
extreme-value estimates and comparison arguments; see
\cite{AdlerTaylor2007,Lifshits2012,LedouxTalagrand1991} and, for recent
estimates emphasizing fractional Brownian motion,
\cite{LopezMimbelaPerezSuarez2024}.  In finite dimension, sharp left-tail
asymptotics for sums of correlated lognormal variables are governed by
a quadratic optimization problem reflecting the full covariance
matrix \cite{GulisashviliTankov2016}.

Another closely related research direction is Gaussian multiplicative
chaos (GMC).  Since the seminal work of Kahane
\cite{Kahane1985}, the construction and distributional properties of
GMC have been developed extensively; see
\cite{RhodesVargas2014,Shamov2016,Berestycki2017}.  Negative moments
and small deviations of the total mass form an important part of that
theory; see, for instance,
\cite{Gar1,TalarczykWisniewolski2025}.  These results illustrate the
role of covariance structure and spatial averaging in lognormal-scale
lower tails.  The present paper is motivated by a related question for
general continuous nonnegative covariance kernels: can the relevant
mode, its coefficient and its spatial organization be read directly
from a Poissonian representation of \eqref{eq:introduction-exponential-functional}?

In our previous work \cite{KomorowskiWisniewolski2026}, we introduced
the kernel-matching method for this purpose.  Its starting point is a
Poisson--Cameron--Martin identity, that we refer to as the {\em master
  identity}, see \eqref{eq:master-id} below.  If \(\eta_s\) is a Poisson random
measure on $(X,{\cal B}(X))$, defined over a probability space
$(\Om_{\eta},{\cal F}_{\eta},\bbP_{\eta})$, with intensity
\(s\sigma\),   then
the Poisson configuration generates the Cameron--Martin shift
\begin{equation}
  \label{he}
h(x;\eta_s):=\int_XC(x,y)\,\eta_s(dy),\quad x\in X,
\end{equation}
and the quadratic energy functional
\begin{equation}
  \label{qee}
\langle\eta_s,C\eta_s\rangle
:=
\iint_{X\times X}C(x,y)\,\eta_s(dx)\eta_s(dy).
\end{equation}
The identity \eqref{eq:master-id}, referred by us as the {\em master identity},  is our
basic tool in the analysis of the  functional  
\eqref{eq:introduction-exponential-functional}. 
Its  asymptotics  is a result of the interplay between the two
functionals  defined in \eqref{he} and \eqref{qee}.
To understand this phenomenon
  we introduce%, see \eqref{eq:original-matching-kernel-p}, 
	a function \(K:[0,+\infty)\to [0,+\infty)\), called a
{\em Poissonian matching kernel}. 
In \cite{KomorowskiWisniewolski2026}  we were able to translate the   growth of this function
\begin{equation}
  \label{012109-26}
  \log K(u)\sim a(\log u)^2 ,
  \quad\mbox{for some }a>0,\quad \mbox{as}\quad u\to+\infty,
\end{equation}
  into upper bounds bounds for the lower tails of $E$, which in turn
  produced the estimates of the moments as stated below:
\begin{equation}
  \label{022109-26}
\limsup_{t\to\infty}t^{-2}\log\mathbb P_{\bar b}(E\le e^{-t})\le-a,
\qquad
\limsup_{p\to\infty}p^{-2}\log\mathbb E_{\bar b}[E^{-p}]\le\frac1{4a}.
\end{equation}
Here $\mathbb E_{\bar b}$ is the expectation w.r.t. $\mathbb P_{\bar b}$.

The method  developed in \cite{KomorowskiWisniewolski2026}  recovers
in some, rather special cases, sharp coefficients   in \eqref{012109-26} and
\eqref{022109-26}, that cannot be obtained by  a direct application of the Jensen or global
Gaussian estimates. Typically the sharp estimated held in the
situation when a single mode dominates
the behavior of the field $\big(\bar b(x)\big)_{x\in X}$,

The drawback of the original matching construction, that limited the
number of cases when the upper bounds in \eqref{022109-26} are precise, is a 
loss of   information about the spatial structure of the field,
related to our use of a crude bound 
\(
\varphi_0(y):=\sup_{x\in X}C(x,y),
\) in
  estimating    the   random envelope
\begin{equation}
\label{eq:introduction-exact-envelope}
M_s
:=
\sup_{x\in X}\int_XC(x,y)\,\eta_s(dy),
\end{equation} appearing in the definition of  the matching kernel.
 %(see \eqref{eq:original-matching-kernel-p}).

The purpose of the present paper is to make use of  this information and to improve the original method. It
results first in  redefining the matching kernel,  that shall be referred to
as {\em the reinforced kernel}. A precise value of
the coefficient $a$ appearing in \eqref{012109-26} and
\eqref{022109-26}  can be then characterized by some  variational problem. 
More precisely, for a finite positive
measure \(\mu\) on \(S:=\operatorname{supp}\sigma\), introduce the {\em energy functional}
\[
I_C(\mu)
:=
\iint_{S\times S}C(x,y)\,\mu(dx)\mu(dy)
\]
and the upper and lower {\em envelopes}
\[
\bar M_C(\mu)
:=
\sup_{x\in X}\int_SC(x,y)\,\mu(dy),\quad \ubar M_C(\mu)
:=
\inf_{x\in X}\int_SC(x,y)\,\mu(dy).
\]
In the case $\mu=\eta_s$,
the energy \(I_C(\mu)\) rewards configurations of the Poisson cloud
with the strong mutual
covariance, while the envelopes \(\bar M_C(\mu)\)  and \(\ubar
M_C(\mu)\)  control the admissible
size of the Cameron--Martin shift  appearing in the master identity
\eqref{eq:master-id}.
To understand their net effect in
determining the asymptotics of $E$ we introduce
  the   coefficients
\begin{equation}
\label{eq:introduction-reinforced-coefficient}
\bar a^*_C(S)
:=
\frac12
\sup_{\substack{\mu\in\mathcal M_1(S)\\M_C(\mu)>0}}
\frac{I_C(\mu)}{\bar M_C(\mu)^2}\quad\mbox{and}\quad \ubar a^*_C(S)
:=
\frac12
\sup_{\substack{\mu\in\mathcal M_1(S)\\M_C(\mu)>0}}
\frac{I_C(\mu)}{\ubar M_C(\mu)^2}
\end{equation}
where $\mathcal M_1(S)$ denotes the set of Borel probability measures
supported on $S$.

We introduce introduce the notion of minimum-covariance-energy for
  the covariance $C$ and the equilibrium measure 
%\begin{equation}
%\label{eq:gaussian-capacity-coefficient}
%{\rm Cap}_C(S) := \frac1{v_C},
%\end{equation}
%where
\begin{equation}
\label{eq:minimum-covariance-energy}
v_C := \inf_{\mu\in\mathcal M_1(S)}I_C(\mu).
\end{equation}

Our analysis has two parts. We first use Gaussian large deviations
to identify the quadratic lower-tail rate and its equilibrium
profile. We then develop a kernel-matching method that starts from
a pathwise comparison and uses Poisson configurations to
parametrize the Cameron--Martin shifts that govern the lower tail.

So to obtain an exact asymptotics of the tails of $E$ we show the following, see Theorem
\ref{thm:gaussian-capacity-asymptotics}.
\begin{theorem}
  \label{thm011611-26}
  %In addition to the assumptions made in Theorem \ref{thm:reinforced-general-variational-1}, we
	Suppose that $\big(\bar b(x)\big)_{x\in X}$ a continuous trajectory
Gaussian field over a compact metric space $X$ has non-negative
covariance function $C(\cdot,\cdot)$ and $v_C$ defined by \eqref{eq:minimum-covariance-energy} is strictly positive.
%	
%	suppose that
%  \begin{equation}
%\label{eq:minimum-covariance-energy-a}
%v_C := \inf_{\mu\in\mathcal M_1(S)}I_C(\mu)>0.
%\end{equation}
Then,
\begin{equation}
\label{eq:gaussian-capacity-tail-a}
\lim_{t\to\infty}\frac1{t^2}\log\mathbb P(E\le e^{-t})
= -\frac1{2v_c} 
\end{equation}
and
\begin{equation}
\label{eq:gaussian-capacity-negative-moments-a}
\lim_{p\to\infty}\frac1{p^2}\log\mathbb E[E^{-p}]
= \frac{v_C}{2}.
\end{equation}
  \end{theorem}
It is remarkable about the above result that the limit in the
asymptotics  \eqref{eq:gaussian-capacity-tail-a}   depends only on
the support $S$  of measure $\sigma$, appearing in the definition of the functional
$E$, see \eqref{eq:introduction-exponential-functional}  and the
covariance function $C$.

In our second main result, that follows from Corollary
\ref{cor:reinforced-kernel-transfer}  and Theorem
\ref{thm:reinforced-general-variational}, we use these coefficients to
find an upper and lower bounds on the minimum covariance energy. Namely, we have the following.
\begin{theorem}
\label{thm:reinforced-general-variational-1}
Suppose that $\big(\bar b(x)\big)_{x\in X}$ a continuous trajectory
Gaussian field over a compact metric space $X$ has non-negative
covariance function $C(\cdot,\cdot)$. Then,
\begin{align}
\bar a_C^*\le \frac{1}{2v_C} \le \ubar a_C^*.\quad
                                                            \label{eq:reinforced-general-tail-bound-a}
                                                            \end{align}
%  In consequence \begin{align}
%\frac1{2\ubar a^*_C(S)}\le v_C
%\le\frac1{2\bar a^*_C(S)}.
%\label{eq:reinforced-general-moment-bound-b}
%\end{align}
\end{theorem}
These asymptotics  are exact in the case there exists an equilibrium
measure $\mu_*$, with respect to $C$, such that its support
\begin{equation}
  \label{011611-26}
  {\rm
    supp}\,\mu_*={\rm supp}\,\sigma.
\end{equation}
More precisely, $\mu_*$ is 
an {\em equilibrium measure},  with respect to the covariance function $C$
(see Definition \ref{em}),
if there exists $v>0$ such that
\begin{equation}
  \label{eq:constant-averaged-covariance1}
  \begin{split}
&\int_XC(x,y)\, \mu_* (dy)
\equiv v,
\qquad x\in {\rm supp}\,\mu_*\quad\mbox{and}\\
&
\int_XC(x,y)\, \mu_* (dy)
\ge v ,
\qquad x\in X.
\end{split}
\end{equation}
We have shown %in Corollary \ref{cor031511-26}
 that, if
\eqref{011611-26} is in force, then
\begin{equation}
  \label{021611-26}
  \bar a_C^*=\ubar a_C^*.
\end{equation}

%\tk{\em ***************************T.K. Comment: *****************\\
%  Maybe we should introduce the notion of capacity for
%  the covariance $C$ and the equilibrium measure 
%  here?
%\begin{equation}
%\label{eq:gaussian-capacity-coefficient}
%{\rm Cap}_C(S) := \frac1{v_C},
%\end{equation}
%where
%\begin{equation}
%\label{eq:minimum-covariance-energy}
%v_C := \inf_{\mu\in\mathcal M_1(S)}I_C(\mu).
%\end{equation}
%We can treat them Theorem \ref{thm:reinforced-general-variational-1}
%as a statement about the estimates of the capacity in terms of $\ubar
%a_C^*$ and $\bar a_C^*$. Then, I would suggest to formulate Theorem
%\ref{thm011611-26} as the first result...In the case \eqref{011611-26}
%holds these bounds would be sharp...\\
%***************************End of Comment: *****************}

%\subsection*{Context}  
In \eqref{eq:gaussian-capacity-tail-a} we identified the asymptotic problem at the leading quadratic
scale for exponentials of non-negatively correlated, continuous Gaussian fields $(\bar
b(x))_{x\in X}$ over a compact space. In finite dimensions, the corresponding problem for
sums of correlated lognormal random variables is governed by a
quadratic optimization of covariance energy over the probability
simplex; see \cite{GulisashviliTankov2016}. Sharp asymptotic results for the upper tails of exponential
integrals of smooth Gaussian random fields were obtained in
\cite{Liu2012,LiuXu2012}. Related asymptotic bounds and approximations
for the density of the logarithm of such integrals were developed in
\cite{LiuXu2013}. These works concern primarily the high-excursion
regime, whereas Theorem~\ref{thm:gaussian-capacity-asymptotics}
addresses the lower tail at zero under compactness and full-support
assumptions through the RKHS capacity problem.
To the best of our knowledge,
the resulting asymptotic formula for a general Gaussian exponential
functional under the present compactness and full-support assumptions
has not previously been stated in this form.

The Poisson parametrization allows us to introduce a Gibbs measure
on the configurations of an auxiliary Poisson point process. Its
partition function, denoted by \(Z^{\mathrm{cap}}\), enters the analysis
of the Laplace transforms of \(E^{*}\) and \(E\). Even when a
large-deviation analysis determines the leading logarithmic asymptotics
of \(Z^{\mathrm{cap}}\), a further question concerns the tilted law:
which Poisson configurations account for the dominant contribution
to the partition function?

A closely related question arises in the hierarchical Liouville model
of Hofstetter and Zeitouni~\cite{HofstetterZeitouni2026}, who connect
Laplace asymptotics for a multiplicative chaos mass to the behavior
of the underlying branching random walk under the corresponding
exponential tilt. In a hard-wall setting, Fels, Hartung, and
Louidor~\cite{FelsHartungLouidorI,FelsHartungLouidorII} identify the
repulsion profile of a tree Gaussian free field conditioned to be
positive at the leaves and describe the asymptotic law of the
conditioned field. Dembo and Subag~\cite{DemboSubag2026} study
observables under disordered Gibbs measures by relating their
behavior to Gaussian conditional laws.

The Poisson representation makes it possible to study the configurations
that contribute to \(Z^{\mathrm{cap}}\). Our main methodological
contribution is a kernel matching argument that identifies the typical
behavior of these configurations under the Gibbs measure and quantifies
their contribution to the partition function. This yields both a
concentration theorem for the tilted Poisson process and an asymptotic
expansion of \(Z^{\mathrm{cap}}\). The concentration theorem explains
how the dominant contribution is realized at the level of the point
process, while the expansion leads to the Laplace asymptotics of
\(E^{*}\) and \(E\).

The equilibrium profile identified by kernel matching guides the
derivation of a two-term asymptotic expansion for the upper tail of
\(E^{-1}\). The expansion follows from a Cameron--Martin shift along
this profile and an entropy calculation on its contact set. To the
best of our knowledge, this expansion is new in the compact-space
setting considered here.
 
Let \(\widehat\sigma:=\sigma/\sigma(S)\). For probability measures
\(\mu\) and \(\rho\) on \(S\), write \(D(\mu\Vert\rho)\) for the
relative entropy of \(\mu\) with respect to \(\rho\), defined by
\[
D(\mu\Vert\rho):=
\begin{cases}
\displaystyle\int_S r\log r\,d\rho,
& \mu\ll\rho,\quad r=\dfrac{d\mu}{d\rho},\\[2mm]
+\infty, & \text{otherwise},
\end{cases}
\]
with the convention \(0\log 0=0\).

\begin{theorem}
\label{thm:refined-compact-space-tail}
Assume \(0<v_C<\infty\).
Let \(S\) be compact metric and let \(\bar b\) have continuous
sample paths. Suppose that
\[
\overline{\mathcal H_C}^{\,\|\cdot\|_\infty}=C(S),
\qquad
D(\mu_*\Vert\widehat\sigma)<\infty,
\qquad
\widehat\sigma:=\frac{\sigma}{\sigma(S)}.
\]
Then, as \(t\to\infty\),
\begin{equation}
\label{eq:refined-compact-space-tail}
\log\mathbb P(E\le e^{-t})
=
-\frac{1}{2v_C}t^2+t\Lambda+o(t),
\qquad
\Lambda:=
\frac1{v_C}
\left[D(\mu_*\Vert\widehat\sigma)-\log\sigma(S)\right].
\end{equation}
\end{theorem}

\section{Kernel-matching method}
\label{sec:original-matching-recalled}

\subsection{Upper and lower matching kernels}
\label{sec:scalar-reinforced-matching}

The starting point of the matching method is the following identity cf
\eqref{he}, \eqref{qee}.
\begin{proposition}[Master identity, see Proposition 3.1, \cite{KomorowskiWisniewolski2026}]
\label{prop:master-id}
For every \(s\ge0\),
\begin{equation}
\label{eq:master-id}
e^{-s\sigma(X)}
=
\mathbb E_{\eta_s}\mathbb E_{\bar b}
\left[
\exp\left\{
\frac12\langle\eta_s,C\eta_s\rangle
-
s\int_Xe^{\bar b(x)+h(x;\eta_s)}\,\sigma(dx)
\right\}
\right].
\end{equation}
Here $\mathbb E_{\eta_s}$ is the expectation w.r.t. measure $\mathbb P_{\eta_s}$.
\end{proposition}
Define   the upper and lower random envelopes
\begin{equation}
\label{eq:exact-random-envelope-preview}
\begin{split}
  &\bar M_s
:=
\sup_{x\in X}h(x;\eta_s)
=
\sup_{x\in X}\int_XC(x,y)\,\eta_s(dy),\\
&\ubar{ M}_s
:=
\inf_{x\in X}h(x;\eta_s)
=
\sup_{x\in X}\int_XC(x,y)\,\eta_s(dy)
\end{split}
\end{equation}
Using random envelopes \(\bar M_s\) and \(\ubar M_s\) we   introduce the notion of a  reinforced
kernel defined as follows
\begin{equation}
\label{eq:scalar-reinforced-kernel}
\begin{split}
&    \bar K^{\mathrm{rein}}(u;\psi)
:=
\int_0^\infty
\psi(s)\,
\mathbb E_{\eta_s}\left[
\exp\left\{
\frac12\langle\eta_s,C\eta_s\rangle
\right\}
\mathbf 1_{\{se^{\bar M_s}<u\}}
\right]ds,\\
&    \ubar K^{\mathrm{rein}}(u;\psi)
:=
\int_0^\infty
\psi(s)\,
\mathbb E_{\eta_s}\left[
\exp\left\{
\frac12\langle\eta_s,C\eta_s\rangle
\right\}
\mathbf 1_{\{se^{\ubar M_s}<u\}}
\right]ds
\qquad u\ge0.
\end{split}
\end{equation}
Here
\(\psi:[0,\infty)\to[0,\infty)\) is a nonnegative measurable
function. The following analogue of \cite[Theorem 3.4]{KomorowskiWisniewolski2026}
  holds.
\begin{proposition}
\label{prop:scalar-reinforced-reduction}
For every nonnegative measurable function
\(\psi:[0,+\infty)\to[0,+\infty)\), we have
\begin{equation}
\label{eq:scalar-reinforced-reduction}
\begin{split}
  &\int_0^\infty e^{-s\sigma(X)}\psi(s)\,ds
\ge
\mathbb E_{\bar b}\left[
E\int_0^\infty
e^{-uE}\bar K^{\mathrm{rein}}(u;\psi)\,du
\right]\quad\mbox{and}\\
&\int_0^\infty e^{-s\sigma(X)}\psi(s)\,ds
\le
\mathbb E_{\bar b}\left[
E\int_0^\infty
e^{-uE}\ubar K^{\mathrm{rein}}(u;\psi)\,du
\right].
\end{split}
\end{equation}
\end{proposition}

\begin{corollary}
\label{cor:reinforced-kernel-transfer}
Suppose that
\[
A_\psi
:=
\int_0^\infty e^{-s\sigma(X)}\psi(s)\,ds
<\infty
\]
and that, for some \(\bar a>0\),
\begin{equation}
\label{eq:reinforced-kernel-growth-transfer}
\log \bar K^{\mathrm{rein}}(u;\psi)
=
\bar a(\log u)^2+o\bigl((\log u)^2\bigr),
\qquad \mbox{as}\quad u\to\infty.
\end{equation}
Then
\begin{equation}
\label{eq:reinforced-left-tail-transfer}
\limsup_{t\to\infty}
\frac1{t^2}\log\mathbb P_{\bar b}(E\le e^{-t})
\le-\bar a
\end{equation}
and
\begin{equation}
\label{eq:reinforced-moment-transfer}
\limsup_{p\to\infty}
\frac1{p^2}\log\mathbb E_{\bar b}[E^{-p}]
\le\frac1{4\bar a}.
\end{equation}
Furthermore, if \begin{equation}
\label{eq:reinforced-kernel-growth-transfer-a}
\log \ubar K^{\mathrm{rein}}(u;\psi)
=
\ubar a(\log u)^2+o\bigl((\log u)^2\bigr),
\qquad \mbox{as}\quad u\to\infty
\end{equation}
for some $\ubar a>0$,
then
\begin{equation}
\label{eq:reinforced-left-tail-transfer-a}
\liminf_{t\to\infty}
\frac1{t^2}\log\mathbb P_{\bar b}(E\le e^{-t})
\ge-\ubar a
\end{equation}
and
\begin{equation}
\label{eq:reinforced-moment-transfer-a}
\liminf_{p\to\infty}
\frac1{p^2}\log\mathbb E_{\bar b}[E^{-p}]
\ge\frac1{4\ubar a}.
\end{equation}
\end{corollary}

\section{Variational principle}
\label{sec:quadratic-variational-theory}

In the present section we formulate a variational principle governing
the   growth of
the   reinforced kernel   as in
\eqref{eq:reinforced-kernel-growth-transfer}. We call it the
quadratic regime of growth of the   reinforced kernel.  The central quantity measures the largest
quadratic Poisson energy compatible with a prescribed value of the exact
random envelope.  
In addition, we   determine the leading  coefficient $a$ in \eqref{eq:reinforced-kernel-growth-transfer}.

Recall that, \(X\) is a compact metric space, \(\sigma\) is a
finite nonzero Borel measure on \(X\), \(S:=\operatorname{supp}\sigma\),
and \(C:X\times X\to[0,\infty)\) is continuous, symmetric and positive
semidefinite. Let \(\mathcal M_+(S)\) and \(\mathcal M_1(S)\) denote the
finite positive Borel measures and the Borel probability measures on
\(S\), respectively.

\subsection{Variational coefficients}
\label{sec:reinforced-variational-characterization}

For \(\mu\in\mathcal M_+(S)\), define
\begin{align}
U^\mu(x)&:=\int_SC(x,y)\,\mu(dy),\qquad x\in X,
\label{eq:reinforced-general-potential}\\
I_C(\mu)&:=\iint_{S\times S}C(x,y)\,\mu(dx)\mu(dy),
\label{eq:reinforced-general-energy}\\
\bar M_C(\mu)&:=\sup_{x\in S}U^\mu(x),\quad \ubar M_C(\mu):=\inf_{x\in S}U^\mu(x).
\label{eq:reinforced-general-envelope}
\end{align}
Recall that $S$ is the support of the intensity measure $\si$.
Suppose that $\mu\in\mathcal M_+(S)$ and $\bar M_C(\mu)>0$. Let
\begin{equation}
  \label{acm}
\bar a_C(\mu):= 
\frac{I_C(\mu)}{2\bar M_C(\mu)^2},\quad \ubar a_C(\mu):= 
\frac{I_C(\mu)}{2\ubar M_C(\mu)^2}.
\end{equation}
Obviously
$I_C(\mu)\le \mu(S)\bar M_C(\mu)$. Therefore,
\(\bar M_C(\mu)=0\) implies that
$I_C(\mu)=0$. In this case, we adopt the convention $\bar a_C(\mu)
=0$.  For the same reason we let $\ubar a_C(\mu):= 0$, if $\ubar M_C(\mu)=0$. Let
\begin{equation}
  \label{eq:reinforced-variational-coefficient}
\bar a_C^*(S):= 
\sup_{ \mu\in\mathcal M_+(S) }
\bar a_C(\mu),\quad \ubar a_C^*(S):= 
\sup_{ \mu\in\mathcal M_+(S) }
\ubar a_C(\mu).
\end{equation}
Since \(I_C(r\mu)=r^2I_C(\mu)\) and \(\bar M_C(r\mu)=r\bar M_C(\mu)\), we have
\begin{equation}
\label{eq:reinforced-variational-coefficient-normalized}
\bar a_C^*
= \sup_{\mu\in\mathcal M_1(S)}
\bar a_C(\mu) .
\end{equation}
Likewise
\begin{equation}
\label{eq:reinforced-variational-coefficient-normalized-a}
\ubar a_C^*
= \sup_{\mu\in\mathcal M_1(S)}
\ubar a_C(\mu) .
\end{equation}
Using this notation we can write, cf \eqref{qee} and \eqref{eq:exact-random-envelope-preview}
\begin{equation}
  \label{Ms}
\bar M_s=\bar M_C(\eta_s),\qquad \ubar M_s=\ubar M_C(\eta_s),\qquad
\langle\eta_s,C\eta_s\rangle=I_C(\eta_s).
\end{equation}
For \(\psi=\mathbf 1_{[1,2]}\), we shall write
\begin{equation}
\label{eq:reinforced-general-kernel}
\begin{split}
 & \bar K^{\mathrm{rein}}(u)
:=
\bar K^{\mathrm{rein}}(u;\mathbf 1_{[1,2]})
=
\int_1^2\mathbb E_{\eta_s}\left[
\exp\left\{\frac12\langle\eta_s,C\eta_s\rangle\right\}
\mathbf 1_{\{se^{\bar M_s}<u\}}
\right]ds\quad \mbox{and}\\
&
\ubar K^{\mathrm{rein}}(u)
:=
\ubar K^{\mathrm{rein}}(u;\mathbf 1_{[1,2]})
=
\int_1^2\mathbb E_{\eta_s}\left[
\exp\left\{\frac12\langle\eta_s,C\eta_s\rangle\right\}
\mathbf 1_{\{se^{\ubar M_s}<u\}}
\right]ds.
\end{split}
\end{equation}

\begin{theorem}
\label{thm:reinforced-general-variational}
If \(0<\bar a_C^*(S)<\infty\), then
\begin{equation}
\label{eq:reinforced-general-kernel-growth}
\lim_{u\to\infty}
\frac{\log \bar K^{\mathrm{rein}}(u)}{(\log u)^2}=\bar a_C^*(S).
\end{equation}
Furthermore, if \(0<\ubar a_C^*(S)<\infty\), then
\begin{equation}
\label{eq:reinforced-general-kernel-growth-a}
\lim_{u\to\infty}
\frac{\log \ubar K^{\mathrm{rein}}(u)}{(\log u)^2}=\ubar a_C^*(S).
\end{equation}
\end{theorem}

\begin{corollary}
  \label{cor010611-26}
Under the assumptions of Theorem \ref{thm:reinforced-general-variational} we have
\begin{align}
\limsup_{t\to\infty}\frac1{t^2}\log\mathbb P_{\bar b}(E\le e^{-t})
&\le-\bar a_C^*(S),
\label{eq:reinforced-general-tail-bound}\\
\limsup_{p\to\infty}\frac1{p^2}\log\mathbb E_{\bar b}[E^{-p}]
&\le\frac1{4\bar a_C^*(S)}
\label{eq:reinforced-general-moment-bound}
\end{align}
and
\begin{align}
\liminf_{t\to\infty}\frac1{t^2}\log\mathbb P_{\bar b}(E\le e^{-t})
&\ge-\ubar a_C^*(S),
\label{eq:reinforced-general-tail-bound}\\
\liminf_{p\to\infty}\frac1{p^2}\log\mathbb E_{\bar b}[E^{-p}]
&\ge\frac1{4\ubar a_C^*(S)}
\label{eq:reinforced-general-moment-bound-a}
\end{align}
\end{corollary}
\proof
Recall  that 
\(
E=\int_Xe^{\bar b(x)}\,\sigma(dx),
\)
where \(\bar b\) is a centered Gaussian field with covariance \(C\)
and a.s.\ continuous paths. Then, the conclusion of the corollary
follows from Theorem \ref{thm:reinforced-general-variational}  and Corollary
\ref{cor:reinforced-kernel-transfer}.
\qed

\begin{remark}
\label{rem:reinforced-general-optimizer}
In what follows we  explain the variational formulas stated in Theorem
\ref{thm:reinforced-general-variational} using  the following
heuristics. To fix the ideas we focus our attention on asymptotics
\eqref{eq:reinforced-general-kernel-growth}. The explanations in the
case of \eqref{eq:reinforced-general-kernel-growth-a}  are analogous. Suppose
that a Poisson configuration has total mass \(n\) and empirical
distribution close to \(\nu\in\mathcal M_1(S)\), in the sense that
\(
\bar\eta_s:=\frac{\eta_s}{\eta_s(X)}
\)
is close to \(\nu\) in the weak topology. Then, the argument used in
the proof of Theorem \ref{thm:reinforced-general-variational} allows
us to write
\[
\frac12\langle\eta_s,C\eta_s\rangle
=
\frac{n^2}{2}
I_C\left(\frac{\eta_s}{n}\right)
\approx
\frac{n^2}{2}I_C(\nu)
\]
and
\[
\bar M_s
=
n\bar M_C\left(\frac{\eta_s}{n}\right)
\approx
n\bar M_C(\nu).
\]
% Here the notation \(\approx\) indicates equality up to errors that
% are negligible on the \(n^2\)-scale relevant to the logarithmic
% asymptotics.

The kernel constraint \(se^{\bar M_s}<u\) appearing in
\eqref{eq:reinforced-general-kernel}  then requires that approximately
\(
n\bar M_C(\nu)<\log(u/s).
\)
Configurations giving the largest quadratic contribution lie near
the boundary of this constraint, for which
\begin{equation}
  \label{n-MC}
n\sim\frac{\log u}{\bar M_C(\bar\eta_s)},
\qquad \mbox{as }u\to\infty,
\end{equation}
uniformly for \(s\) in a fixed compact subset of \((0,\infty)\).
From \eqref{eq:reinforced-general-kernel}, for $n$
as in \eqref{n-MC}, we get therefore
\[
\exp\left\{
\frac{n^2}{2}
I_C(\bar\eta_s)
\right\}\approx \exp\left\{
\bar a_C(\bar\eta_s)
(\log u)^2
+
o\bigl((\log u)^2\bigr)
\right\}.
\]

Therefore, when \(\nu_*\in{\cal M}_1(S)\), is such that 
$\bar a_C(\nu_*)\approx \bar a_C^*(S)$. The contribution of 
the respective
Poisson configuration \(
\bar\eta^\star_s 
\approx\nu_*)
\) is expected to be dominant.
This explains the asymptotics in \eqref{eq:reinforced-general-kernel-growth}.
\end{remark}

\begin{remark}
  Suppose that there exist  \(\lambda\in {\cal M}_1(X)\)
and a constant \(\kappa>0\) such that
\begin{equation}
\label{eq:positive-averaged-potential}
\ubar M_C(\lambda) 
\ge\kappa,\quad \mbox{(resp. $\bar M_C(\lambda) 
\ge\kappa$)}.
\end{equation}
Then
\begin{equation}
  \label{012910-26}
0<\ubar a_C^*(S)
\le
\frac{\|C\|_\infty}{2\kappa^2}
<
\infty\quad \mbox{(resp. $0<\bar a_C^*(S)
\le
\frac{\|C\|_\infty}{2\kappa^2}
<
\infty$)}.
\end{equation}
  \end{remark}

\subsubsection{Some generalization}
\label{sec:quadratic-regime-criterion}

 We have 
shown that
if  \(\bar a_C^*(S)\in(0,+\infty) \) (resp.  \(\ubar
a_C^*(S)\in(0,+\infty) \)), then the upper (resp. lower) matching kernel has quadratic growth
with coefficient \(\bar a_C^*(S)\)  (resp. \(\ubar
a_C^*(S)\)).  This result can be extended in the following sense.
\begin{theorem}
\label{thm:reinforced-quadratic-regime-criterion}
If \(\bar a_C^*(S)=\infty\) (resp. \(\ubar a_C^*(S)=\infty\)), then
\begin{equation}
\label{eq:superquadratic-reinforced-kernel}
\lim_{u\to\infty}
\frac{\log \bar K^{\mathrm{rein}}(u)}{(\log u)^2}
=
\infty,\quad (\mbox{resp. }\lim_{u\to\infty}
\frac{\log \ubar K^{\mathrm{rein}}(u)}{(\log u)^2}
=
\infty).
\end{equation}
\end{theorem}

% \begin{remark}
% \label{rem:quadratic-regime-interpretation}
% The theorem suggests the following order of analysis. One first
% determines whether \(a_C\) is finite. In the quadratic case
% \(0<a_C<\infty\), one then compares \(a_C\) with
% \(a_C^{\mathrm{add}}\): equality means that original matching retains
% the leading quadratic coefficient, whereas strict inequality shows
% that scalar reinforcement is necessary at leading order.

% If \(a_C=\infty\), the global envelope
% \[
% M_s=\sup_{x\in X}h(x;\eta_s)
% \]
% does not produce a finite quadratic kernel coefficient. This motivates
% a profile-sensitive, localized or multiscale reinforcement. These
% conclusions classify the matching kernels; sharp asymptotics for the
% Gaussian functional additionally require corresponding lower bounds.
% \end{remark}

\begin{remark}
Suppose that  there exists a sequence \((y_n)\subset S\) such that
\(
\sup_{x\in X}C(x,y_n)>0\),
$n\ge1$,
and
\begin{equation}
\label{eq:dirac-superquadratic-criterion}
\lim_{n\to+\infty}\frac{C(y_n,y_n)}
{\bigl(\sup_{x\in X}C(x,y_n)\bigr)^2}
=\infty.
\end{equation}
Then,   $\bar
a_C^*(S)\ge \bar
a_C(\delta_{y_n}) $, where the right hand side tends to $\infty$, by \eqref{eq:dirac-superquadratic-criterion}
and the definition   of $ \bar
a_C(\delta_{y_n})$.
As a result we have
$
  \bar a_C^*(S)=\infty.
 $
\end{remark}

\section{Some examples}
\label{sec:sharpness-strict-improvement}

We now give several examples of the fields for which the results
proved in the foregoing are applicable.

\subsection{Equilibrium measures for the covariance function}
\label{sec4.1}
\begin{definition}[Equilibrium measure]
  \label{em}
  We say
that a probability measure \(\nu\) is an {\em equilibrium measure} for the
covariance function $C(\cdot,\cdot)$ if, for some \(v>0\),
\[
U^\nu(x)\ge v,\qquad x\in X,
\]
with equality holding for every \(x\in\operatorname{supp}\nu\),
cf. \eqref{eq:reinforced-general-potential}.
\end{definition}

From Definition \ref{em} it follows that the
covariance potential corresponding to an equilibrium measure is
constant on the  support of the measure and attains its global
maximum there.
This terminology refers specifically to the present
variational problem.
\begin{example}
Suppose that $\nu\in{\cal M}_1(X)$ with $S$ its topological support. Let
$a\in C(X)$ be non-negative, supported on $S$
 with $\int_Xa d\nu=1$.
Let $(\varphi_n)_{n\geq 1}$ be a sequence of functions
in $C(X)$ such that
\begin{equation}\label{eq:weighted-orthogonality}
\int_X \varphi_na\,d\nu=0,
\qquad n\geq 1.
\end{equation}
Suppose that $(\alpha_n)_{n\geq 1}$ is a sequence
of nonnegative numbers satisfying
\begin{equation}\label{eq:summability-kernel}
\sum_{n=1}^\infty
\alpha_n\|\varphi_n\|_\infty^2<+\infty.
\end{equation}
Define
\[
G(x,y):=\sum_{n=1}^\infty
\alpha_n\varphi_n(x)\varphi_n(y),\quad x,y\in X.
\]
For any constant
\[
v>\sum_{n=1}^\infty
\alpha_n\|\varphi_n\|_\infty^2,
\]
let
\begin{equation}\label{eq:kernel-F}
C(x,y):=v+G(x,y),\qquad x,y\in X.
\end{equation}
Then   $C$ is continuous, symmetric, strictly positive
and positive semi-definite and  measure $a(y)\nu(dy)$ is an
equilibrium measure for $C(\cdot,\cdot)$.
  \end{example}

  Suppose that $S={\rm supp}\,\sigma$ and
  \begin{equation}
    \label{hs}
    \widehat\sigma(dx):= \frac{\sigma(dx)}{\sigma(S)}
  \end{equation}
  is
an equilibrium measure as defined above. Then, cf. \eqref{eq:reinforced-general-envelope},
\begin{equation}
  \label{eq:constant-averaged-covariance}
U^{\widehat\sigma}(x)\equiv v,\quad x\in S
\quad\mbox{and}\quad
\ubar M_C(\widehat\sigma)=\bar M_C(\widehat\sigma)=v.
\end{equation}
\begin{theorem}
  \label{thm:common-mode-sharpness}
  If $\widehat\sigma$ is
an equilibrium measure for the
covariance function $C(\cdot,\cdot)$, then
\begin{equation}
  \label{011511-26}
a_C^\star(S):=\bar a_C^\star(S)=\ubar a_C^\star(S)=\frac1{2v},\quad\mbox{where}
\end{equation}
$S={\rm supp}\,\sigma$.
In addition, \(\widehat\sigma\) is an optimizer of the  variational
problems formulated in \eqref{eq:reinforced-variational-coefficient}. 
\end{theorem}
As an immediate corollary of Theorem \ref{thm:common-mode-sharpness}
and Corollary \ref{cor010611-26}
we conclude the following.
\begin{corollary}
  Suppose that $E$ is the random variable defined  in
  \eqref{eq:introduction-exponential-functional}, with $\sigma$
  corresponding to the equilibrium measure $\widehat\sigma$  for the
  covariance $C(\cdot,\dot)$ of the Gaussian process. Then,
\begin{align}
\lim_{t\to\infty}
\frac1{t^2}\log\mathbb P(E\le e^{-t})
&=-\frac1{2v},
\label{eq:common-mode-tail-sharpness}\\
\lim_{p\to\infty}
\frac1{p^2}\log\mathbb E[E^{-p}]
&=\frac v2.
\label{eq:common-mode-moment-sharpness}
\end{align}
\end{corollary}

\begin{remark}
  It turns out, see Proposition \ref{prop:rkhs-capacity-identity}
  below, that given a closed subset $S\subset X$ there exists an
  equilibrium probability measure $\hat\sigma$. The measure minimizes
  the energy functional ${\cal M}_1(S)\ni \mu \mapsto
  I(\mu)\in[0,+\infty)$. From Corollary \ref{cor011511-26} it follows
  that if $S={\rm supp}\, \hat\sigma$, then $ \bar a_C^\star(S)=\ubar
  a_C^\star(S)$ and the asymptotics formulated in Corollary
  \ref{cor010611-26} are then exact.
  \end{remark}

\begin{example}
\label{ex:exponential-kernel-equilibrium}
Let
\[
X=[0,1],
\qquad
C(x,y)=e^{-|x-y|},
\]
and take
\(
\sigma(dx)=dx+\delta_0(dx)+\delta_1(dx).
\)
Then
\(
\widehat\sigma
=
\frac13\bigl(dx+\delta_0+\delta_1\bigr).
\)
Consequently,
\begin{align*}
U^{\widehat\sigma}(x)
=
\frac13\left(
\int_0^1e^{-|x-y|}\,dy
+e^{-x}+e^{-(1-x)}
\right) =\frac23.
\end{align*}
Thus \(\widehat\sigma\) is an equilibrium measure for the
cavariance function with \(v=2/3\). Theorem~
\ref{thm:common-mode-sharpness} therefore gives
\(
a_C^\star=\frac34.
\)
For
\[
E
=
\int_0^1e^{\bar b(x)}\,dx
+
e^{\bar b(0)}
+
e^{\bar b(1)},
\]
we have
\[
\lim_{t\to\infty}
\frac1{t^2}\log\mathbb P(E\le e^{-t})
=
-\frac34
\]
and
\[
\lim_{p\to\infty}
\frac1{p^2}\log\mathbb E[E^{-p}]
=
\frac13.
\]
\end{example}

\subsection{Equicorrelated random variables}
\label{sec:equicorrelated-reinforcement}

Let \(m\ge2\) be an integer, \(0\le\rho<1\), and let
\[
b_i=\sqrt{\rho}\,Z_0+\sqrt{1-\rho}\,Z_i,
\qquad i=1,\ldots,m,
\]
where \(Z_0,Z_1,\ldots,Z_m\) are independent, standard Gaussian
variables. Set
\begin{equation}
\label{eq:equicorrelated-functional}
E_m:=\sum_{i=1}^me^{b_i}
\end{equation}
and
\begin{equation}
\label{eq:equicorrelated-vm}
v_m:=\rho+\frac{1-\rho}{m}
=\frac{1+\rho(m-1)}{m}.
\end{equation}
The covariance matrix is
\(
C_{ij}=\rho+(1-\rho)\delta_{i,j},
\)
where $\delta_{i,j}$ is the Kronecker symbol.
We identify \(C\) with a kernel on \(X=\{1,\ldots,m\}\), equipped
with counting measure. In this case
\(
\eta_s=\sum_{i=1}^mN_i(s)\delta_i,
\)
where \(N_1(s),\ldots,N_m(s)\) are independent
\(\operatorname{Poisson}(s)\) random variables.

We first compute the two variational coefficients.

\begin{lemma}
\label{lem:equicorrelated-variational-coefficients}
For the equicorrelated kernel,
\begin{equation}
\label{eq:equicorrelated-reinforced-coefficient}
a_C^\star :=\bar a_C^\star =\ubar a_C^\star =\frac1{2v_m}.
\end{equation}
\end{lemma}

From Lemma \ref{lem:equicorrelated-variational-coefficients}, Theorem \ref{thm:reinforced-general-variational}
and Corollary \ref{cor010611-26}
we conclude the following.
\begin{corollary}
\label{thm:equicorrelated-reinforced-sharpness}
Let \(\bar K_m^{\mathrm{rein}}\), \(\ubar K_m^{\mathrm{rein}}\)   be
the matching  kernels defined by \eqref{eq:reinforced-general-kernel}
in the case of the equi-correlated random variables. Then
\begin{align}
\lim_{u\to\infty}
\frac{\log \bar K_m^{\mathrm{rein}}(u)}{(\log u)^2}=
\lim_{u\to\infty}
\frac{\log \ubar K_m^{\mathrm{rein}}(u)}{(\log u)^2}=\frac1{2v_m},
\label{eq:equicorrelated-reinforced-growth}.
\end{align}
Moreover,
\begin{align}
\lim_{t\to\infty}
\frac1{t^2}\log\mathbb P(E_m\le e^{-t})
&=-\frac1{2v_m},
\label{eq:equicorrelated-tail-exact}\\
\lim_{p\to\infty}
\frac1{p^2}\log\mathbb E[E_m^{-p}]
&=\frac{v_m}{2}.
\label{eq:reinforced-negative-moment-exact}
\end{align}
\end{corollary}

\begin{remark}
\label{rem:reinforcement-novelty}
The exact asymptotics
\eqref{eq:equicorrelated-tail-exact} and
\eqref{eq:reinforced-negative-moment-exact} agree with the known
left-tail theory for finite sums of correlated lognormal variables;
see, for instance, \cite{GulisashviliTankov2016}.
\end{remark}

\subsection{Stationary Gaussian fields on compact groups}
\label{sec:compact-group-reinforcement}

  Let
\(G\) be a compact, metrizable group with the normalized Haar measure
\(\gamma\), so that \(\gamma(G)=1\), and suppose
\begin{equation}
\label{eq:compact-group-stationary-kernel}
C(x,y)=c(x^{-1}y)=c(y^{-1}x),
\qquad x,y\in G,
\end{equation}
where \(c:G\to[0,\infty)\) is continuous, non-negative  definite and
nonconstant.  From
\eqref{eq:compact-group-stationary-kernel} we get
\(c(z^{-1})=c(z)\). Let
\begin{equation}
\label{eq:compact-group-c0-v}
c_0:=c(e),
\qquad
v:=\int_Gc(z)\,\gamma(dz).
\end{equation}
Positive definiteness implies
\begin{equation}
  \label{030611-26}
0\le c(z)\le c(e)=c_0,
\qquad z\in G.
\end{equation}
This in turn implies that the \(2\times2\) matrix associated with the points \(e\) and
\(z\),
\[
C(z):=\begin{pmatrix}
c(e)&c(z)\\
c(z^{-1})&c(e)
\end{pmatrix},
\]
is positive and semi-definite.

Since $c$ is non-constant, \eqref{030611-26} implies that
\(c_0>0\). The  Haar measure has full support, therefore
\[
v:=\int_Gc(z)\,\gamma(dz)>0.
\]
Additionally, we have
\(
0<v<c_0.
\)

Let \(\bar b=(\bar b(x))_{x\in G}\) be a centered, continuous
trajectory Gaussian
field with covariance \(C\), and define
\begin{equation}
\label{eq:compact-group-functional}
E_G:=\int_Ge^{\bar b(x)}\,\gamma(dx).
\end{equation}

\begin{lemma}
\label{lem:compact-group-variational}
For the stationary kernel \eqref{eq:compact-group-stationary-kernel}
we have
\begin{equation}
\label{eq:compact-group-coefficients}
a_C^*(S)=\bar a_C^*(S)=\ubar a_C^*(S)=\frac1{2v}.
\end{equation}
The  supremum is attained on  every positive multiple of
Haar measure.
\end{lemma}

Defining \(\bar K_G^{\mathrm{rein}}\) and \(\ubar K_G^{\mathrm{add}}\)
using \eqref{eq:reinforced-general-kernel} we conclude the following.
\begin{corollary}
\label{thm:compact-group-reinforced-sharpness}
We have
\begin{align}
\lim_{u\to\infty}
\frac{\log \bar K_G^{\mathrm{rein}}(u)}{(\log u)^2}
=\lim_{u\to\infty}
\frac{\log \ubar K_G^{\mathrm{rein}}(u)}{(\log u)^2}=\frac1{2v}.
  \label{eq:compact-group-reinforced-growth}
\end{align}
Moreover,
\begin{align}
\lim_{t\to\infty}
\frac1{t^2}\log\mathbb P(E_G\le e^{-t})
&=-\frac1{2v},
\label{eq:compact-group-tail-exact}\\
\lim_{p\to\infty}
\frac1{p^2}\log\mathbb E[E_G^{-p}]
&=\frac v2.
\label{eq:compact-group-moment-exact}
\end{align}
Thus reinforced matching is sharp, while original matching is
strictly non-sharp whenever \(c\) is nonconstant.
\end{corollary}

The compact group result becomes quite explicit in the case of the
one-dimensional torus.

\begin{example}[The case of stationary Gaussian fields on a torus]
\label{ex:circle-reinforcement}
Let
\(
G=\mathbb T=(0,1)_{|\equiv}
\)  
where $\equiv$ denotes the   identification of the endpoints. It is an
abelian group w.r.t. the addition modulo $1$. Let
\(\gamma(dx)=dx\) be normalized Haar measure, which is the Lebesgue
measure on the torus. Assume that   $a_k $, $k=0,1,\ldots$ are such that
$\rho:=a_0^2+\frac{1}{2}\sum_{k=1}^{+\infty}a_k^2>0$,
\[
c(z)=a_0^2+ \sum_{k=1}^{+\infty}a_k^2\cos^2(\pi k z)
\]
and
\(
C(x,y)=c(x-y),
\)
where subtraction is understood modulo \(1\). The nonnegative Fourier
coefficients of \(c\) show that it is positive definite. It is the
covariance function of the field
\[
\bar b(x)
=
\sqrt{\rho}Z_0
+
\frac{1}{\sqrt{2}}\sum_{k=1}^{+\infty}
a_k\bigl(Z_k\cos(2\pi k x)+\tilde Z_k\sin(2\pi kx)\bigr),
\]
where \(Z_0,Z_1,\tilde Z_1,\ldots \) are independent, standard Gaussian variables.

We have
\(
c_0=c(0)=1
\)
and
\(
 \int_0^1c(z)\,dz=\rho.
\)
Consequently,
$
  a_C^*(S)=\frac1{2\rho}
$
and
\[
\lim_{u\to\infty}
\frac{\log \bar K_{\mathbb T}^{\mathrm{rein}}(u)}{(\log u)^2}=\lim_{u\to\infty}
\frac{\log \ubar K_{\mathbb T}^{\mathrm{rein}}(u)}{(\log u)^2}
=\frac1{2}\Big(a_0^2+\frac{1}{2}\sum_{k=1}^{+\infty}a_k^2\Big)^{-1}.
\]
For
\(
E_{\mathbb T}:=\int_0^1e^{\bar b(x)}\,dx,
\)
Corollary~\ref{thm:compact-group-reinforced-sharpness} yields
\[
\lim_{t\to\infty}
\frac1{t^2}\log\mathbb P(E_{\mathbb T}\le e^{-t})
=-\frac1{2}\Big(a_0^2+\frac{1}{2}\sum_{k=1}^{+\infty}a_k^2\Big)^{-1}
\]
and
\[
\lim_{p\to\infty}
\frac1{p^2}\log\mathbb E[E_{\mathbb T}^{-p}]
=\frac{1}{2} \Big(a_0^2+\frac{1}{2}\sum_{k=1}^{+\infty}a_k^2\Big).
\]
\end{example}

\section{Application of the large deviation principles}
\label{sec:rkhs-capacity-benchmark}

The kernel matching results above give sharp asymptotics in several
special cases. For the lower tail of \(E\), a natural approach in
the general setting is to apply a Gaussian large-deviation principle.
To the best of our knowledge, the exact leading logarithmic
asymptotics of \(\mathbb P(E\leq e^{-t})\) as \(t\to\infty\) have
not previously been established for the class of covariance kernels
considered here. In this section, we identify the coefficient as
\(-\tfrac12\operatorname{Cap}_C(S)\) and derive the corresponding
asymptotics of the negative moments. In the special cases treated
above, the coefficient agrees with the one obtained by kernel
matching.

The capacity formula expresses the leading coefficient in terms
of the minimum covariance energy. The Poisson parametrization gives
a probabilistic interpretation of the measure that attains this
minimum. Under the Gibbs tilt, the normalized Poisson configurations
concentrate around the equilibrium measure. The equilibrium measure
thus governs the spatial distribution of the points in configurations
that contribute to the asymptotics. This concentration result is
of independent interest, in the spirit of recent work on the
behavior of random fields and observables under Gibbs
tilts~\cite{HofstetterZeitouni2026,DemboSubag2026}.

Kernel matching also controls the contribution of these
configurations at the precision needed to identify further
coefficients in the asymptotic expansion. The master formula
suggests a broader use of this approach. For other functionals
admitting a Poisson representation through that formula, one can
ask which configurations are typical under the corresponding tilt
and how their contribution determines the asymptotics.

\subsection{Reproducing kernel
  Hilbert space associated with the covariance \(C\)}

 Let \(\mathcal M_1(S)\), resp. \(\mathcal M(S)\)  denote the space of
Borel probability, resp. all signed,  finite total variation measures
on \(S\).
Suppose that $S\subset X$ is a closed subset of a compact space $X$
and $C:X\times X\to[0,+\infty)$ is a continuous, covariance function.
Let \(\mathcal H_C(S)\) denote the reproducing kernel
Hilbert space (RKHS) associated with the restriction of \(C\) to
\(S\times S\). More precisely,  \(\mathcal H_C(S)\) is the completion of
$\mathcal H^o_C(S)$, made of elements 
$$
U^\mu(x):=\int_X C(x,y)\mu(dy),\quad \mu \in\mathcal M(S)
$$
for which, see  \eqref{eq:reinforced-general-energy},
$$
\|U^\mu\|_{\mathcal H_C(S)}:=I_C^{1/2}(\mu)=\Big\{\int_{S\times S} C(x,y)\mu(dx)\mu(dy)\Big\}^{1/2}<+\infty,
$$
in the norm $\|\cdot\|_{\mathcal H_C(S)}$. It is a Hilbert space with the
scalar product obtained by the continuous extension of 
\begin{equation}
  \label{s-pd}
 \langle  U^\mu,  U^\nu\rangle _{\mathcal H_C(S)}:=\int_{X\times X}
 C(x,y)\mu(dx)\nu(dy),\quad U^\mu,  U^\nu\in \mathcal H^o_C(S).
\end{equation}
Since \(C\) is continuous on the compact space \(X\times X\), we have
\[
\|h\|_{\infty}
\leq \sup_{x\in S}\sqrt{C(x,x)}
\,\|h\|_{\mathcal H_C^o(S)}.
\]
Consequently, the space \(\mathcal H_C(S)\) can be identified with a subspace of \(C(S)\).

Define
the    capacity associated with the covariance $C$, see \cite[Chapter II]{Landkof},
  as 
\begin{equation}
\label{eq:gaussian-capacity-coefficient}
{\rm Cap}_C(S) := \frac1{v_C},
\end{equation}
where
\begin{equation}
\label{eq:minimum-covariance-energy}
v_C := \inf_{\mu\in\mathcal M_1(S)}I_C(\mu).
\end{equation}
We adopt the convention  \({\rm Cap}_C(S)=\infty\) when \(v_C=0\).

A
probability measure attaining the infimum in \eqref{eq:minimum-covariance-energy} is  an equilibrium measure
considered in Section \ref{sec4.1},
see  \cite[Theorem 9]{Farkas2008} and also Proposition
\ref{prop:rkhs-capacity-identity} below.

Another variational characterization of the capacity is provided by
the following.
\begin{proposition}
\label{prop:rkhs-capacity-identity}
Assume that \(v_C>0\). Then
\begin{equation}
\label{eq:rkhs-capacity-identity}
\operatorname{Cap}_C(S) = 
 \inf_{\substack{h\in\mathcal H_C(S)\\
 h\ge1\ \mathrm{on}\ S}} \|h\|_{\mathcal H_C(S)}^{2}.
\end{equation}
Moreover, if \(\mu_*\in\mathcal M_1(S)\) minimizes the energy \(I_C\), then its
covariance potential
\(
U^{\mu_*}(x) := \int_SC(x,y)\,\mu_*(dy)
\)
satisfies
\begin{equation}
\label{eq:equilibrium-potential-lower-bound}
U^{\mu_*}(x)\ge v_C, \qquad x\in S,
\end{equation}
and the minimizer on the right hand side of
\eqref{eq:rkhs-capacity-identity} is given by 
\begin{equation}
\label{eq:optimal-cameron-martin-profile}
h_* := \frac{U^{\mu_*}}{v_C}.
\end{equation}
In addition $\mu_*$ is an  equilibrium measure for the covariance $C$.
\end{proposition}
The proof of
Proposition \ref{prop:rkhs-capacity-identity} is presented in Appendix
\ref{appA}.

\subsection{Sharp asymptotics of tails of $E$ using the LDP}
To relate the    capacity defined in
\eqref{eq:gaussian-capacity-coefficient} with the problem of
determining the tail asymptotics of the random variable $E$ defined
over a probability space $(\Om,{\cal F},\bbP)$, see 
\eqref{eq:introduction-exponential-functional}. In this and  following
sections we omit writing the subscript $\bar b$ in the notation of the
probability space and the respective expectation $\bbE$. Consider the Gaussian
isonormal process $\big(W(h)\big)_{h\in {\cal H}_C}$ over $(\Om,{\cal F},\bbP)$. It is a
stochastic 
process, such  that for any $h_1,\ldots,h_N\in {\cal H}_C$, the random
vector  $\big(W(h_1),\ldots, W(h_N)\big) $ is a zero mean Gaussian with
the covariance given by, see \cite[Chapter 1]{Nualart2006},
\[
  \bbE\big[W(h_j) W(h_{j'})\big]=\langle
  h_j,h_{j'}\rangle_{{\cal H}_C},\quad h_j,h_{j'}\in {\cal H}_C.
  \]
  Here $\bbE$ is the expectation w.r.t. $\bbP$.

Define  the tilted
measure
\begin{equation}
  \label{tQ}
\frac{d\mathbb Q_{t,h}}{d\mathbb P} = \exp\left\{-tW(h)-\frac{t^2}{2}\|h\|_{\mathcal H_C(S)}^2\right\}.
\end{equation}
Suppose that $h\in {\cal H}_C$ is of the form $h(x)=U^{\mu}(x)$, $x\in
X$. Let $b_{t,h}(x):=\bar b(x)-th(x)$, $x\in X$.
Under \(\mathbb Q_{t,h}\), the random field $\big(\bar b(x)\big)_{x\in
  X}$ has the same law as
\(\big(b_{t,h}(x)\big)_{x\in X}\) under the original measure, see
\cite[Chapter~4]{Nualart2006}.

  If
\(
h(x)\ge1\),  \(x\in S,
\)
then, 
\[
E^{-1}_{t,h}=\int_S e^{\bar b_{t,h}(x)}\,\sigma(dx) \le e^{-t} \int_S e^{\bar b(x)}\,\sigma(dx)=e^{-t} E^{-1}.
\]
Here $E_{t,h}= \Big(\int_S e^{\bar b_{t,h}(x)}\,\sigma(dx)
\Big)^{-1}$. We can expect therefore that %\linebreak
\(
-\frac{1}{t^2}\log\bbP[ E \sim e^{-t}]\) can be estimated
from above, using \eqref{tQ}, by  
 \[
-\frac{1}{t^2}\log\bbP[ E_{t,h} \sim 1]\sim \frac12\|h\|_{\mathcal
  H_C(S)}^2,\quad \mbox{ when }t\gg1,
\]
for any $h\ge 1$. The optimal bound, according
to Proposition \ref{prop:rkhs-capacity-identity}, is expected to be $\frac12{\rm Cap}_C(S)$. This is indeed
the case as shown in the following result.

\begin{theorem}
\label{thm:gaussian-capacity-asymptotics}
 If \(0<v_C<\infty\), then
\begin{equation}
\label{eq:gaussian-capacity-tail}
\lim_{t\to\infty}\frac1{t^2}\log\mathbb P(E\le e^{-t})
= -\frac1{2} {\rm Cap}_C(S).
\end{equation}
Consequently, see \eqref{eq:minimum-covariance-energy},
\begin{equation}
\label{eq:gaussian-capacity-negative-moments}
\lim_{p\to\infty}\frac1{p^2}\log\mathbb E[E^{-p}]
= \frac1{2  {\rm Cap}_C(S)} = \frac{v_C}{2}.
\end{equation}
\end{theorem}

\subsection{Comparison of the reinforced matching with the method based on
the LDP}

We now compare the quadratic coefficients $\bar a^*_C(S), \ubar
a^*_C(S)$,  given in \eqref{eq:reinforced-variational-coefficient},
produced by  
reinforced matching discussed in Sections
\ref{sec:original-matching-recalled} -- \ref{sec:quadratic-variational-theory}, with the intrinsic Gaussian capacity coefficient
${\rm Cap}_C(S)$ of \eqref{eq:gaussian-capacity-tail}.

\begin{theorem} 
\label{thm:reinforced-capacity-comparison}
Recall that
$$I_C(\mu)=\int_{S\times S}C(x,y)\mu(dx)\mu(dy)\quad\mbox{and}\quad
U^{\mu}(x)=\int_{S}C(x,y)\mu(dy)
$$ are the
energy functional and potential of $\mu\in {\cal M}_1(S)$, respectively. Suppose that
\[\inf_{\mu\in\mathcal M_1(S)}I_C(\mu)>0.\]
Then,
\begin{equation}
\label{eq:reinforced-capacity-comparison}
\inf_{\mu\in {\cal M}_1(S)} I_C(\mu)\sup_{\mu\in {\cal M}_1(S)}
\frac{I_C(\mu)}{\Big(\sup_{x\in S}U^{\mu} (x)\Big)^2}\le 1  \le \inf_{\mu\in {\cal M}_1(S)} I_C(\mu)\sup_{\mu\in {\cal M}_1(S)} \frac{I_C(\mu)}{\Big(\inf_{x\in S}U^{\mu} (x) \Big)^2}.
\end{equation}
Moreover, the first (resp.  second) inequality  above  becomes
equality   if and only if there exists
\(\mu_*\in\mathcal M_1(S)\) such that $I_C(\mu_*)=\inf_{\mu\in {\cal
    M}_1(S)}I_C(\mu) $ and 
\begin{equation}
\label{eq:simultaneous-equilibrium-condition}
\sup_{x\in S}U^{\mu} (x)=I_C(\mu_*),\quad(\mbox{resp. } \inf_{x\in S}U^{\mu} (x)=I_C(\mu_*)).
\end{equation}

\end{theorem}
\proof Recall the notation introduced in \eqref{eq:reinforced-general-potential}--\eqref{acm}.
Estimates \eqref{eq:reinforced-capacity-comparison} follow directly
from Corollary \ref{cor010611-26} and Theorem
\ref{thm:gaussian-capacity-asymptotics}.

Equality \eqref{eq:simultaneous-equilibrium-condition} obviously
implies that
\begin{equation}
  \label{081611-26}
  \bar a^*_C(S)= {\rm Cap}_C(S) .
\end{equation}
%Suppose now that  the equality \eqref{081611-26} holds.
 According to Proposition \ref{prop:rkhs-capacity-identity} there
 exists $\mu_*$ - an equilibrium measure suported in $S$, such that 
     satisfies $I(\mu_*)=v_C$. Then ${\rm Cap}_C(S)=\frac{1}{v_c}$ and
     \eqref{081611-26} implies that
     $\sup_{x\in C}U^{\mu} (x)=v_C$. The proof for $\ubar a^*_C(S)$ and $\inf_{x\in C}U^{\mu} (x) $ is analogous.
\qed

  \begin{remark}
         From Proposition \ref{prop:rkhs-capacity-identity} we
         conclude 
    that, given $S$, a closed subset of a compact space $X$ and a
    non-negative, continuous, covariance function $C$, there
    exists an equilibrium measure $\mu_*$ for $C$ such that ${\rm
      supp}\,\mu_*\subset S$.

    From Theorem
    \ref{thm:common-mode-sharpness}  and Theorem 
     \ref{thm:reinforced-capacity-comparison} we conclude immediately the
     following.
     \begin{corollary}
      \label{cor011511-26} Suppose that there exists  an equilibrium
      measure  for the covariance $C$ whose topological  support 
     equals  $S$. Then
      \begin{equation}
  \label{011511-26a}
  a_C^\star(S):=\bar a_C^\star(S)=\ubar a_C^\star(S)=\frac1{2}{\rm Cap}_C(S),
\end{equation}
where $\bar a_C^\star(S)$ and $\ubar a_C^\star(S)$ are defined in \eqref{eq:reinforced-variational-coefficient}.

In addition, then
\begin{align}
\lim_{t\to\infty}\frac1{t^2}\log \mathbb P_{\bar b}(E\le e^{-t})=
-a_C^*(S)\quad \mbox{and}\quad
                                                            \label{eq:reinforced-general-tail-bound-c}                                                        
\lim_{p\to\infty}\frac1{p^2}\log\mathbb E_{\bar b}[E^{-p}]=\frac1{4 a^*_C(S)}.
\end{align}
\end{corollary}
\end{remark}

\begin{example}
Both inequalities in \eqref{eq:reinforced-capacity-comparison} can be
strict at the same time.  Consider the following
example of the centered
Gaussian process
\[
\bar b(x)=(1+x)Z_0+xZ_1,
\qquad x\in[0,1],
\]
where $Z_0$ and $Z_1$ are independent, standard
Gaussian random variables. In this case  $S=[0,1]$ and   the
covariance kernel equals
\[
C(x,y)=(1+x)(1+y)+xy,
\qquad x,y\in [0,1]. 
\]
For any probability measure $\mu$ on $S$, let
\(
m_\mu:=\int_0^1 x\,\mu(dx).
\)
Then $m_\mu\in[0,1]$, and the covariance energy
is given by
\(
I_C(\mu)=1+2m_\mu+2m_\mu^2.
\)
Note that
$$
U^{\mu}(x)=(1+x) (1+m_\mu)+x m_\mu\ge 1,\quad x\in[0,1].
  $$
Consequently,
\(
I_C(\mu)\ge1,
\) with the minimum $1$ attained at the measure $\delta_0$. Hence,
$$
{\rm Cap}_C([0,1])=\frac12.
$$

We have
$$
\bar M(\mu)=\sup_{x\in[0,1]}U^{\mu}(x) =2+3m_\mu\quad\mbox{and}\quad \ubar M(\mu)=\inf_{x\in[0,1]}U^{\mu}(x) =1+m_\mu.
$$
Therefore
$$
\bar a_C(\mu)=\frac{1+2m_\mu+2m_\mu^2}{2(2+3m_\mu)^2}
$$
and
$$
\ubar a_C(\mu)=\frac{1+2m_\mu+2m_\mu^2}{2(1+m_\mu)^2}
$$
A simple calculation shows that $\bar a_C(\mu)$ and $\ubar a_C(\mu)$ are  increasing functions
of $m_\mu$, therefore
$$
\bar a_C^* =\frac{1}{10}<{\rm Cap}_C([0,1])=\frac12<\ubar a_C^* =\frac{5}{8} .
$$
\end{example}

\begin{example}
Let $S=[0,1]$ and suppose that
\[
C(x,y)=f(|x-y|),\qquad x,y\in [0,1],
\]
where $f:[0,+\infty)\to(0,+\infty)$ is continuous,
nonconstant and completely monotone. By Bernstein's theorem, there exists a finite positive
measure $\nu$ on $[0,+\infty)$ such that
\[
f(r)=\int_{[0,+\infty)}e^{-\lambda r}\,\nu(d\lambda),
\qquad r\ge 0.
\]
Therefore $C$ is positive definite and is a covariance of a certain
Gaussian process.
Then every
equilibrium measure for $C$ has full support, i.e.
\(
\operatorname{supp}\mu_*=[0,1].
\)

Indeed,
since $f$ is nonconstant, we have
$\nu(0,+\infty)>0$. In particular, $f$ is strictly
decreasing and strictly convex on $(0,+\infty)$.

Let $\mu_*$ be an equilibrium measure and denote
\[
F:=\operatorname{supp}\mu_*,
\qquad
U^{\mu_*}(x)=\int_{[0,1]} f(|x-y|)\,\mu_*(dy).
\]
Writing $v_C:=I_C(\mu_*)$, the equilibrium conditions give
\begin{equation}
\label{eq:equilibrium-potential-support}
U^{\mu_*}(x)\ge v_C,\qquad x\in [0,1],
\qquad
U^{\mu_*}(x)=v_C,\qquad x\in F.
\end{equation}
We claim that $F=[0,1]$. Suppose otherwise. Then $S\setminus F$, as a relatively
open subset of $S$ is a disjoint union of  intervals of the form
$(a,b)$, $a<b$, with $a,b\in F$, or possibly $\max F<1$, with $\min
F>0$. Consider these   cases separately.

  \subsubsection*{Case 1)}
First, assume that $S\setminus F$ contains an interval
$(a,b)$ with $a,b\in F$. For every $y\in F$, the
function
\(
x\longmapsto f(|x-y|)
\)
is strictly convex on $(a,b)$, since $y\notin(a,b)$.
Consequently, $U$ is strictly convex on $(a,b)$.
Since $U(a)=U(b)=v_C$, we obtain
\(
U(x)<v_C,\)
for  $x\in(a,b)$,
contradicting \eqref{eq:equilibrium-potential-support}.

 \subsubsection*{Case 2)} It remains to exclude gaps adjacent to the endpoints.
Suppose that $b:=\min F>0$. Since $f$ is strictly
decreasing we have
\(
f(y-x)<f(y-b)
\)
for every $x\in[0,b)$ and every $y\in F$,
Integrating with respect to $\mu_*$ gives
\(
U^{\mu_*}(x)<U^{\mu_*} (b)=v_C,
\)
again contradicting
\eqref{eq:equilibrium-potential-support}.
Similarly, we treat the case  $a:=\max F<1$.

The above argument can be repeated verbatim and, together with the
Polya criterion to show positive definiteness of $C$,  leads to the
following conclusion. 
\begin{proposition}
Let $S=[0,1]$ and suppose that
$f:[0,+\infty)\to(0,+\infty)$ is continuous,
strictly decreasing and strictly convex.
Then
\(
C(x,y):=f(|x-y|)\),  \(x,y\in [0,1],
\)
is a positive semidefinite covariance kernel, whose every equilibrium measure $\mu_*$ 
has full support:
\(
\operatorname{supp}\mu_*=S.
\)
\end{proposition}

\end{example}

%\tk{****************************DOTAD******************}

\subsection{A circular-arc model}
\label{sec:matching-beyond-rkhs}

The minimal upper matching function for the original method is
\begin{equation}
\label{eq:minimal-additive-envelope}
\varphi_0(y):=\sup_{x\in X}C(x,y),\qquad y\in S.
\end{equation}
Every admissible original upper matching function satisfies
\(\varphi^*\ge\varphi_0\), so \(\varphi_0\) produces the maximal
kernel available through original matching. Define
\begin{equation}
\label{eq:additive-variational-coefficient}
a_C^{\mathrm{add}}
:=\frac12
\sup_{\substack{\mu\in\mathcal M_+(S)\\
\int_S\varphi_0\,d\mu>0}}
\frac{I_C(\mu)}{(\int_S\varphi_0\,d\mu)^2}.
\end{equation}
This coefficient corresponds to the original kernel matching method described in \cite{KomorowskiWisniewolski2026}.

%\tk{\em T.K. Comment: what is $c_C$? I guess it is the capacity...}

We present a continuous circular-arc model which
exhibits the strict hierarchy \(a_C^{\mathrm{add}}<a^*_C<c_C \)
and makes explicit the successive geometric information recovered by
additive, scalar and profile matching.
The example identifies the two
successive losses produced by additive majorization and
scalarization, and displays explicitly the joint Gaussian--Poisson
profile that restores the capacity coefficient.

Fix \(0<\alpha\le\pi/4\) and \(\rho>0\), put
\(S=[-\alpha,\alpha]\), and define
\begin{equation}
\label{eq:circular-arc-field}
\bar b(\theta) = Z_0+\rho\cos\theta\,Z_1+\rho\sin\theta\,Z_2,
\end{equation}
where \(Z_0,Z_1,Z_2\) are independent standard Gaussian variables.
Its covariance kernel is
\begin{equation}
\label{eq:circular-arc-covariance}
C(\theta,\varphi) = 1+\rho^2\cos(\theta-\varphi).
\end{equation}
Since \(|\theta-\varphi|\le2\alpha\le\pi/2\), the kernel is
nonnegative. Let \(\sigma\) be a finite Borel measure with full
support on \(S\), and set
\[
E_{\mathrm{arc}} := \int_S e^{\bar b(\theta)}\,\sigma(d\theta), \qquad c_\alpha:=\cos\alpha.
\]
The finite-rank representation is
\[
\bar b(\theta)=\langle Z,F(\theta)\rangle, \qquad F(\theta)=(1,\rho\cos\theta,\rho\sin\theta).
\]
Thus the field is indexed by the possibly infinite set \(S\), but
all its randomness is generated by the finite-dimensional Gaussian
vector \(Z\).

For \(\mu\in\mathcal M_1(S)\), define the vector
\[
u_\mu := \int_S(\cos\theta,\sin\theta)\,\mu(d\theta)
= \left(\int_S\cos\theta\,\mu(d\theta),\int_S\sin\theta\,\mu(d\theta)\right)\in\mathbb R^2.
\]
Using
\[
C(\theta,\varphi) = 1+\rho^2 \bigl\langle(\cos\theta,\sin\theta),(\cos\varphi,\sin\varphi)\bigr\rangle_{\mathbb R^2},
\]
we obtain
\begin{align}
I_C(\mu) &= \iint_{S\times S}C(\theta,\varphi)\, \mu(d\theta)\mu(d\varphi)\nonumber\\
&= 1+\rho^2\left\langle\int_S(\cos\theta,\sin\theta)\,\mu(d\theta),\int_S(\cos\varphi,\sin\varphi)\,\mu(d\varphi)\right\rangle_{\mathbb R^2}\nonumber\\
&= 1+\rho^2\|u_\mu\|^2.
\label{eq:circular-arc-energy}
\end{align}

\begin{theorem}
\label{thm:circular-arc-strict-separation}
The unique equilibrium measure is
\begin{equation}
\label{eq:circular-arc-equilibrium-measure}
\mu_* = \frac12(\delta_{-\alpha}+\delta_\alpha),
\end{equation}
and
\begin{equation}
\label{eq:circular-arc-minimum-energy}
v_C = 1+\rho^2c_\alpha^2.
\end{equation}
The associated capacity-optimal Cameron--Martin profile is
\begin{equation}
\label{eq:circular-arc-optimal-profile}
h_*(\theta) = \frac{1+\rho^2c_\alpha\cos\theta}{1+\rho^2c_\alpha^2}.
\end{equation}
Moreover,
\begin{align}
a_C^{\mathrm{add}} &= \frac1{2(1+\rho^2)},
\label{eq:circular-arc-additive-coefficient}\\
a^*_C &= \frac{1+\rho^2c_\alpha^2}{2(1+\rho^2c_\alpha)^2},
\label{eq:circular-arc-scalar-coefficient}\\
c_C &= \frac1{2(1+\rho^2c_\alpha^2)}.
\label{eq:circular-arc-capacity-coefficient}
\end{align}
Consequently,
\begin{equation}
\label{eq:circular-arc-strict-hierarchy}
a_C^{\mathrm{add}}<a^*_C<c_C.
\end{equation}
\end{theorem}

\begin{remark}
\label{rem:circular-arc-matching-resolutions}
The two gaps in
\eqref{eq:circular-arc-strict-hierarchy} have different geometric
origins. Additive matching allows the maximizer of
\(C(\cdot,\varphi)\) to depend on the individual atom \(\varphi\),
whereas the complete Poisson configuration must use one common
spatial point. Scalar reinforcement removes this loss, but still
replaces the nonconstant equilibrium potential by its maximum:
\[
I_C(\mu_*) = 1+\rho^2c_\alpha^2 < 1+\rho^2c_\alpha = M_C(\mu_*).
\]

The profile-sensitive resolution retains the corresponding balanced
Gaussian--Poisson pair. Indeed, define
\[
\nu_* := \frac{\mu_*}{v_C} = \frac{\delta_{-\alpha}+\delta_\alpha}{2(1+\rho^2c_\alpha^2)}
\qquad\text{and}\qquad f_*:=-h_*.
\]
Then
\[
U^{\nu_*}=h_*,
\qquad
f_*+U^{\nu_*}=0.
\]
Since \(h_*\ge1\) on \(S\), with equality at
\(\theta=\pm\alpha\), one also has
\[
\sup_Sf_*=-1.
\]
Consequently,
\[
\mathcal G(f_*,\nu_*) = \sup_S(f_*+U^{\nu_*})-\sup_Sf_* = 1,
\]
and
\[
\frac12I_C(\nu_*) = \frac12\|f_*\|_{\mathcal H_C}^2 = \frac1{2v_C} = c_C.
\]
Thus the additive, scalar and profile resolutions are all distinct in
this model: the first loses compatibility of the pointwise
maximizers, the second loses the shape of the equilibrium potential,
and the third retains the joint profile that balances the Poisson
quadratic energy with the Gaussian Cameron--Martin cost.
\end{remark}

\section{The exact profile kernel}
\label{sec:capacity-profile-reinforcement}

To understand the mechanism responsible for the loss of spatial
information, we first show that the exact scalar envelope is already
optimal among all pathwise reductions to a scalar multiple of \(E\).

\begin{proposition}
\label{prop:profile-scalar-obstruction}
Let \(g\in C(S)\), and suppose that \(q\in\mathbb R\) satisfies
\begin{equation}
\label{eq:scalar-profile-reduction}
\int_S e^{f(x)+g(x)}\,\sigma(dx) \le e^q\int_S e^{f(x)}\,\sigma(dx)
\end{equation}
for every \(f\in C(S)\). Then \(q\ge\sup_{x\in S}g(x)\).
Consequently, the smallest scalar constant for which
\eqref{eq:scalar-profile-reduction} holds is \(q=\sup_{x\in S}g(x)\).
\end{proposition}

\subsection{Gibbs measure} 
\label{sec:Gibbs-measure}

It follows from Proposition \ref{prop:profile-scalar-obstruction} that a sharper construction must preserve spatial information
about the Poisson potential. This is achieved by retaining its
interaction with the associated Gibbs measure. 
For \(E = \int_S e^{\bar b(x)}\,\sigma(dx)\),
under the standing assumptions \(E\in(0,\infty)\) almost surely,
we define the associated random probability measure, which we call the
Gibbs measure, by
\begin{equation}
\label{eq:random-gibbs-measure}
P_{\bar b}(dx) := \frac{e^{\bar b(x)}}{E}\,\sigma(dx).
\end{equation}
For a finite positive measure \(\eta\) on \(S\), 
\( U^\eta(x) = \int_SC(x,y)\,\eta(dy)\), 
and, for \(P\in\mathcal M_1(S)\), we also define
\begin{equation}
\label{eq:profile-amplification-functional}
\mathcal A(\eta,P) := \int_S e^{U^\eta(x)}\,P(dx).
\end{equation}
Then the shifted exponential functional admits the exact
factorization
\begin{equation}
\label{eq:exact-gibbs-profile-factorization}
\int_S e^{\bar b(x)+U^\eta(x)}\,\sigma(dx) = E\,\mathcal A(\eta,P_{\bar b}).
\end{equation}
Furthermore, for \(\eta_s\) being a Poisson random measure on \(S\) with intensity
\(s\sigma\), independent of \(\bar b\), and 
\(Q_s = \frac12\langle\eta_s,C\eta_s\rangle\), for \(p\ge1\), a nonnegative measurable function \(\psi\), and
\(P\in\mathcal M_1(S)\), we define
\begin{align}
K_p^{\mathrm{prof}}(u,P;\psi)
:={}& \frac1{\Gamma(p)}\int_0^\infty\psi(s)s^{p-1}\mathbb E_{\eta_s}
\left[e^{Q_s}\bigl(u-s\mathcal A(\eta_s,P)\bigr)_+^{p-1}\right]ds.
\label{eq:abstract-profile-kernel}
\end{align}
As before, for \(p=1\), we use the convention
\[
\bigl(u-s\mathcal A(\eta_s,P)\bigr)_+^0 = \mathbf1_{\{s\mathcal A(\eta_s,P)<u\}}.
\]
\begin{proposition}
\label{prop:exact-profile-reinforced-matching}
For every \(p\ge1\) and every nonnegative measurable function
\(\psi\),
\begin{align}
\int_0^\infty
e^{-s\sigma(S)}\psi(s)s^{p-1}\,ds
={}&
\mathbb E_{\bar b}
\left[
E^p
\int_0^\infty
e^{-uE}
K_p^{\mathrm{prof}}
(u,P_{\bar b};\psi)\,du
\right].
\label{eq:exact-profile-matching-identity}
\end{align}
Moreover, if
\(M_s =\sup_{x\in S}U^{\eta_s}(x)\), 
then, for every \(P\in\mathcal M_1(S)\),
\begin{equation}
\label{eq:profile-amplification-scalar-bound}
\mathcal A(\eta_s,P)\le e^{M_s}.
\end{equation}
Consequently,
\begin{equation}
\label{eq:profile-dominates-scalar-kernel}
        K_p^{\mathrm{prof}}(u,P;\psi) \ge \bar K_p^{\mathrm{rein}}(u;\psi),
\qquad u\ge0.
\end{equation}
\end{proposition}

Identity \eqref{eq:exact-profile-matching-identity} is an exact
profile-resolved refinement of scalar reinforced matching. The
equilibrium measure of the Gaussian capacity problem determines a
matching envelope whose quadratic variational coefficient is exactly
\(c_C\). Thus the coefficient governing the exact Gaussian
asymptotics is recovered within the matching architecture at the
variational level.

For this, let \(\mu_*\in\mathcal M_1(S)\) be an equilibrium measure:
\(I_C(\mu_*)=v_C\).
Its potential determines the capacity-optimal Cameron--Martin profile
\(h_* = \frac{U^{\mu_*}}{v_C}\).
We have seen that
\[
h_*(x)\ge1, \qquad x\in S.
\]

%\tk{\em Comment:  $\eta$ should be the notation reserved for  a Poisson cloud}

For a finite positive measure \(\mu\) on \(S\), define a new envelope
\begin{equation}
\label{eq:capacity-optimal-matching-envelope}
R_*(\mu) := \sup_{x\in S} \frac{U^\mu(x)}{h_*(x)}
= \sup_{x\in S}\frac{v_CU^\mu(x)}{U^{\mu_*}(x)}.
\end{equation}
Thus \(R_*(\mu)\) is the amplitude of the equilibrium profile needed
to dominate the Poisson potential.

For \(r\ge0\), introduce the exponential functional corresponding to the optimal profile
\begin{equation}
\label{eq:profile-deformed-exponential-functional}
E_*(r) := \int_S e^{\bar b(x)+rh_*(x)}\,\sigma(dx).
\end{equation}
Notice that \(E_*(0)=E\).

\begin{theorem}
\label{thm:capacity-optimal-matching-envelope}
Assume that \(0<v_C<\infty\). 
Then, for every \(\mu\in\mathcal M_+(S)\), \(R_*(\mu)\) is the
smallest \(r\ge0\) such that
\begin{equation}
\label{eq:capacity-profile-domination}
U^\mu(x)\le rh_*(x), \qquad x\in S.
\end{equation}
Consequently,
\begin{equation}
\label{eq:capacity-optimal-pathwise-matching}
\int_S e^{\bar b(x)+U^\mu(x)}\,\sigma(dx) \le E_*\bigl(R_*(\mu)\bigr).
\end{equation}
Equivalently
\begin{equation}
\label{eq:capacity-envelope-gibbs-bound}
\mathcal A(\mu,P_{\bar b}) \le \frac{E_*(R_*(\mu))}{E}.
\end{equation}
Moreover, the quadratic variational coefficient associated with this envelope
is the intrinsic Gaussian capacity coefficient:
\begin{equation}
\label{eq:capacity-envelope-variational-form}
\frac12 \sup_{\substack{\nu\in\mathcal M_+(S)\\
R_*(\nu)\le1}} I_C(\nu)
= \frac12 \sup_{\substack{\nu\in\mathcal M_+(S)\\R_*(\nu)>0}}\frac{I_C(\nu)}{R_*(\nu)^2}
= \frac1{2v_C} = c_C.
\end{equation}
The supremum is attained at
\begin{equation}
\label{eq:capacity-envelope-optimizer}
\nu_* := \frac{\mu_*}{v_C},
\end{equation}
for which
\begin{equation}
\label{eq:capacity-envelope-saturation}
U^{\nu_*}=h_* = \frac{U^{\mu_*}}{v_C}, \qquad R_*(\nu_*)=1,
\qquad I_C(\nu_*)=\frac1{v_C}.
\end{equation}
\end{theorem}

%\tk{\em Comment: Theorem \ref{thm:capacity-optimal-matching-envelope} generalizes
%Theorem \ref{thm:reinforced-capacity-comparison}...}

\begin{remark}
\label{rem:capacity-optimal-poisson-profile}
The optimizer \(\nu_*=\frac{\mu_*}{v_C}\) identifies the Poisson configurations carrying the capacity
coefficient. To explain the relevant scaling, recall that the matching-kernel constraint compares \(u\) with an exponential of the
Poisson-generated shift. For instance, the scalar constraint
\(se^{M_C(\eta_s)}<u\) is equivalent to \( M_C(\eta_s)<\log u-\log s\). 
When \(s\) remains in a fixed compact subset of \((0,\infty)\), the
natural envelope scale is therefore \(L\sim\log u\).
Because the envelope is homogeneous of degree one, configurations of
the form \(\eta_s\approx L\nu\), with \(\nu\) fixed, have envelope of
order \(L\). Their covariance energy, which is homogeneous of degree
two, is of order \(L^2\). This is the origin of the quadratic
\((\log u)^2\)-scale.

At the variational optimum, the relevant configurations satisfy
\(\frac{\eta_s}{L}\approx\nu_*\). Since \(\nu_*(S)=\frac1{v_C}\),
this means that
\[
\eta_s(S)\approx\frac{L}{v_C}, \qquad \frac{\eta_s}{\eta_s(S)}\approx\mu_*.
\]
Moreover, \(\frac1L U^{\eta_s} \approx U^{\nu_*} = h_*\),
so the normalized Poisson-generated shift reproduces the
capacity-optimal Cameron--Martin profile. By quadratic homogeneity,
\[
Q_s = \frac12I_C(\eta_s) \approx \frac{L^2}{2}I_C(\nu_*)
= \frac{L^2}{2v_C} = c_CL^2.
\]
Forcing \(O(L)\) Poisson atoms while the underlying intensity remains
of order one has logarithmic probability
\(-O(L\log L)\). Since \(L\log L=o(L^2)\),
this cost is negligible at the leading quadratic scale. Thus the
equilibrium measure determines both the optimal Gaussian profile and
the spatial organization of the Poisson configurations producing its
coefficient.

With this interpretation, the relation
\[
\frac{\eta_s}{L}\approx\nu_*
\]
is understood as a variational identification of the dominant
profile. It is upgraded later to probabilistic concentration under
suitable uniqueness and compactness assumptions.
\end{remark}

\subsection{Joint Gibbs--Poisson balance in the exact profile kernel}
\label{sec:joint-gibbs-poisson-matching}

The capacity-optimal envelope identifies Poisson configurations
carrying the quadratic coefficient \(c_C\). To connect these
configurations with the original functional \(E\), matching must
retain the interaction between the complete Poisson potential and the
spatial distribution of the Gaussian exponential mass. This
interaction is encoded by the Gibbs measure \(P_{\bar b}\) and the
amplification functional \(\mathcal A(\eta,P)\).

Specializing
Proposition~\ref{prop:exact-profile-reinforced-matching} to \(p=1\)
gives
\begin{equation}
\label{eq:joint-exact-profile-matching-identity}
\int_0^\infty e^{-s\sigma(S)}\psi(s)\,ds
=
\mathbb E_{\bar b}
\left[
E\int_0^\infty
e^{-uE}
K_1^{\mathrm{prof}}(u,P_{\bar b};\psi)\,du
\right].
\end{equation}
Unlike the additive and scalar reinforced kernels,
\(K_1^{\mathrm{prof}}(u,P_{\bar b};\psi)\) remains random and coupled
to \(E\) through \(P_{\bar b}\). This dependence retains the spatial
information discarded by scalarization.

We first identify the logarithmic constraint encoded by the exact
profile kernel. Let \(f_t,f\in C(S)\) and
\(\nu_t,\nu\in\mathcal M_+(S)\) satisfy
\[
f_t\longrightarrow f
\quad\text{uniformly on }S,
\qquad
\nu_t\Longrightarrow\nu
\quad\text{weakly},
\]
with
\[
\sup_t\nu_t(S)<\infty.
\]
These sequences describe profiles on the logarithmic scale through
\[
\bar b=tf_t,
\qquad
\eta_s=t\nu_t.
\]

For \(f\in C(S)\) and \(\nu\in\mathcal M_+(S)\), define
\begin{equation}
\label{eq:joint-gibbs-amplification-rate}
\mathcal G(f,\nu)
:=
\sup_{x\in S}\bigl(f(x)+U^\nu(x)\bigr)
-
\sup_{x\in S}f(x).
\end{equation}
Then
\begin{equation}
\label{eq:gibbs-amplification-rate-limit}
\lim_{t\to\infty}
\frac1t
\log\mathcal A(t\nu_t,P_{tf_t})
=
\mathcal G(f,\nu).
\end{equation}
Indeed,
\[
\mathcal A(t\nu_t,P_{tf_t})
=
\frac{\displaystyle
\int_S e^{t(f_t(x)+U^{\nu_t}(x))}\,\sigma(dx)}
{\displaystyle
\int_S e^{tf_t(x)}\,\sigma(dx)}.
\]
Continuity of \(C\), weak convergence of \(\nu_t\), and the uniform
bound on their total masses imply
\[
U^{\nu_t}\longrightarrow U^\nu
\quad\text{uniformly on }S.
\]
The compact-space Laplace principle applied to the numerator and
denominator therefore proves
\eqref{eq:gibbs-amplification-rate-limit}.

Put \(u=e^t\) and keep \(s\) in a fixed compact subset of
\((0,\infty)\). At logarithmic order, the kernel constraint
\[
s\mathcal A(\eta_s,P_{\bar b})<e^t
\]
becomes
\[
\mathcal G(f,\nu)\le1.
\]
Moreover,
\[
\frac1t\log E\longrightarrow\sup_Sf,
\]
so the regime \(E\lesssim e^{-t}\) corresponds to
\[
\sup_Sf\le-1.
\]
Thus the joint logarithmic constraints are
\begin{equation}
\label{eq:joint-logarithmic-constraints}
\sup_Sf\le-1,
\qquad
\mathcal G(f,\nu)\le1.
\end{equation}
Equivalently,
\[
\sup_Sf\le-1,
\qquad
\sup_S(f+U^\nu)\le\sup_Sf+1.
\]
In particular,
\[
\sup_S(f+U^\nu)\le0,
\]
and hence
\[
U^\nu\le-f
\qquad\text{on }S.
\]

The Poisson kernel contributes the quadratic weight
\(\frac12I_C(\nu)\), whereas producing the Gaussian profile \(f\)
has large-deviation cost
\(\frac12\|f\|_{\mathcal H_C}^2\). The following proposition solves
the resulting joint variational problem.

\begin{proposition}
\label{prop:joint-gibbs-poisson-balance}
Assume that \(0<v_C<\infty\), and define
\begin{equation}
\label{eq:joint-admissible-class}
\mathfrak D
:=
\left\{
(f,\nu)\in
\mathcal H_C\times\mathcal M_+(S):
\sup_Sf\le-1,\ 
\mathcal G(f,\nu)\le1
\right\}.
\end{equation}
Equivalently,
\[
\mathfrak D
=
\left\{
(f,\nu)\in
\mathcal H_C\times\mathcal M_+(S):
\sup_Sf\le-1,\ 
\sup_S(f+U^\nu)\le\sup_Sf+1
\right\}.
\]

Then
\begin{equation}
\label{eq:joint-energy-domination}
I_C(\nu)
\le
\|f\|_{\mathcal H_C}^2,
\qquad
(f,\nu)\in\mathfrak D,
\end{equation}
and consequently
\begin{equation}
\label{eq:joint-balanced-supremum}
\sup_{(f,\nu)\in\mathfrak D}
\left\{
\frac12I_C(\nu)
-
\frac12\|f\|_{\mathcal H_C}^2
\right\}
=
0.
\end{equation}

Moreover, the smallest quadratic level at which the Gaussian cost and
Poisson weight can balance is
\begin{equation}
\label{eq:joint-minimal-balanced-level}
\inf_{\substack{(f,\nu)\in\mathfrak D\\
I_C(\nu)=\|f\|_{\mathcal H_C}^2}}
\frac12\|f\|_{\mathcal H_C}^2
=
c_C.
\end{equation}

More precisely, let \(\mu_*\) be an equilibrium measure and define
\begin{equation}
\label{eq:joint-equilibrium-pair}
h_*
:=
\frac{U^{\mu_*}}{v_C},
\qquad
\nu_*
:=
\frac{\mu_*}{v_C}.
\end{equation}
Then
\[
(-h_*,\nu_*)\in\mathfrak D,
\qquad
U^{\nu_*}=h_*,
\]
and
\begin{equation}
\label{eq:joint-optimal-energy}
\frac12I_C(\nu_*)
=
\frac12\|h_*\|_{\mathcal H_C}^2
=
c_C.
\end{equation}
The same pair saturates the logarithmic amplification constraint:
\begin{equation}
\label{eq:joint-equilibrium-amplification}
\mathcal G(-h_*,\nu_*)=1.
\end{equation}
\end{proposition}

The proposition solves the joint variational problem generated by the
exact Gibbs-profile kernel. The Gaussian profile \(f\) contributes
the large-deviation cost
\[
\frac12\|f\|_{\mathcal H_C}^2,
\]
whereas the Poisson profile \(\nu\) contributes the quadratic weight
\[
\frac12I_C(\nu).
\]
The exact kernel couples these profiles through
\[
\mathcal G(f,\nu)\le1.
\]
The equilibrium pair
\[
\left(
-h_*,
\frac{\mu_*}{v_C}
\right)
\]
is the first pair at which the two quadratic contributions balance.
At this pair, the Poisson potential exactly cancels the Gaussian
rare-event profile, the amplification constraint is saturated, and
both quadratic contributions have coefficient \(c_C\).

The proposition remains a quadratic variational statement. We now
show that its Poisson component
\[
\nu_*=\frac{\mu_*}{v_C}
\]
is probabilistically selected by the Gibbs measure induced by the
matching kernel.

\section{The Poisson Gibbs principle}
\label{sec:poissonian-capacity-selection}

\subsection{The Gibbs measure on Poisson configurations}
\label{sec:macroscopic-poisson-profile}

The Gaussian capacity problem identifies the deterministic optimizer
\(h_*\) and its quadratic cost \(c_C\). Kernel matching lifts this
variational problem to a Gibbs measure on Poisson configurations. A
Poisson realization
\[
\eta_s=\sum_i\delta_{y_i}
\]
generates the Cameron--Martin displacement
\[
U^{\eta_s}
=
\sum_i C(\cdot,y_i),
\]
so its atoms provide elementary covariance sections whose
superposition parametrizes a Gaussian displacement.

The capacity-profile matching kernel rewards the covariance energy of
this superposition while constraining its spatial shape by the
equilibrium profile. We show that the resulting tilted point process
satisfies a full large-deviation principle. Thus matching recovers not
only the capacity optimizer, but the complete macroscopic
covariance-energy landscape of the Poisson configurations realizing
it.

This point of view is related to the general principle that a Gibbs
tilt selects a distinguished geometric structure from an underlying
random system; see, for example, \cite{DemboSubag2026}. The mechanism
here is different: the Gibbs measure is generated by the matching
identity, its microscopic variables are Poisson atoms, and their
macroscopic covariance potential reconstructs the capacity-optimal
Cameron--Martin displacement.

Define the equilibrium-profile envelope by
\begin{equation}
\label{eq:capacity-selection-envelope}
R_*(\nu) := \sup_{x\in S}\frac{U^\nu(x)}{h_*(x)}, \qquad \nu\in\mathcal M_+(S).
\end{equation}
Since \(U^{\mu_*}\ge v_C\) on \(S\), one has \(h_*\ge1\).
For \(s>0\), let \(\eta_s\) be a Poisson random measure on \(S\) with
intensity \(s\sigma\), and put \(Q_s:=\frac12I_C(\eta_s)\).
For \(L>0\), define
\begin{align}
Z_{s,L}^{\mathrm{cap}} &:= \mathbb E_{\eta_s}
\left[e^{Q_s}\mathbf1_{\{R_*(\eta_s)\le L\}}\right],
\label{eq:capacity-selection-partition-function}
\\
\frac{d\mathbb Q_{s,L}^{\mathrm{cap}}}
     {d\mathbb P_{\eta_s}}
&:= \frac{e^{Q_s}\mathbf1_{\{R_*(\eta_s)\le L\}}}{Z_{s,L}^{\mathrm{cap}}}.
\label{eq:capacity-selection-tilted-measure}
\end{align}
Thus \(\mathbb Q_{s,L}^{\mathrm{cap}}\) is the Gibbs measure on
Poisson configurations induced by the capacity-profile matching
kernel. The weight \(e^{Q_s}\) favors configurations with
large covariance energy, while the constraint
\(R_*(\eta_s)\le L\)
restricts their Poisson-generated displacement to the
capacity-optimal envelope \(Lh_*\). 

Although \(\eta_s\) is a Poisson random measure under the reference
law, it is no longer Poisson under
\(\mathbb Q_{s,L}^{\mathrm{cap}}\): the energy weight introduces a
global interaction between its atoms, and the profile constraint
couples their spatial arrangement. The resulting Gibbs point process
is therefore not explicit. Its leading behavior is nevertheless
tractable because the covariance energy is of order \(L^2\), whereas
the logarithmic Poisson cost of producing \(O(L)\) atoms is only of
order \(L\log L\).
The next theorem makes this separation of scales precise. 

\begin{theorem}
\label{thm:poissonian-capacity-selection}
Assume that \(S\) is compact, that
\(\operatorname{supp}\sigma=S\), and that
\(C:S\times S\to[0,\infty)\) is continuous, symmetric and
nonnegative definite. Suppose that \(0<v_C<\infty\), let \(\mu_*\) be an equilibrium
measure, and set
\[
\mathcal D_*:=\{\nu\in\mathcal M_+(S):R_*(\nu)\le1\}.
\]
Then, uniformly for \(s\) in compact subsets of \((0,\infty)\),
\begin{equation}
\label{eq:capacity-selection-partition-growth}
\frac1{L^2}\log Z_{s,L}^{\mathrm{cap}}
\longrightarrow c_C.
\end{equation}
Moreover, under \(\mathbb Q_{s,L}^{\mathrm{cap}}\), the random
measures \(\eta_s/L\) satisfy, uniformly in \(s\) on compact subsets
of \((0,\infty)\), an LDP in \(\mathcal M_+(S)\) with speed \(L^2\)
and good rate function
\begin{equation}
\label{eq:poisson-gibbs-rate-function}
\mathcal J_*(\nu)
:=
\begin{cases}
c_C-\dfrac12I_C(\nu),
&\nu\in\mathcal D_*,\\[2mm]
+\infty,
&\nu\notin\mathcal D_*.
\end{cases}
\end{equation}
\end{theorem}

\begin{remark}
The uniform LDP in Theorem~\ref{thm:poissonian-capacity-selection}
gives the following local estimate. For every
\(\nu\in\mathcal D_*\) and every \(\varepsilon>0\), there exists
a weakly open neighborhood \(\mathcal O\) of \(\nu\) in
\(\mathcal M_+(S)\) such that, on each fixed compact subinterval
of \((0,\infty)\), the following estimate holds uniformly in \(s\)
for all sufficiently large \(L\):
\[
\mathbb Q_{s,L}^{\mathrm{cap}}
\left(\frac{\eta_s}{L}\in\mathcal O\right)
=
\exp\left\{
-L^2\left(c_C-\frac12 I_C(\nu)\right)
+O(\varepsilon L^2)
\right\}.
\]
\end{remark}

\begin{corollary} 
\label{cor:poissonian-capacity-selection}
Assume, in addition, that
\[
\nu_*:=\frac{\mu_*}{v_C}
\]
is the unique maximizer of \(I_C\) over \(\mathcal D_*\). Then
\(\nu_*\) is the unique zero of \(\mathcal J_*\).

Moreover, for every \(0<s_0<s_1<\infty\) and every open weak
neighborhood \(\mathcal O\) of \(\nu_*\), there exists
\(\delta_{\mathcal O}>0\) such that
\begin{equation}
\label{eq:capacity-selection-concentration}
\limsup_{L\to\infty}
\frac1{L^2}
\log
\sup_{s\in[s_0,s_1]}
\mathbb Q_{s,L}^{\mathrm{cap}}
\left(
\frac{\eta_s}{L}\notin\mathcal O
\right)
\le
-\delta_{\mathcal O}.
\end{equation}
Consequently, under \(\mathbb Q_{s,L}^{\mathrm{cap}}\), uniformly for
\(s\) in compact subsets of \((0,\infty)\),
\[
\frac{\eta_s}{L}
\longrightarrow
\nu_*,
\qquad
\frac{\eta_s(S)}{L}
\longrightarrow
\frac1{v_C},
\]
and
\[
\frac{\eta_s}{\eta_s(S)}
\longrightarrow
\mu_*,
\qquad
\frac1L U^{\eta_s}
\longrightarrow
h_*,
\]
in probability, where the last convergence is uniform on \(S\).
\end{corollary}

The tilted law is a Gibbs point process. For a configuration
\(\eta_s=\sum_{i=1}^{N_s}\delta_{y_i}\), the weight \(e^{Q_s}\)
encodes the pair interactions through
\[
Q_s=\frac12\sum_{i,j=1}^{N_s}C(y_i,y_j),
\]
and the constraint \(R_*(\eta_s)\le L\) requires the collective
potential to satisfy \(U^{\eta_s}\le Lh_*\) on \(S\).

Under the reference Poisson law, producing \(N_s\sim L/v_C\) atoms
has a logarithmic cost of order \(L\log L\). This cost is negligible
at the \(L^2\) scale of the large-deviation principle. In the
finite-state model below, it gives the first correction to
\(\log Z_{s,L}^{\mathrm{cap}}\).

\subsection{Matching transfer along the equilibrium drift}
\label{sec:capacity-profile-transfer}

The capacity-profile Gibbs measure identifies the Poisson
configurations carrying the coefficient \(c_C\). We now identify the
Gaussian functional naturally paired with this Poissonian sector.
Since the constraint
\[
R_*(\eta_s)\le L
\]
is equivalent to
\[
U^{\eta_s}\le Lh_*
\qquad\text{on }S,
\]
the corresponding Gaussian deformation is
\begin{equation}
\label{eq:profile-shifted-functional}
E_*(L)
:=
\int_S e^{\bar b(x)+Lh_*(x)}\,\sigma(dx),
\qquad L\ge0.
\end{equation}
The following theorem shows that the growth of the capacity-profile
Poisson partition function is exactly balanced, at the quadratic
scale, by the decay of the Laplace transform of \(E_*(L)\).

\begin{theorem}
\label{thm:capacity-profile-matching-transfer}
Assume the hypotheses of
Theorem~\ref{thm:poissonian-capacity-selection}. Then, for every
\(s>0\) and \(L\ge0\),
\begin{equation}
\label{eq:capacity-profile-matching-balance}
Z_{s,L}^{\mathrm{cap}}\,
\mathbb E_{\bar b}
\left[
e^{-sE_*(L)}
\right]
\le
e^{-s\sigma(S)}.
\end{equation}
Consequently, for every fixed \(s>0\),
\begin{equation}
\label{eq:profile-shifted-laplace-asymptotic}
\lim_{L\to\infty}
\frac1{L^2}
\log
\mathbb E_{\bar b}
\left[
e^{-sE_*(L)}
\right]
=
-c_C.
\end{equation}
\end{theorem}

The theorem exhibits the quadratic balance
\[
Z_{s,L}^{\mathrm{cap}}
=
\exp\{c_CL^2+o(L^2)\},
\qquad
\mathbb E_{\bar b}
\left[
e^{-sE_*(L)}
\right]
=
\exp\{-c_CL^2+o(L^2)\}.
\]
Thus \(E_*(L)\) is the Gaussian functional canonically paired with
the capacity-profile sector of the matching kernel: the Poisson
energy gain and the Gaussian Cameron--Martin cost cancel at the same
quadratic coefficient.

The connection with the original functional is given by
\begin{equation}
\label{eq:profile-shifted-gibbs-factorization}
E_*(L)
=
E\,B_L,
\qquad
B_L
:=
\int_S e^{Lh_*(x)}\,P_{\bar b}(dx).
\end{equation}
If \(h_*\equiv1\) on \(S\), then \(B_L=e^L\) deterministically, so
\eqref{eq:profile-shifted-laplace-asymptotic} becomes
\[
\lim_{L\to\infty}
\frac1{L^2}
\log
\mathbb E_{\bar b}
\left[
e^{-se^LE}
\right]
=
-c_C.
\]
If \(h_*\) is nonconstant, \(B_L\) remains random and coupled to
\(E\). In that case the theorem gives an exact transfer to the
equilibrium-adapted functional \(EB_L\), but not by itself to a
deterministic rescaling of \(E\). This is precisely the spatial
dependence that is lost under scalarization.

\subsection{The matching partition function in finite state space}
\label{sec:first-poissonian-correction}

In finite state space, the capacity-profile matching partition
function admits an expansion beyond the leading quadratic term
\(c_CL^2\). The capacity-optimal profile has total mass \(1/v_C\),
so realizing it at scale \(L\) requires asymptotically \(L/v_C\)
atoms. The cost of producing this many atoms under the reference
Poisson law gives the correction \(-\frac{L}{v_C}\log L\) to
\(\log Z_{s,L}^{\mathrm{cap}}\).

Let
\(S=\{1,\ldots,m\}\), \(\sigma=\sum_{i=1}^m\sigma_i\delta_i\), \(\sigma_i>0\), and write
\[
C=(C(i,j))_{1\le i,j\le m}.
\]
We identify a finite positive measure
\(\nu=\sum_{i=1}^m x_i\delta_i\)
with its mass vector
\(x=(x_1,\ldots,x_m)\in[0,\infty)^m\).
Under this identification,
\[
U^\nu(i)=(Cx)_i,
\qquad
I_C(\nu)=x^{\mathsf T}Cx.
\]
Let \(\mu_*\) be an equilibrium probability measure, identified with
its probability vector, and put
\[
h_*:=\frac{C\mu_*}{v_C},
\qquad
\nu_*:=\frac{\mu_*}{v_C}.
\]
For \(x\in[0,\infty)^m\), we have
\[
R_*(\nu) = R_*(x)
=
\max_{1\le i\le m}
\frac{(Cx)_i}{h_*(i)}.
\]
Let
\(N_s=(N_{s,1},\ldots,N_{s,m})\), 
where the coordinates are independent Poisson random variables with
respective means \(s\sigma_i\). Thus \(N_{s,i}\) is the number of
atoms at the point \(i\), and
\[
|N_s|_1
:=
\sum_{i=1}^mN_{s,i}
\]
is the total number of atoms. In these coordinates,
\[
Z_{s,L}^{\mathrm{cap}}
=
\mathbb E
\left[
\exp\left\{
\frac12N_s^{\mathsf T}CN_s
\right\}
\mathbf1_{\{R_*(N_s)\le L\}}
\right].
\]

\begin{theorem}
\label{thm:poisson-correction}
Assume that \(C\) is symmetric, nonnegative definite and entrywise
nonnegative, and that \(0<v_C<\infty\). Set
\[
\mathcal D_*:=\{x\in[0,\infty)^m:R_*(x)\le1\}.
\]
Suppose that \(\nu_*=\mu_*/v_C\) is the unique maximizer of
\(x\mapsto x^{\mathsf T}Cx\) over \(\mathcal D_*\). Then, uniformly for \(s\) in compact subsets
of \((0,\infty)\),
\begin{equation}
\label{eq:poisson-expansion}
\log Z_{s,L}^{\mathrm{cap}}
=
c_CL^2
-
\frac{L}{v_C}\log L
+
o(L\log L).
\end{equation}
Equivalently, for every \(0<s_0<s_1<\infty\),
\begin{equation}
\label{eq:poisson-correction}
\lim_{L\to\infty}
\sup_{s\in[s_0,s_1]}
\left|
\frac{
\log Z_{s,L}^{\mathrm{cap}}-c_CL^2
}{
L\log L
}
+
\frac1{v_C}
\right|
=
0.
\end{equation}
\end{theorem}

The expansion of \(Z_{s,L}^{\mathrm{cap}}\) separates two scales.
The term \(c_CL^2\) is the covariance-energy gain identified by the
Poisson Gibbs principle. The correction
\(-\frac{L}{v_C}\log L\) comes from the probability of producing
approximately \(L/v_C\) atoms under a reference Poisson law with
intensity of order one.

Recall the exponential functional shifted along the equilibrium profile,
\[
E_*(L):=\int_S e^{\bar b(x)+Lh_*(x)}\,\sigma(dx).
\]
The transfer inequality
\[
Z_{s,L}^{\mathrm{cap}}\,
\mathbb E_{\bar b}[e^{-sE_*(L)}]
\le e^{-s\sigma(S)}
\]
turns the Poisson correction into an upper bound on the Gaussian
side. The next theorem shows that this bound is sharp at the
\(L\log L\) scale.
Thus the logarithms of the two factors in the transfer inequality
cancel through order \(L\log L\). The theorem also identifies the
order-\(L\) term on the Gaussian side, which depends on how the
equilibrium mass is distributed relative to the reference measure.

\subsection{From the matching partition function to the equilibrium-drift transform}
\label{sec:poisson-correction-joint-transform}

The equilibrium drift is generated by the Gaussian coordinate
\[
Z_*:=\int_S\bar b\,d\nu_*,
\qquad
\nu_*:=\frac{\mu_*}{v_C}.
\]
The Cameron--Martin formula gives
\[
\mathbb E[e^{LZ_*-sE}]
=
e^{c_CL^2}\mathbb E[e^{-sE_*(L)}].
\]
The matching-transfer inequality therefore yields
\begin{equation}
\label{eq:joint-transform-poisson-bound}
\log\mathbb E[e^{LZ_*-sE}]
\le
c_CL^2-\log Z_{s,L}^{\mathrm{cap}}-s\sigma(S).
\end{equation}
In finite state space, the first Poissonian correction bounds the
right-hand side by \[(L/v_C)\log L+o(L\log L).\] The next theorem
shows that this coefficient is attained and identifies the term
of order \(L\).

\begin{theorem}
\label{thm:poisson-correction-joint-transform}
Assume the hypotheses of Theorem~\ref{thm:poisson-correction}.
Write \(\sigma_i=\sigma(\{i\})\) and \(\nu_{*,i}=\nu_*(\{i\})\)
for \(i\in S=\{1,\ldots,m\}\). Then, for every fixed \(s>0\),
\begin{equation}
\label{eq:joint-transform-linear-correction}
\log\mathbb E[e^{LZ_*-sE}]
=
\frac{L}{v_C}\log L
+
L\sum_{i:\nu_{*,i}>0}
\nu_{*,i}
\left(\log\frac{\nu_{*,i}}{s\sigma_i}-1\right)
+o(L).
\end{equation}
\end{theorem}

The coefficient of \(L\) in
\eqref{eq:joint-transform-linear-correction} has an entropy form.
Writing \(\widehat\sigma_i:=\sigma_i/\sigma(S)\) and using
\(\nu_{*,i}=\mu_{*,i}/v_C\), we obtain
\[
\sum_{i:\nu_{*,i}>0}
\nu_{*,i}\left(\log\frac{\nu_{*,i}}{s\sigma_i}-1\right)
=
\frac{1}{v_C}
\left[
D(\mu_*\Vert\widehat\sigma)
-\log\bigl(sv_C\sigma(S)\bigr)-1
\right],
\]
where
\[
D(\mu_*\Vert\widehat\sigma)
=
\sum_{i:\mu_{*,i}>0}
\mu_{*,i}\log\frac{\mu_{*,i}}{\widehat\sigma_i}.
\]
Thus the \(L\log L\) term depends on the total equilibrium mass
\(1/v_C\), while the term of order \(L\) also reflects how that mass
is distributed relative to the reference measure.

When the equilibrium measure has full support \(h_*=\mathbf1\) and
\(E_*(L)=e^LE\). After recentering the field by \(\log L\), the
Laplace exponent is governed at order \(L\) by the profile
\[
g_i=\log\frac{\nu_{*,i}}{s\sigma_i},
\qquad i=1,\ldots,m,
\]
which maximizes
\(\sum_i\nu_{*,i}g_i-s\sum_i\sigma_i e^{g_i}\).
The joint-transform expansion therefore gives an order-\(L\)
refinement of the Laplace asymptotic for \(E\). The next theorem
also identifies the order-\(t\) term in its lower-tail asymptotic.

\begin{theorem}
\label{thm:refined-finite-state-asymptotics}
Assume that \(C\) is positive definite and entrywise nonnegative, and
that the equilibrium measure
\(\mu_*=(\mu_{*,1},\ldots,\mu_{*,m})\) has full support:
\(\mu_{*,i}>0\), \(i=1,\ldots,m\).
Then
\(h_*=\mathbf1\), \(\nu_*:=\frac{\mu_*}{v_C}=C^{-1}\mathbf1\).

Write \(\nu_{*,i}\) for the coordinates of \(\nu_*\).
For every fixed \(s>0\),
\begin{equation}
\label{eq:refined-finite-state-laplace}
\log\mathbb E\left[e^{-se^LE}\right]
=
-c_CL^2
+\frac{L}{v_C}\log L
+L\Gamma_s
+o(L),
\end{equation}
where
\begin{equation}
\label{eq:finite-state-linear-laplace-coefficient}
\Gamma_s
:=
\sum_{i=1}^m
\nu_{*,i}
\left(
\log\frac{\nu_{*,i}}{s\sigma_i}-1
\right).
\end{equation}
Moreover,
\begin{equation}
\label{eq:refined-finite-state-tail}
\log\mathbb P(E\le e^{-t})
=
-c_Ct^2+t\Lambda+o(t),
\end{equation}
where
\begin{equation}
\label{eq:finite-state-linear-tail-coefficient}
\Lambda
:=
\sum_{i=1}^m
\nu_{*,i}
\log\frac{\mu_{*,i}}{\sigma_i}.
\end{equation}
\end{theorem}

\begin{remark}
The finite-state expansions show that the matching transfer is sharp
at the \(L\log L\) scale. Under the reference Poisson law, realizing
the equilibrium occupation count of approximately \(L/v_C\) atoms
contributes \(-\frac{L}{v_C}\log L\) to
\(\log Z_{s,L}^{\mathrm{cap}}\). On the Gaussian side,
\eqref{eq:refined-finite-state-laplace} gives the correction
\(+\frac{L}{v_C}\log L\). Thus the logarithms of the two factors in
the transfer inequality cancel through order \(L\log L\).
This cancellation gives a Poisson interpretation of the Gaussian
Laplace correction.

To compare the Gaussian coefficients with the literature on
dependent lognormal sums, write \(E=\sum_i e^{Y_i}\), where
\(Y_i=\bar b(i)+\log\sigma_i\). In the positive-definite,
full-support case, the order-\(t\) coefficient in
\eqref{eq:refined-finite-state-tail} agrees with the one obtained
from \cite[Lemma~1]{GulisashviliTankov2016}. The coefficients in
\eqref{eq:refined-finite-state-laplace} can likewise be extracted
from the saddle-point formula of \cite{LaubEtAl2016} at
\(\theta=se^L\).
\end{remark}

\subsection{The equilibrium-drift transform on compact spaces}
\label{sec:compact-space-joint-transform}

The finite-state calculation links the Poisson occupation cost to
the \(L\log L\) term of the equilibrium-drift transform. It also
expresses the order-\(L\) Gaussian coefficient in terms of the
relative entropy of the equilibrium measure. We now show that this
entropy formula persists on compact spaces under additional RKHS
hypotheses.

The link with matching is the finite-\(L\) inequality
\[
\log Z_{s,L}^{\mathrm{cap}}
+
\log\mathbb E[e^{LZ_*-sE}]
\le c_CL^2-s\sigma(S),
\qquad
Z_*=\int_S\bar b\,d\nu_*,
\]
which follows from \eqref{eq:capacity-profile-matching-balance}
and \eqref{eq:profile-shifted-cameron-martin}. In finite state
space, the Poisson expansion bounds the joint transform from
above. Here we compute the joint transform directly on \(C(S)\)
and use the same inequality to bound the partition function.

Let \(\widehat\sigma:=\sigma/\sigma(S)\). For probability measures
\(\mu\) and \(\rho\) on \(S\), write \(D(\mu\Vert\rho)\) for the
relative entropy of \(\mu\) with respect to \(\rho\), defined by
\[
D(\mu\Vert\rho):=
\begin{cases}
\displaystyle\int_S r\log r\,d\rho,
& \mu\ll\rho,\quad r=\dfrac{d\mu}{d\rho},\\[2mm]
+\infty, & \text{otherwise},
\end{cases}
\]
with the convention \(0\log 0=0\).

\begin{theorem}
\label{thm:compact-space-joint-transform}
Assume the standing capacity hypotheses with \(0<v_C<\infty\).
Let \(S\) be compact metric and let \(\bar b\) have continuous
sample paths. Suppose that
\[
1\in\mathcal H_C,
\qquad
\overline{\mathcal H_C}^{\,\|\cdot\|_\infty}=C(S),
\qquad
D(\mu_*\Vert\widehat\sigma)<\infty,
\quad
\widehat\sigma:=\frac{\sigma}{\sigma(S)}.
\]
Then, for every fixed \(s>0\),
\begin{equation}
\label{eq:compact-space-joint-transform}
\log\mathbb E[e^{LZ_*-sE}]
=
\frac{L}{v_C}\log L+L\Gamma_s+o(L),
\end{equation}
where
\[
\Gamma_s
:=
\frac1{v_C}\left[
D(\mu_*\Vert\widehat\sigma)
-\log\bigl(sv_C\sigma(S)\bigr)-1
\right].
\]
Consequently,
\[
\log\mathbb E[e^{-sE_*(L)}]
=
-c_CL^2+\frac{L}{v_C}\log L+L\Gamma_s+o(L),
\]
and the capacity-profile partition function satisfies
\begin{equation}
\label{eq:compact-space-partition-upper}
\limsup_{L\to\infty}
\frac{\log Z_{s,L}^{\mathrm{cap}}
      -c_CL^2+(L/v_C)\log L}{L}
\le -\Gamma_s.
\end{equation}
\end{theorem}

Finally, we recall our main result for the tail probability of $E^{-1}$, that is Theorem \ref{thm:refined-compact-space-tail}.

\begin{theorem}
%\label{thm:refined-compact-space-tail}
Assume \(0<v_C<\infty\).
Let \(S\) be compact metric and let \(\bar b\) have continuous
sample paths. Suppose that
\[
\overline{\mathcal H_C}^{\,\|\cdot\|_\infty}=C(S),
\qquad
D(\mu_*\Vert\widehat\sigma)<\infty,
\qquad
\widehat\sigma:=\frac{\sigma}{\sigma(S)}.
\]
Then, as \(t\to\infty\),
\begin{equation}
%\label{eq:refined-compact-space-tail}
\log\mathbb P(E\le e^{-t})
=
-c_Ct^2+t\Lambda+o(t),
\qquad
\Lambda:=
\frac1{v_C}
\left[D(\mu_*\Vert\widehat\sigma)-\log\sigma(S)\right].
\end{equation}
\end{theorem}

\section{Equilibrium geometry and the choice of matching envelope}
\label{sec:classification-quadratic-regime}

In the quadratic regime \(0<v_C<\infty\), the equilibrium measure
provides a criterion for choosing the resolution of matching. Its
potential
\[
U^{\mu_*}(x)=\int_S C(x,y)\,\mu_*(dy)
\]
is the equilibrium average of the covariance sections \(C(\cdot,y)\).
Constancy of this average determines whether scalar reinforcement
recovers the capacity coefficient. For additive matching, the
corresponding condition concerns the individual sections. The Poisson
Gibbs principle addresses a further question: which positive
configurations generate the optimal potential?

\subsection{Which kernels require profile matching?}

For \(\mu\in\mathcal M_1(S)\), write
\[
M_C(\mu):=\sup_{x\in S}U^\mu(x),
\qquad
M_C^{\mathrm{add}}(\mu)
:=\int_S\sup_{x\in S}C(x,y)\,\mu(dy).
\]
The scalar envelope takes the maximum after averaging the sections.
The additive envelope takes their individual maxima before averaging.
For either choice \(M\), the corresponding quadratic coefficient is
the supremum of \(I_C(\mu)/(2M(\mu)^2)\). Since
\[
v_C\le I_C(\mu)\le M_C(\mu)\le M_C^{\mathrm{add}}(\mu),
\]
we obtain
\begin{equation}
\label{eq:classification-coefficient-hierarchy}
a_C^{\mathrm{add}}\le a_C^*\le c_C.
\end{equation}
Moreover,
\[
\frac{I_C(\mu)}{2M(\mu)^2}
\le \frac{1}{2M(\mu)}
\le c_C.
\]
Equality holds precisely when \(I_C(\mu)=M(\mu)=v_C\).
The relevant suprema are attained by weak compactness of
\(\mathcal M_1(S)\) and continuity of the energy and the envelopes.
This yields three classes.

\begin{enumerate}
\item \emph{The kernel has a constant covariance section.}
In this case \(a_C^{\mathrm{add}}=a_C^*=c_C\).
Equivalently, there is an equilibrium measure supported on points
\(y\) for which \(C(\cdot,y)\) is constant on \(S\).

Indeed, additive exactness gives an equilibrium measure \(\mu_*\)
with \(M_C^{\mathrm{add}}(\mu_*)=v_C\). The equilibrium inequality
\(U^{\mu_*}\ge v_C\) then yields \(U^{\mu_*}\equiv v_C\). For each
\(x\in S\),
\[
\int_S\left[\sup_{z\in S}C(z,y)-C(x,y)\right]\mu_*(dy)=0.
\]
The integrand is continuous and nonnegative, so it vanishes on
\(\operatorname{supp}\mu_*\). Since \(x\) is arbitrary, each section
indexed by that support is constant on \(S\).

Conversely, suppose \(C(\cdot,y_0)\equiv k\) for some \(y_0\in S\).
For every probability measure \(\mu\), the mixed energy of
\(\mu\) and \(\delta_{y_0}\) is \(k\), and
\(I_C(\delta_{y_0})=k\). Hence
\[
I_C(\mu)=k+I_C(\mu-\delta_{y_0})\ge k.
\]
Thus \(\delta_{y_0}\) is an equilibrium measure, \(v_C=k\), and
\(M_C^{\mathrm{add}}(\delta_{y_0})=v_C\).

\item \emph{The equilibrium average is constant and every covariance
section is nonconstant.}
In this case \(a_C^{\mathrm{add}}<a_C^*=c_C\). Indeed, scalar
exactness is equivalent to \(M_C(\mu_*)=v_C\) for some equilibrium
measure. Since \(U^{\mu_*}\ge v_C\), this is equivalent to
\(U^{\mu_*}\equiv v_C\). The equilibrium potential is independent
of the choice of equilibrium measure, by uniqueness of the optimal
RKHS profile.

In particular, a full-support equilibrium measure guarantees
scalar exactness. Its potential equals \(v_C\) on its support,
which is then all of \(S\). Additive exactness is determined by
the separate condition in item~1.

\item \emph{The equilibrium average is nonconstant.}
In this case \(a_C^*<c_C\). The exact profile kernel retains
the interaction of \(U^\eta\) with the Gaussian Gibbs measure
through \(\mathcal A(\eta,P_{\bar b})\). The equilibrium potential
determines the spatial profile to retain:
\[
h_*=\frac{U^{\mu_*}}{v_C},
\qquad
\nu_*=\frac{\mu_*}{v_C},
\qquad
U^{\nu_*}=h_*.
\]
The pair \((-h_*,\nu_*)\) attains \(c_C\) in the joint profile
variational problem. The associated transfer controls
\(E_*(L)=\int_S e^{\bar b+Lh_*}\,d\sigma\). In the first two
classes \(h_*\equiv1\), so this functional reduces to \(e^LE\).
\end{enumerate}

A common maximizer of the sections in a given Poisson configuration
makes the two scalar envelopes coincide for that configuration.
The classification above concerns the optimized coefficients:
additive exactness requires a constant section, whereas scalar
exactness requires only a constant equilibrium average.

\subsection{Which configurations realize the equilibrium potential?}

The envelope classification depends on the shape of the equilibrium
potential. The Gibbs analysis depends also on how that potential can
be represented. Under the capacity-profile tilt, the zero set of the
rate function is
\[
\{\nu\in\mathcal M_+(S):\mathcal J_*(\nu)=0\}
=
\{\nu\in\mathcal M_+(S):U^\nu=h_*\}.
\]
Indeed, for \(\nu\in\mathcal D_*\), integration of
\(U^\nu\le h_*\) against \(\nu\) and the RKHS Cauchy--Schwarz
inequality give
\[
\|U^\nu\|_{\mathcal H_C}^2
\le
\langle U^\nu,h_*\rangle_{\mathcal H_C}
\le
\|U^\nu\|_{\mathcal H_C}\|h_*\|_{\mathcal H_C}.
\]
If \(\mathcal J_*(\nu)=0\), both squared norms equal \(2c_C\),
so equality forces \(U^\nu=h_*\). Conversely, \(U^\nu=h_*\)
gives \(R_*(\nu)=1\) and \(I_C(\nu)=2c_C\).

If \(h_*\) has a unique positive representation, the tilt
concentrates exponentially around \(\nu_*=\mu_*/v_C\) by
Corollary~\ref{cor:poissonian-capacity-selection}. The selected
configurations contain asymptotically \(L/v_C\) atoms, and their
empirical distribution approaches \(\mu_*\). If several positive
measures generate \(h_*\), the quadratic rate assigns each of
them zero cost. In that case the quadratic analysis identifies
the displacement, and finer scales can distinguish its
representations.

This distinction persists even when a scalar envelope recovers
\(c_C\). In finite state space under uniqueness, the correction
\(-\frac{L}{v_C}\log L\) in \(\log Z_{s,L}^{\mathrm{cap}}\)
records the Poisson cost of producing the selected count. The
opposite correction in the equilibrium-drift Laplace transform
shows how this cost enters the Gaussian side of the transfer.

\section{Proofs}

\begin{proof}(of Proposition \ref{prop:scalar-reinforced-reduction})
By the definition of \(\bar M_s\),
\[
h(x;\eta_s)\le \bar M_s,
\qquad x\in X.
\]
Consequently,
\[
\int_Xe^{\bar b(x)+h(x;\eta_s)}\,\sigma(dx)
\le
e^{\bar M_s}E.
\]
Substitution into 
\eqref{eq:master-id} gives
\[
e^{-s\sigma(X)}
\ge
\mathbb E_{\eta_s}\mathbb E_{\bar b}\left[
\exp\left\{
\frac12\langle\eta_s,C\eta_s\rangle
-se^{\bar M_s}E
\right\}
\right].
\]
Applying an elementary identity
\begin{equation}
  \label{012710-26}
e^{-aE}
=
E\int_0^\infty e^{-uE}\mathbf 1_{\{a<u\}}\,du,\quad  a, \,E>0,
\end{equation}
with \(a=se^{\bar M_s}\), multiplying by
\(\psi(s)\), integrating with respect to \(s\in(0,+\infty)\),  yields
\begin{align}
  \label{022710-26}
\int_0^\infty e^{-s\sigma(X)}\psi(s)\,ds
&\ge
\mathbb E_{\bar b}\left[
E\int_0^\infty e^{-uE}
\int_0^\infty
\psi(s)
\mathbb E_{\eta_s}\left[
e^{\frac12\langle\eta_s,C\eta_s\rangle}
\mathbf 1_{\{se^{\bar M_s}<u\}}
\right]ds\,du
\right]
\\
&=
\mathbb E_{\bar b}\left[
E\int_0^\infty
e^{-uE}\bar K^{\mathrm{rein}}(u;\psi)\,du
\right].\notag
\end{align}
Using the fact that  
\(
h(x;\eta_s)\ge \ubar M_s\)
for \( x\in X
\) we conclude that
\[
\int_Xe^{\bar b(x)+h(x;\eta_s)}\,\sigma(dx)
\ge
e^{\ubar M_s}E.
\]
From \eqref{eq:master-id} we get
\[
e^{-s\sigma(X)}
\le
\mathbb E_{\eta_s}\mathbb E_{\bar b}\left[
\exp\left\{
\frac12\langle\eta_s,C\eta_s\rangle
-se^{\ubar M_s}E
\right\}
\right].
\]
The identity \eqref{012710-26} and an argument analogous to
\eqref{022710-26} lead to the second inequality of \eqref{eq:scalar-reinforced-reduction}.
\end{proof}

\begin{proof}(of Corollary {cor:reinforced-kernel-transfer})
From the first inequality of \eqref{eq:scalar-reinforced-reduction} we get
\begin{equation}
\label{eq:abstract-original-kernel-reduction}
A_\psi
\ge
\mathbb E_{\bar b}\left[
E\int_0^\infty
e^{-uE}\bar K^{\mathrm{rein}}(u;\psi)\,du
\right].
\end{equation}
Since
\(u\mapsto\bar  K^{\mathrm{rein}}(u;\psi)\) is nondecreasing, we have
\[
\begin{aligned}
A_\psi
&\ge
\mathbb E_{\bar b}\left[
\mathbf 1_{\{E\le e^{-t}\}}
E\int_{E^{-1}}^{2E^{-1}}
e^{-uE}\bar K^{\mathrm{rein}}(u;\psi)\,du
\right]\\
&
\ge
e^{-2}
\mathbb E_{\bar b}\left[
\mathbf 1_{\{E\le e^{-t}\}}\bar 
K^{\mathrm{rein}} (E^{-1}; \psi)
\right]\ge
e^{-2}\bar K^{\mathrm{rein}}  (e^t; \psi)
\mathbb P_{\bar b}(E\le e^{-t}).
\end{aligned}
\]
Consequently,
\begin{equation}
  \label{eq:EK}
\mathbb P_{\bar b}(E\le e^{-t})
\le
e^2A_\psi
\bar K^{\mathrm{rein}}(e^t;\psi)^{-1}.
\end{equation}
In view of
\eqref{eq:reinforced-kernel-growth-transfer},
this proves \eqref{eq:reinforced-left-tail-transfer}.

Concerning \eqref{eq:reinforced-left-tail-transfer-a}, from the second
inequality of \eqref{eq:scalar-reinforced-reduction} and the fact that
$u\mapsto\ubar  K^{\mathrm{rein}}(u;\psi)$ is nondecreasing, we get
\[
\begin{aligned}
A_\psi
&\le
\mathbb E_{\bar b}\left[
\mathbf 1_{\{E\le e^{-t}\}}
E\int_{E^{-1}}^{2E^{-1}}
e^{-uE}\bar K^{\mathrm{rein}}(u;\psi)\,du
\right]\\
&
\le
e^{-1}
\mathbb E_{\bar b}\left[
\mathbf 1_{\{E\le e^{-t}\}}\ubar 
K^{\mathrm{rein}} (2E^{-1}; \psi)
\right]\le
e^{-1}\ubar K^{\mathrm{rein}}  (2e^t; \psi)
\mathbb P_{\bar b}(E\le e^{-t}).
\end{aligned}
\]
In light of  \eqref{eq:reinforced-kernel-growth-transfer-a} this proves \eqref{eq:reinforced-left-tail-transfer-a}.

We next establish the negative-moment estimate. Fix
\(\varepsilon\in(0,\bar a)\). By
\eqref{eq:reinforced-kernel-growth-transfer}, there exists
\(\bar T_\varepsilon>0\) such that
\[
\mathbb P_{\bar b}(E\le e^{-t})
\le
\exp\{-(\bar a-\varepsilon)t^2\},
\qquad t\ge \bar T_\varepsilon.
\]
Set
\(
Y:=\big(\log E^{-1}\big)_+.
\)
Since \(E^{-p}\le1\) on \(\{E\ge1\}\), we have
\[
\mathbb E_{\bar b}[E^{-p}]
\le
1+\mathbb E_{\bar b}[e^{pY}].
\]
Furthermore, 
\begin{equation}
  \label{032710-26}
\mathbb P_{\bar b}[ E\ge 1]+ \mathbb E_{\bar b}[E^{-p},\,E\le 1]=\mathbb E_{\bar b}[e^{pY}]
=
1+p\int_0^\infty e^{pt}\mathbb P_{\bar b}(Y>t)\,dt.
\end{equation}
Since, for $t>0$, 
\begin{equation}
  \label{042710-26}
\{Y>t\}
=
\{E<e^{-t}\}
=
\{E\le e^{-t}\},
\end{equation}
it follows that
\[
\begin{aligned}
\mathbb E_{\bar b}[E^{-p}]
&\le
1+
p\int_0^\infty
e^{pt}\mathbb P_{\bar b}(E\le e^{-t})\,dt\\
&\le
1+
p\int_0^{\bar T_\varepsilon}e^{pt}\,dt
+
p\int_{\bar T_\varepsilon}^\infty
e^{pt-(\bar a-\varepsilon)t^2}\,dt\\
&\le
1+e^{p\bar T_\varepsilon}
+
p\int_{-\infty}^\infty
e^{pt-(\bar a-\varepsilon)t^2}\,dt\\
&=
1+e^{p\bar T_\varepsilon}
+
p\sqrt{\frac{\pi}{\bar a-\varepsilon}}
\exp\left\{
\frac{p^2}{4(\bar a-\varepsilon)}
\right\}.
\end{aligned}
\]
Hence
\[
\limsup_{p\to\infty}
\frac1{p^2}\log\mathbb E_{\bar b}[E^{-p}]
\le
\frac1{4(\bar a-\varepsilon)}.
\]
Letting \(\varepsilon\downarrow0\) proves
\eqref{eq:reinforced-moment-transfer}.

Concerning \eqref{eq:reinforced-moment-transfer-a}
fix
\(\varepsilon\in(0,\ubar a)\). By
\eqref{eq:reinforced-kernel-growth-transfer-a}, there exists
\(\ubar T_\varepsilon>0\) such that
\[
\mathbb P_{\bar b}(E\le e^{-t})
\ge
\exp\{-(\ubar a+\varepsilon)t^2\},
\qquad t\ge \ubar T_\varepsilon.
\]
Therefore, for some $C_\eps>0$ we have
\begin{equation}
  \label{052710-26} 
\mathbb P_{\bar b}(E\le e^{-t})
\ge
C_\eps\exp\{-(\ubar a+\varepsilon)t^2\},
\qquad t\ge 0.
\end{equation}

Since $\mathbb P_{\bar b}(Y>t) =\mathbb P_{\bar b}(E\le e^{-t})$, from
\eqref{032710-26} and \eqref{052710-26}  we write
\[ 
\begin{aligned}
&1+\mathbb E_{\bar b}[E^{-p},\,E<1]
=
1+\mathbb E_{\bar b}[e^{pY},\,Y>0]=p\int_0^\infty e^{pt}\mathbb P_{\bar b}(Y>t)\,dt
\\
&
=p\int_0^\infty
e^{pt}\mathbb P_{\bar b}(E\le e^{-t})\,dt \ge
pC_\eps\int_{0}^\infty
e^{pt-(\ubar a+\varepsilon)t^2}\,dt\\
&\ge
\frac{p}{2}C_\eps \int_{-\infty}^\infty
e^{pt-(\ubar a+\varepsilon)t^2}\,dt=\frac{p}{2}C_\eps \sqrt{\frac{\pi}{\ubar a+\varepsilon}}
\exp\left\{
\frac{p^2}{4(\ubar a+\varepsilon)}
\right\}.
\end{aligned}
\]
From here we conclude that
\begin{equation}
  \label{eq:reinforced-moment-transfer-b}
  \begin{split}
&\liminf_{p\to\infty}
\frac1{p^2}\log\mathbb E_{\bar b}[E^{-p}]=\liminf_{p\to\infty}
\frac1{p^2}\log\mathbb E_{\bar b}[E^{-p},\,E<1]
\\
&=\liminf_{p\to\infty}
\frac1{p^2}\log\Big(\mathbb E_{\bar b}[E^{-p},\,E<1]+1\Big)\ge \frac{1}{4(\ubar a+\varepsilon)} 
\end{split}
\end{equation}
and \eqref{eq:reinforced-moment-transfer-a} follows.
\end{proof}

\subsubsection*{Proof of Theorem (\ref{eq:reinforced-general-kernel-growth})}
From the definition of \(\bar a_C^*(S)\) we have
\begin{equation}
\label{eq:reinforced-general-energy-envelope-bound}
\frac12\langle\eta_s,C\eta_s\rangle\le \bar a_C^*(S)\bar M_s^2.
\end{equation}
For \(s\in[1,2]\),
\[
\bar M_s<\log(u/s)\le\log u,\quad \mbox{on } \quad \{se^{\bar M_s}<u\}.
\]
Note that then \(\log u\ge\log 2>0\). Hence, by
\eqref{eq:reinforced-general-kernel} and \eqref{eq:reinforced-general-energy-envelope-bound},
\begin{align*}
\bar K^{\mathrm{rein}}(u)\le \int_1^2\mathbb E_{\eta_s}\left[
\exp\left\{\bar a_C^*(S)\bar M_s^2\right\}
\mathbf 1_{\{se^{\bar M_s}<u\}}\right]\le \exp\{\bar a_C^*(S)(\log u)^2\},
\end{align*}
and therefore
\begin{equation}
\label{eq:reinforced-general-upper-growth}
\limsup_{u\to\infty}
\frac{\log \bar K^{\mathrm{rein}}(u)}{(\log u)^2}\le \bar a_C^*(S).
\end{equation}

To prove that
\begin{equation}
\label{eq:reinforced-general-lower-growth}
\liminf_{u\to\infty}
\frac{\log \bar K^{\mathrm{rein}}(u)}{(\log u)^2}\ge \bar a_C^*(S).
\end{equation}
we shall need the following result.
\begin{lemma}
  \label{lm012210-26}
  Suppose that $\mu\in\mathcal M_1(S)$ is such that $\bar a_C(\mu)>0$. Then
  for any $\varepsilon\in(0, I_C(\mu))$ there exists  $u_0\ge 10
  \exp\left\{\bar M_C(\mu)+ I_C(\mu) +1 \right\}$ such that for any
  $u\ge u_0$ and $s\in[1,2]$ there exists an event $A(u,s)\in {\cal
    F}_{\eta}$ such that 
       \begin{equation}
         \label{042210-26a}
         \begin{split}
           & \bar M_C(\eta_s)\le  N\big(\bar M_C(\mu)+\varepsilon\big)
           \quad\mbox{and} \quad
           I_C(\eta_s)\ge N^2\big(I_C(\mu)-\varepsilon\big) ,\quad\mbox{where}\\
           &
          N=\left\lfloor\frac{\log\Big(\frac{u}{2}\Big)-1}{\bar M_C(\mu)+\varepsilon}\right\rfloor, \quad \eta_s \in A(u,s). 
           \end{split}
         \end{equation}
    % \begin{equation}
%       \label{042210-26}
%       \begin{split}
%         &se^{M_C(\eta_s)}\le u\quad\mbox{and}\\
%         &
%         \\
% &      \frac{M_C^2(\eta_s)}{2I_C(\eta_s)}\ge a_C(\mu)-\varepsilon,\quad
% \eta_s \in A(u,s).
% \end{split}
%     \end{equation}
  
                 In addition,
         there exists $C>0$ such that
       \begin{equation}
      \label{052210-26}
      -\log\mathbb P_{\eta_s}(A(u,s))\le C\log u\log_2 u,\quad u\ge u_0,
  \, s\in[1,2].
\end{equation}
Here $\log_2u:=\log(\log u)$.
\end{lemma}
Before showing the result we show how to apply it to end the proof of
the theorem.

Fix
\(
  \varepsilon\in(0, \bar a_C^*(S))\) and suppose that
$u_m\to+\infty$ is such that
\begin{equation}
\label{022210-26}
\lim_{m\to\infty}
\frac{\log \bar K^{\mathrm{rein}}(u_m)}{(\log u_m)^2}=\liminf_{u\to\infty}
\frac{\log \bar K^{\mathrm{rein}}(u)}{(\log u)^2} .
\end{equation}   By the definition of \(\bar a_C\) and the
homogeneity of the variational quotient, there exists
\(\mu\in\mathcal M_1(S)\), with \(\bar M_C(\mu)>0\), such that
\begin{equation}
\label{eq:reinforced-near-optimizer}
\bar a_C(\mu)
\ge \bar a_C^*(S)-\varepsilon.
\end{equation}
Suppose also that $\varepsilon<I_C(\mu)$.
 Let  $A(u_m,s)$ be the event as in the statement of Lemma
 \ref{lm012210-26}.
 For $\eta_s\in A(u_m,s)$ we can write by \eqref{042210-26a} that
 \[
   \frac12I_C(\eta_s)\ge \bar a_{C,\eps}(\mu) N^2\big(\bar M_C(\mu)+\varepsilon\big)^2
 ,\quad\mbox{where} \quad
 \bar a_{C,\eps}(\mu) :=\frac{I_C(\mu)-\varepsilon}{2(\bar M_C(\mu)+\varepsilon)^2}.
\]
In addition, since $s\in[1,2]$,  we have, by \eqref{042210-26a},
$$
se^{\bar M_C(\eta_s)}\le s\exp\left\{ \log \Big(\frac{u_m}{2}\Big)-1
\right\}\le u_m.
$$
Therefore,  for $\eta_s\in A(u_m,s)$ 
\begin{align*}
 \int_1^2 \left[
\exp\left\{\frac12I_C(\eta_s)\right\}
\mathbf 1_{\{se^{\bar M_C(\eta_s)}<u_m\}}\right] ds\ge   
\exp\left\{a_{C, \varepsilon}(\mu) N^2\big(\bar M_C(\mu)+\varepsilon\big)^2\right\}.
\end{align*}
 Taking the expectation over $\eta_s$ we get, cf \eqref{eq:reinforced-general-kernel},
\begin{align*}
\log \bar K^{\mathrm{rein}}(u_m)
  &\ge a_{C, \varepsilon}(\mu) N^2\big(\bar M_C(\mu)+\varepsilon\big)^2-\inf_{s\in[1,2]}\log
    \bbP_{\eta_s}  [A(u_m,s)]\\
&=\bar a_{C, \varepsilon}(\mu) (\log u_m)^2
-O((\log u_m)\log\log u_m).
\end{align*}
The integer-part error is absorbed by the remainder. Hence, by
\eqref{022210-26} and \eqref{eq:reinforced-delta-choice}, we have
\[
\liminf_{u\to\infty}
\frac{\log\bar  K^{\mathrm{rein}}(u)}{(\log u)^2}
\ge\bar  a_{C, \varepsilon}(\mu)-\varepsilon .
\]
Letting \(\varepsilon\downarrow0\) proves
\eqref{eq:reinforced-general-kernel-growth}. The only thing to be
proved yet is Lemma \ref{lm012210-26}.

\subsubsection*{Proof of
  (\ref{eq:reinforced-general-kernel-growth-a})}
The proof of an upper bound
\begin{equation}
\label{eq:reinforced-general-upper-growth-a}
\limsup_{u\to\infty}
\frac{\log \ubar K^{\mathrm{rein}}(u)}{(\log u)^2}\le \ubar a_C^*(S)
\end{equation}
proceeds in the same way as that of
\eqref{eq:reinforced-general-upper-growth}, with replacement of $\bar
M_s$ by $\ubar M_s$ and
$\bar a_C^*(S)$ by  $\ubar a_C^*(S)$ .

To show that
\begin{equation}
\label{eq:reinforced-general-lower-growth-a}
\liminf_{u\to\infty}
\frac{\log \ubar K^{\mathrm{rein}}(u)}{(\log u)^2}\ge \ubar a_C^*(S)
\end{equation}
we shall need an analogue of Lemma \ref{lm012210-26} as follows.
\begin{lemma}
  \label{lm012210-26-a}
  Suppose that $\mu\in\mathcal M_1(S)$ is such that $\ubar a_C(\mu)>0$. Then
  for any $\varepsilon\in(0, I_C(\mu))$ there exists  $u_0\ge 10
  \exp\left\{\ubar M_C(\mu)+ I_C(\mu) +1 \right\}$ such that for any
  $u\ge u_0$ and $s\in[1,2]$ there exists an event $A(u,s)\in {\cal
    F}_{\eta}$ such that 
       \begin{equation}
         \label{042210-26a-a}
         \begin{split}
           & \ubar M_C(\eta_s)\le  N\big(\ubar M_C(\mu)+\varepsilon\big)
           \quad\mbox{and} \quad
           I_C(\eta_s)\ge N^2\big(I_C(\mu)-\varepsilon\big) ,\quad\mbox{where}\\
           &
          N=\left\lfloor\frac{\log\Big(\frac{u}{2}\Big)-1}{\ubar M_C(\mu)+\varepsilon}\right\rfloor, \quad \eta_s \in A(u,s). 
           \end{split}
         \end{equation}
                 In addition,
         there exists $C>0$ such that
       \begin{equation}
      \label{052210-26-a}
      -\log\mathbb P_{\eta_s}(A(u,s))\le C\log u\log_2 u,\quad u\ge u_0,
  \, s\in[1,2].
\end{equation}
\end{lemma}
Having this result we proceed with the proof of
\eqref{eq:reinforced-general-lower-growth-a} as in the case of
\eqref{eq:reinforced-general-lower-growth} replacing $\bar
M_s$ by $\ubar M_s$ and
$\bar a_C^*(S)$ by  $\ubar a_C^*(S)$.\qed

\subsection{Proofs of  Lemmas \ref{lm012210-26} and
  \ref{lm012210-26-a}}

\subsubsection{Proof of  Lemma \ref{lm012210-26}}
Since \(S\) is compact, finitely supported probability measures are
dense in \(\mathcal M_1(S)\) in the weak topology,  \cite[Chapter 8, Example 8.1.6(i)]{Bogachev2007}.
We may therefore choose a sequence
of finitely supported probability measures \((\nu_n)\) such that
\(
\nu_n\Rightarrow\mu,
\) as $n\to+\infty$.
Since \(C\) is continuous on the compact space \(S\times S\), the
  sequence of functions $x\mapsto \int_SC(x,y)\nu_n(dy)$ is
  equicontinuous on $X$.
  Weak
convergence of \((\nu_n)\) implies that \begin{equation}
\label{eq:reinforced-uniform-potential-convergence}
\lim_{n\to+\infty}\sup_{x\in X}
\left|
\int_SC(x,y)\,\nu_n(dy)
-
\int_SC(x,y)\,\mu(dy)
\right|
=0.
\end{equation} This in turn implies that
\[
\lim_{n\to+\infty}\I_C(\nu_n)= I_C(\mu).
\]
Moreover,
 from
\eqref{eq:reinforced-uniform-potential-convergence} we get that
\begin{equation}
  \label{012810-26}
\lim_{n\to+\infty}\bar M_C(\nu_n)= \bar M_C(\mu).
\end{equation}
Since \(\bar M_C(\mu)>0\), we   have
\[
\lim_{n\to+\infty}\bar a_C(\nu_n)
=
\bar a_C(\mu).
\]
Thus, for any $\varepsilon\in\big(0, (I_C(\mu)/10)\wedge 1\big)$ we can find a finitely supported
probability measure \(\nu \)   written as
\begin{equation}
\label{eq:reinforced-discrete-near-optimizer}
\nu=\sum_{j=1}^kq_j\delta_{y_j},
\qquad
q_j>0,\quad y_j\in S,\quad\sum_{j=1}^kq_j=1,
\end{equation}
and choose
\(\delta\in(0,\varepsilon)\) so small that
\begin{equation}
\label{eq:reinforced-delta-choice}
   I_\nu-\delta \ge I_C(\mu)-\varepsilon \quad\mbox{and}\quad
     \bar M_\nu+\delta \le \bar M_C(\mu)+\varepsilon .
\end{equation}
% where \(I_\nu:=I_C(\nu)\) and \(M_\nu:=M_C(\nu)\). 
% \begin{equation}
% \label{eq:reinforced-delta-choice}
%    I_\nu-\delta \ge I_C(\mu)-\varepslion \quad\mbox{and}\quad  \bar
%    M_\nu+\delta \le \bar M_C(\mu)+\varepslion 
% \end{equation}

Choose pairwise disjoint
open neighborhoods \(B_j\) of \(y_j\).
Uniform continuity of \(C\) permits us to choose these neighborhoods
and   \(\varrho>0\) so that every probability measure
\(\lambda\), supported on \(\bigcup_{j=1}^kB_j\) such that
\begin{equation}
\label{012210-26}
|\lambda(B_j)-q_j|\le\varrho,\qquad j=1,\ldots,k,
\end{equation}
satisfies
\begin{equation}
\label{eq:reinforced-neighborhood-approximations}
\bar M_C(\lambda)\le \bar M_\nu+\delta,
\qquad
I_C(\lambda)\ge I_\nu-\delta.
\end{equation}
Indeed, since the points \(y_1,\ldots,y_k\) are distinct and belong
to \(S=\operatorname{supp}\,\si\), they admit pairwise disjoint
open neighborhoods \(B_j\) satisfying \(\si(B_j)>0\), where, as we
recall, $s\si$ is the intensity measure of $\eta_s$.   By uniform
continuity of \(C\), the neighborhoods can be chosen sufficiently
small so that,
\begin{equation}
\label{eq:reinforced-cell-oscillation}
\sup_{\substack{x\in X\\y\in B_j}}
|C(x,y)-C(x,y_j)|
\le\frac{\delta}{10},
\qquad j=1,\ldots,k,
\end{equation}
and
\begin{equation}
\label{eq:reinforced-double-cell-oscillation}
\sup_{\substack{x\in B_i\\y\in B_j}}
|C(x,y)-C(y_i,y_j)|
\le\frac{\delta}{10},
\qquad i,j=1,\ldots,k.
\end{equation}

Let \(r_j:=\lambda(B_j)\). Since \(\lambda\) is supported on
\(\bigcup_{j=1}^kB_j\), we have \(\sum_jr_j=1\). Hence,  
\begin{align}
  \label{032810-26}
&\left|
U^\lambda(x)-U^\nu(x)
\right|
\le
\left|
\sum_{j=1}^k\int_{B_j}
\bigl(C(x,y)-C(x,y_j)\bigr)\,\lambda(dy)
\right|
\\
&\quad+
\left|
\sum_{j=1}^k(r_j-q_j)C(x,y_j)
\right|
 \le
\frac{\delta}{10}
+
\|C\|_\infty\sum_{j=1}^k|r_j-q_j|
 \le
\frac{\delta}{10}+k\|C\|_\infty\varrho,\quad x\in X.\notag
\end{align}
Consequently,
\begin{equation}
  \label{022810-26}
|\bar M_C(\lambda)-\bar M_C(\nu)|
\le
\frac{\delta}{10}+k\|C\|_\infty\varrho.
\end{equation}

Similarly, by \eqref{eq:reinforced-double-cell-oscillation} and the
fact that $\sum_{j=1}^kq_j=\sum_{j=1}^kr_j=1$ we get
\begin{align*}
\left|
I_C(\lambda)-I_C(\nu)
\right|
&\le
\frac{\delta}{10}
+
\|C\|_\infty
          \sum_{i,j=1}^k|r_ir_j-q_iq_j|\\
  &
    \le
\frac{\delta}{10}
+
2\|C\|_\infty
\sum_{i,j=1}^k\sum_{j=1}^k|r_j-q_j|\le \frac{\delta}{10}
+
2k\|C\|_\infty\varrho.
\end{align*}
Choosing  \(\varrho>0\)
such that $2k\|C\|_\infty\varrho<\frac{9\delta}{10}$ we conclude  \eqref{eq:reinforced-neighborhood-approximations}.

% \tk{G. H. Hardy and E. M. Wright, An Introduction to the Theory of Numbers. Sixth edition, Oxford University Press, 2008.
% See Chapter X, “Continued Fractions”,}

Let
\begin{equation}
  \label{Lu}
  L:=\log\Big(\frac{u}{2}\Big)-1 \quad\mbox{ and }\quad n_L:=N
  \end{equation}
 with $N$  given  in \eqref{042210-26a}. 
For all   \[
  L> (\bar M_C(\mu)+1) \vee \varrho^{-1},
\]
we have \(n_L\ge1\) and
\(n_L^{-1}\le\varrho\). We now choose nonnegative integers
\(n_{L,1},\ldots,n_{L,k}\) satisfying
\begin{equation}
\label{eq:reinforced-rounded-counts}
\sum_{j=1}^kn_{L,j}=n_L,
\qquad
\left|
\frac{n_{L,j}}{n_L}-q_j
\right|
\le\frac1{n_L},
\qquad j=1,\ldots,k.
\end{equation}
To do so, first set
\(
m_{L,j}:=\lfloor n_Lq_j\rfloor
\)
and define  
\(
r_L
:=
n_L-\sum_{j=1}^km_{L,j}.
\)
Since \(\sum_jq_j=1\), we have
\(
0\le r_L<k.
\)
Increase \(m_{L,j}\) by one for \(r_L\) indices corresponding to the
largest fractional parts of \(n_Lq_j\), and leave the remaining
coordinates unchanged. Obtained in such a way  
\(n_{L,j}\) satisfy  \eqref{eq:reinforced-rounded-counts}.
Let
\begin{equation}
\label{eq:reinforced-empirical-event}
A(u,s):=
\left\{\eta_s(B_j)=n_{L,j},\ j=1,\ldots,k,\quad
\eta_s\!\left(X\setminus\bigcup_jB_j\right)=0\right\}.
\end{equation}
Thanks to \eqref{012210-26} and
\eqref{eq:reinforced-neighborhood-approximations}, for any  \(\eta_s\in A(u,s)\) the probability measure \(\eta_s/n_L\) satisfies
\eqref{eq:reinforced-neighborhood-approximations}. By
\eqref{042210-26a} and homogeneity
\begin{equation}
\label{eq:reinforced-event-envelope}
\bar M_C(\eta_s)\le n_L(\bar M_C(\nu)+\delta)\le L
\end{equation}
and
\begin{equation}
\label{eq:reinforced-event-energy}
I_C(\eta_s)\ge n_L^2(I_\nu-\delta).
\end{equation}
Moreover, independence of the Poisson counts, gives
\[
\mathbb P_{\eta_s}(A(u,s))
=e^{-s\sigma(X)}
\prod_{j=1}^k\frac{(s\sigma(B_j))^{n_{L,j}}}{n_{L,j}!}.
\]
 Stirling's formula and \eqref{042210-26a} yield, uniformly for \(s\in[1,2]\),
\begin{equation}
\label{eq:reinforced-event-probability-asymptotic}
\log\mathbb P_{\eta_s}(A(u,s))=-O(\log u\log_2 u).
\end{equation}
This ends the proof of Lemma \ref{lm012210-26}.\qed

\subsubsection{Proof of  Lemma \ref{lm012210-26-a}} The proof of the
lemma is analogous to the proof of Lemma \ref{lm012210-26}, so we only
outline the places where it requires some modifications.

Suppose, as before,
that \((\nu_n)\)  is a sequence
of finitely supported probability measures  such that
\(
\nu_n\Rightarrow\mu,
\) as $n\to+\infty$.  Thanks to
\eqref{eq:reinforced-uniform-potential-convergence} we have
 \begin{equation}
  \label{012810-26-a}
\lim_{n\to+\infty}\ubar M_C(\nu_n)= \ubar M_C(\mu)
\end{equation}
and 
\[
\lim_{n\to+\infty}\ubar a_C(\nu_n)
=
\ubar a_C(\mu).
\]
Assume that  \(\nu \) is  a finitely supported
probability measure   of the form \eqref{eq:reinforced-discrete-near-optimizer}
such that for some
\(\delta\in(0,\varepsilon)\) we have
\begin{equation}
\label{eq:reinforced-delta-choice-a}
   I_\nu-\delta \ge I_C(\mu)-\varepsilon \quad\mbox{and}\quad
     \ubar M_\nu+\delta \le \ubar M_C(\mu)+\varepsilon .
   \end{equation}

   For any \(\varrho>0\)  we can choose pairwise disjoint
open neighborhoods \(B_j\) of \(y_j\), as in the proof of Lemma \ref{lm012210-26},
such that every probability measure
\(\lambda\), supported on \(\bigcup_{j=1}^kB_j\), such that
\eqref{012210-26} holds,
satisfies
\begin{equation}
\label{eq:reinforced-neighborhood-approximations-a}
\ubar M_C(\lambda)\le \ubar M_\nu+\delta,
\qquad
I_C(\lambda)\ge I_\nu-\delta.
\end{equation}
This follows from the same argument as presented  in \eqref{eq:reinforced-cell-oscillation}--\eqref{022810-26}.
Choose $L,u$ and $n_L$   as in \eqref{Lu}, with
  \[
  L> (\ubar M_C(\mu)+1) \vee \varrho^{-1}.
\]
Repeating the construction of the event $A(u,s)$ defined in
\eqref{eq:reinforced-empirical-event} we conclude that
\begin{equation}
\label{eq:reinforced-event-envelope-a}
\ubar M_C(\eta_s)\le n_L(\ubar M_C(\nu)+\delta)\le L
\end{equation}
and
\begin{equation}
\label{eq:reinforced-event-energy-a}
I_C(\eta_s)\ge n_L^2(I_\nu-\delta).
\end{equation}
In addition, \eqref{eq:reinforced-event-probability-asymptotic} is
still in force. This ends the proof of Lemma \ref{lm012210-26-a}, ending also the proof
of  Theorem \ref{thm:reinforced-general-variational}.
\qed

\begin{proof}(of Theorem \ref{thm:reinforced-quadratic-regime-criterion}) We show \eqref{eq:superquadratic-reinforced-kernel} in
  the case of $\bar K^{\mathrm{rein}}$. The proof in the case of
  $\ubar K^{\mathrm{rein}}$ goes along similar lines.

Suppose now that \(\bar a_C^*(S)=\infty\), and fix \(R>0\). By the definition
of \(a_C\), there exists a probability measure
\(\mu_R\in\mathcal M_1(S)\), with \(\bar M_C(\mu_R)>0\), such that
\begin{equation}
\label{eq:infinite-coefficient-test-measure}
\bar a_C(\mu_R)
>
R+1.
\end{equation}
The argument used in the proof of Theorem
\ref{thm:reinforced-general-variational} shows that
\begin{equation}
\label{eq:measurewise-reinforced-lower-bound}
\liminf_{u\to\infty}
\frac{\log \bar K^{\mathrm{rein}}(u)}{(\log u)^2}
\ge
\bar a_C(\mu_R).
\end{equation}
Letting $R\to+\infty$ the conclusion of the theorem follows.
\end{proof}

\subsection*{Proof of Theorem \ref{thm:common-mode-sharpness}}
For any \(\mu\in\mathcal M_+(S)\), we obviously have
\(
I_C(\mu)
\le \bar M_C(\mu)\mu(S).
\)
On the other hand, by \eqref{eq:constant-averaged-covariance},
\begin{align*}
\bar M_C(\mu)
&\ge
\int_XU^\mu(x)\,\widehat\sigma(dx)\\
&=
\int_S
\left(\int_XC(x,y)\,\widehat\sigma(dx)\right)\mu(dy)
=v\mu(S).
\end{align*}
Hence
\[
\bar a_C(\mu)=\frac{I_C(\mu)}{2\bar M_C(\mu)^2}\le\frac1{2v}
\]
and, as a result,
\[
\bar a_C^\star\le\frac1{2v}.
\]
Taking \(\mu=\widehat\sigma\), the equality in
\eqref{eq:constant-averaged-covariance} on \(S\) gives
\[
I_C(\widehat\sigma)
=
\int_S U^{\widehat\sigma}(x)\,\widehat\sigma(dx)
=
v,
\]
whereas the  fact that  $\widehat\sigma$ is the equilibrium measure 
gives, see \eqref{eq:constant-averaged-covariance},
\(
\bar M_C(\widehat\sigma)=
v.
\)
Consequently,
$$
\bar
a_C^\star=\bar a_C(\widehat\sigma) 
=
\frac1{2v}.
$$
This ends the proof of the conclusion of the theorem for $\bar
a_C^\star$. The proof in the case of $\ubar
a_C^\star$ goes along similar lines.\qed

\begin{proof}(of Lemma \ref{lem:equicorrelated-variational-coefficients})
Let \(\mu=\sum_{i=1}^mx_i\delta_i\), where \(x_i\ge0\), and let
\[
T:=\sum_{i=1}^mx_i,\qquad \bar r:=\max_{1\le i\le m}x_i,\qquad \ubar r:=\min_{1\le i\le m}x_i.
\]
Then
\begin{align}
&I_C(\mu)
=\rho T^2+(1-\rho)\sum_{i=1}^mx_i^2,
\label{eq:equicorrelated-energy}\\
& \bar M_C(\mu)
=\rho T+(1-\rho)\bar r,\quad \ubar M_C(\mu) =\rho T+(1-\rho)\ubar r.
\label{eq:equicorrelated-envelope}
\end{align}
Since \( \ubar rT\le \sum_i x_i^2\le \bar rT\),
\[
T \ubar M_C(\mu) \le
\rho T^2+(1-\rho)\ubar rT \le I_C(\mu)
\le
\rho T^2+(1-\rho)\bar rT
=T \bar M_C(\mu).
\]
Moreover, \(\bar r\ge T/m\ge \ubar r\). Hence
\[
\bar M_C(\mu)
\ge
\left(\rho+\frac{1-\rho}{m}\right)T
=v_mT\quad\mbox{and}\quad \left(\rho+\frac{1-\rho}{m}\right)T
=v_mT\ge \ubar  M_C(\mu).
\]
Consequently,
\[
\frac{\ubar M_C(\mu)^2}{v_m}\le I_C(\mu)\le\frac{\bar M_C(\mu)^2}{v_m}.
\]
Equality holds when \(x_1=\cdots=x_m>0\). Therefore
  \eqref{eq:equicorrelated-reinforced-coefficient} follows. \end{proof}

\begin{proof}(of Lemma \ref{lem:compact-group-variational})
Recall that for \(\mu\in\mathcal M_+(G)\) 
\[
U^\mu(x)=\int_Gc(x^{-1}y)\,\mu(dy),\quad
\bar M_C(\mu)=\sup_{x\in G}U^\mu(x)\quad\mbox{and}\quad \ubar M_C(\mu)=\inf_{x\in G}U^\mu(x).
\]
Since \(\gamma\) is a probability measure,
\[
\bar M_C(\mu)\ge\int_GU^\mu(x)\,\gamma(dx),\quad
\int_GU^\mu(x)\,\gamma(dx)\ge \ubar M_C(\mu).
\]
Haar invariance and Fubini's theorem give
\[
\int_GU^\mu(x)\,\gamma(dx)
=v\mu(G).
\]
Furthermore,
\begin{align*}
&I_C(\mu)=\int_GU^\mu(x)\,\mu(dx)
\le \bar M_C(\mu)\mu(G)
                 \le\frac{\bar M_C(\mu)^2}{v}\quad\mbox{and}\\
  &
    I_C(\mu) 
\ge \ubar M_C(\mu)\mu(G)
\ge\frac{\bar M_C(\mu)^2}{v}
\end{align*}
For \(\mu=\gamma\), Haar invariance gives
\[
U^\gamma(x)=v,\qquad
\ubar M_C(\gamma)=\bar M_C(\gamma)=I_C(\gamma)=v,
\]
so equality is attained and \(\bar a_C^*(S)=\ubar a_C^*(S)=1/(2v)\).
\end{proof}
\medskip

\begin{proof}(of Theorem \ref{thm:gaussian-capacity-asymptotics})
Let \(Z_t(x):=\frac{1}{t}\bar b(x)\), $x\in X$. By the large deviation principle (LDP) for scaled Gaussian measures on
separable Banach spaces; see \cite[Section~3.4]{DeuschelStroock1989}, the family
\((Z_t)_{t>0}\) satisfies an LDP in \(C(S)\), with speed \(t^2\) and
the good
rate function $J:C(S)\to[0,+\infty]$   given by
\begin{equation}
\label{051611-26}
J(h) =
\begin{cases}
\frac12\|h\|_{\mathcal H_C(S)}^{2},
&h\in\mathcal H_C(S),\\[1mm]
+\infty,
&h\notin\mathcal H_C(S).
\end{cases}
\end{equation}
For \(f\in C(S)\), \(x\in S\) and \(r>0\) define:
\begin{align}
  \label{061611-26}
  &\Phi_t(f) := \frac1t \log\int_S
    e^{tf(x)}\,\sigma(dx)\quad\mbox{and}\quad  \Phi(f):=\sup_{x\in S}f(x),\\
 &
B_S(x,r) := \{y\in S:d(x,y)<r\}.\notag
\end{align}
The
Laplace principle on the compact space \(S\) gives
\begin{equation}
\label{eq:Phi-t-limit}
\lim_{t\to+\infty}\Phi_t(f)=\Phi(f),
.
\end{equation}
In our next lemma we extend it to compact subsets of  $C(S)$.
\begin{lemma}
  \label{lm011611-26}
Let
\(\mathcal K\subset C(S)\) be a compact subset in the  topology of 
uniform
convergence. Then,
\begin{equation}
  \label{041611-26}
\lim_{t\to\infty} \sup_{f\in\mathcal K} \left| \Phi_t(f)-\Phi(f)\right| = 0.
\end{equation}
\end{lemma}
\proof
By the
necessity part of the Arzelà--Ascoli theorem, \(\mathcal K\) is
uniformly bounded and equicontinuous. Since
\[
\int_S e^{tf(x)}\,\sigma(dx) \le e^{t\sup_S f}\sigma(S),
\]
we obtain the uniform upper bound
\[
\Phi_t(f) \le \sup_Sf+\frac{\log\sigma(S)}{t}, \qquad f\in\mathcal K.
\]
For the lower bound, fix \(\varepsilon>0\). Uniform equicontinuity
gives \(r>0\) such that
\(
|f(x)-f(y)|\le\varepsilon
\)
whenever \(d(x,y)<r\), uniformly in \(f\in\mathcal K\). Compactness of
\(S\) and the full-support property of \(\sigma\) imply
\begin{equation}
\label{eq:uniform-ball-mass}
\beta_r := \inf_{x\in S}\sigma(B_S(x,r)) >0.
\end{equation}
Indeed, choose a finite \(r/2\)-net
\(x_1,\ldots,x_N\) in \(S\). Since \(\operatorname{supp}\sigma=S\),
\[
\sigma(B_S(x_j,r/2))>0, \qquad j=1,\ldots,N.
\]
For every \(x\in S\), one can choose \(j\) such that \(d(x,x_j)<r/2\), in which case
\[
B_S(x_j,r/2)\subseteq B_S(x,r).
\]
Consequently,
\[
\beta_r \ge \min_{1\le j\le N}\sigma(B_S(x_j,r/2)) >0.
\]
For \(f\in\mathcal K\), let \(x_f\in S\) be a maximizer of \(f\);
such a point exists because \(S\) is compact. If \(x\in B_S(x_f,r)\), then
\[
f(x)\ge f(x_f)-\varepsilon=\sup_Sf-\varepsilon.
\]
We obtain
\begin{align*}
\int_S e^{tf(x)}\,\sigma(dx)
&\ge \int_{B_S(x_f,r)} e^{tf(x)}\,\sigma(dx)\\
&\ge \beta_r \exp\left\{t(\sup_Sf-\varepsilon)\right\}.
\end{align*}
Therefore
\[
\Phi_t(f) \ge \sup_Sf-\varepsilon + \frac{\log\beta_r}{t},
\]
uniformly over \(f\in\mathcal K\). Since \(\varepsilon>0\) is
arbitrary, the preceding upper and lower estimates imply \eqref{041611-26}.\qed

We now transfer the LDP for the \(C(S)\)-valued random variables
\(Z_t\) through the asymptotically limiting maps \(\Phi_t\), see \eqref{061611-26}, to the
real-valued random variables
\begin{equation}
  \label{Yt}
Y_t := \Phi_t(Z_t) = \frac1t\log E.
\end{equation}
Since the maps \(\Phi_t\) depend on \(t\), the ordinary contraction
principle does not apply directly. We use instead its parameter-dependent version; see,
for example, \cite[Theorem~4.2.23]{DemboZeitouni2010} and its standard varying-map formulation. It states that if \(Z_t\) satisfies an LDP
with a rate function \(J\), the maps \(\Phi_t\) are continuous, and
\(\Phi_t\) converges to a continuous map \(\Phi\) uniformly on every
level set
\(
\{h:J(h)\le a\}\), for  $a<\infty$,
then \(\Phi_t(Z_t)\) satisfies an LDP with \(t^2\)  and the rate function
\[
\mathcal I(y) = \inf\{J(h):\Phi(h)=y\}.
\]
Here we use  the convention that the infimum over the empty set is
\(+\infty\).
% To see that each \(\Phi_t\) is continuous, we write, for
% \(f,g\in C(S)\),
% \[
% |\Phi_t(f)-\Phi_t(g)| \le \|f-g\|_\infty.
% \]
% Moreover, in the present setting,
% \[
% \Phi_t(f) = \frac1t\log\int_S e^{tf(x)}\,\sigma(dx), \qquad \Phi(f)=\sup_{x\in S}f(x).
% \]
The extended contraction principle implies that
\((Y_t)_{t>0}\) satisfies an LDP on \(\mathbb R\), with speed \(t^2\)
and the rate function
\begin{equation}
\label{eq:log-functional-rate-function}
\mathcal I(y) = \frac12 \inf_{\substack{h\in\mathcal H_C(S)\\ \sup_Sh=y}}\|h\|_{\mathcal H_C(S)}^{2}, \qquad y\in\mathbb R.
\end{equation}
The LDP upper bound   reads as follows: for every
closed set \(F\subseteq\mathbb R\),
\[
\limsup_{t\to\infty} \frac1{t^2}\log\mathbb P(Y_t\in F) \le -\inf_{y\in F}\mathcal I(y).
\]
Similarly, for every open \(G\subseteq\mathbb R\), the LDP lower
bound gives
\[
\liminf_{t\to\infty} \frac1{t^2}\log\mathbb P(Y_t\in G) \ge -\inf_{y\in G}\mathcal I(y).
\]
Since, see \eqref{Yt},
\[
\{E\le e^{-t}\} = \{Y_t\le-1\},
\]
the LDP upper bound for  \((-\infty,-1]\) gives
\begin{equation}
\label{eq:capacity-tail-upper-bound}
\limsup_{t\to\infty} \frac1{t^2}\log\mathbb P(E\le e^{-t}) \le - \inf_{\substack{h\in\mathcal H_C(S)\\\sup_Sh\le-1}}
\frac12\|h\|_{\mathcal H_C(S)}^{2}.
\end{equation}
For the lower bound, fix \(\delta>0\) and consider the open set
\[
G_\delta := (-\infty,-1-\delta) \subset\mathbb R.
\]
% Since
% \[
% \{Y_t<-1-\delta\} \subseteq \{Y_t\le-1\} = \{E\le e^{-t}\},
% \]
% We have
% \[
% \mathbb P(E\le e^{-t}) \ge \mathbb P(Y_t<-1-\delta).
% \]
The LDP lower bound, applied to \(G_\delta\), therefore gives
\begin{align}
\liminf_{t\to\infty} \frac1{t^2}\log\mathbb P(E\le e^{-t})
&\ge \liminf_{t\to\infty}\frac1{t^2}\log\mathbb P(Y_t<-1-\delta) \notag\\
&\ge - \inf_{y<-1-\delta}\mathcal I(y) = - \inf_{\substack{h\in\mathcal H_C(S)\\\sup_Sh<-1-\delta}}\frac12\|h\|_{\mathcal H_C(S)}^{2}.
\label{eq:capacity-tail-lower-delta}
\end{align}
Set \(A := \inf_{\substack{h\in\mathcal H_C(S)\\\sup_Sh\le-1}}\frac12\|h\|_{\mathcal H_C(S)}^{2}\).
We show that
\begin{equation}
\label{eq:strict-obstacle-scaling}
\inf_{\substack{h\in\mathcal H_C(S)\\\sup_Sh<-1-\delta}}\frac12\|h\|_{\mathcal H_C(S)}^{2} = (1+\delta)^2A.
\end{equation}
Indeed, if \(\sup_Sh<-1-\delta\), then
 \(\sup_S\frac{h}{1+\delta}\le-1\), and
\[
\frac12\|h\|_{\mathcal H_C(S)}^{2} = (1+\delta)^2 \frac12\|\frac{h}{1+\delta}\|_{\mathcal H_C(S)}^{2}
\ge (1+\delta)^2A.
\]
This proves the lower bound in
\eqref{eq:strict-obstacle-scaling}.
Conversely, let \(\varepsilon>0\), and choose \(g_\varepsilon\in\mathcal H_C\) such that \(\sup_Sg_\varepsilon\le-1\)
and \(\frac12\|g_\varepsilon\|_{\mathcal H_C}^{2}\le A+\varepsilon\). For every \(\eta>0\), the function
\(
h_{\varepsilon,\eta} := (1+\delta)(1+\eta)g_\varepsilon
\)
satisfies
\[
\sup_Sh_{\varepsilon,\eta} \le -(1+\delta)(1+\eta) < 1-\delta.
\]
Hence
\[
\inf_{\substack{h\in\mathcal H_C\\ \sup_Sh<-1-\delta}} \frac12\|h\|_{\mathcal H_C}^{2}
\le (1+\delta)^2(1+\eta)^2(A+\varepsilon).
\]
Letting first \(\eta\downarrow0\) and then
\(\varepsilon\downarrow0\) proves the reverse inequality in
\eqref{eq:strict-obstacle-scaling}.
It follows from \eqref{eq:capacity-tail-lower-delta} that for any $\delta>0$
\[
\liminf_{t\to\infty} \frac1{t^2}\log\mathbb P(E\le e^{-t})
\ge -(1+\delta)^2A.
\]
Letting \(\delta\downarrow0\) gives
\[
\liminf_{t\to\infty} \frac1{t^2}\log\mathbb P(E\le e^{-t}) \ge-A.
\]
Together with the LDP upper bound, this proves that
\begin{equation}
\label{eq:capacity-tail-upper-bound}
\lim_{t\to\infty} \frac1{t^2}\log\mathbb P(E\le e^{-t}) = - \inf_{\substack{h\in\mathcal H_C(S)\\\sup_Sh\le-1}}
\frac12\|h\|_{\mathcal H_C(S)}^{2}.
\end{equation}
Since \(\mathcal H_C\) is a linear space, replacing \(h\) by \(-h\)
gives
\begin{equation}
  \label{071611-26}
\inf_{\substack{h\in\mathcal H_C\\ \sup_Sh\le-1}} \frac12\|h\|_{\mathcal H_C}^{2}
=\frac12 \inf_{\substack{h\in\mathcal H_C\\ h\ge1\ \mathrm{on}\ S}} \|h\|_{\mathcal H_C}^{2}.
\end{equation}
Combining \eqref{071611-26} with 
Proposition~\ref{prop:rkhs-capacity-identity}
 we conclude
\eqref{eq:gaussian-capacity-tail}.

The proof of  the negative-moment asymptotics goes along the same
lines as the proofs of \eqref{eq:reinforced-moment-transfer} and 
\eqref{eq:reinforced-moment-transfer-a}. 
\end{proof}

\begin{proof}(of Theorem \ref{thm:circular-arc-strict-separation})
Since \(\cos\theta\ge c_\alpha\) on \(S\),
\[
|u_\mu| \ge \int_S\cos\theta\,\mu(d\theta) \ge c_\alpha.
\]
Equality in the last display 
requires equality in both steps. Equality in the second step implies
that \(\mu\) is supported on
\(\{-\alpha,\alpha\}\), since these are the only points of \(S\) at
which \(\cos\theta=c_\alpha\). Equality in the first step requires
the second coordinate of \(u_\mu\) to vanish:
\[
\int_S\sin\theta\,\mu(d\theta)=0.
\]
For a probability measure supported on
\(\{-\alpha,\alpha\}\), this condition forces equal masses at the two
endpoints. Consequently, equality holds uniquely for
\[
\mu_*=\frac12(\delta_{-\alpha}+\delta_\alpha).
\]
Thus \(\mu_*\) is the unique
minimizer of \(I_C\), and
\[
u_{\mu_*}=(c_\alpha,0),
\qquad
v_C=I_C(\mu_*)=1+\rho^2c_\alpha^2.
\]
Furthermore,
\[
U^{\mu_*}(\theta) = 1+\rho^2c_\alpha\cos\theta,
\]
which gives \eqref{eq:circular-arc-optimal-profile} and
\eqref{eq:circular-arc-capacity-coefficient}.

For fixed \(\varphi\in S\),
\[
C(\theta,\varphi) = 1+\rho^2\cos(\theta-\varphi)
\le 1+\rho^2, \qquad \theta\in S.
\]
Since the choice \(\theta=\varphi\) belongs to \(S\) and attains
equality, \(C(\cdot,\varphi)\) is maximized at \(\theta=\varphi\).
Consequently, the minimal additive matching function is constant:
\[
\varphi_0(\varphi) = \sup_{\theta\in S}C(\theta,\varphi) = 1+\rho^2, \qquad \varphi\in S.
\]
Recall that the additive coefficient satisfies
\[
a_C^{\mathrm{add}} = \frac12\sup_{\mu\in\mathcal M_1(S)}\frac{I_C(\mu)}{\left(\int_S\varphi_0\,d\mu\right)^2}.
\]
Since \(\varphi_0\equiv1+\rho^2\), this becomes
\[
a_C^{\mathrm{add}} = \frac{1}{2(1+\rho^2)^2} \sup_{\mu\in\mathcal M_1(S)}I_C(\mu).
\]
Moreover,
\[
I_C(\mu) = 1+\rho^2\|u_\mu\|^2 \le 1+\rho^2,
\]
and equality is attained by every Dirac measure. Consequently,
\[
a_C^{\mathrm{add}} = \frac1{2(1+\rho^2)},
\]
which proves
\eqref{eq:circular-arc-additive-coefficient}.

Finally, put
\[
e_\theta:=(\cos\theta,\sin\theta) \qquad\text{and}\qquad r:=\|u_\mu\|.
\]
Since
\[
u_\mu=\int_S e_\varphi\,\mu(d\varphi),
\]
the vector \(u_\mu\) belongs to the convex hull of the unit arc
\(\{e_\varphi:\varphi\in S\}\). In particular, it can be written as
\[
u_\mu=r e_\beta
\]
for some \(\beta\in[-\alpha,\alpha]\). Moreover,
\[
c_\alpha\le r\le1.
\]
Indeed, the lower bound was proved above, while the upper bound
follows from
\[
\|u_\mu\| \le \int_S\|e_\varphi\|\,\mu(d\varphi) =1.
\]
For \(\theta\in S\),
\[
U^\mu(\theta) = \int_S C(\theta,\varphi)\,\mu(d\varphi) = 1+\rho^2\langle e_\theta,u_\mu\rangle
= 1+\rho^2r\cos(\theta-\beta).
\]
Since \(\beta\in S\), the last expression is maximized at
\(\theta=\beta\). Consequently,
\[
M_C(\mu) = 1+\rho^2r, \qquad c_\alpha\le r\le1
\]
and
\[
\frac{I_C(\mu)}{2M_C(\mu)^2} = \frac{1+\rho^2r^2}{2(1+\rho^2r)^2}.
\]
The derivative of the last ratio without the factor \(1/2\) is
\[
\frac{2\rho^2(r-1)}{(1+\rho^2r)^3},
\]
so the ratio is decreasing on \([c_\alpha,1]\). Its maximum is
attained at \(r=c_\alpha\), proving
\eqref{eq:circular-arc-scalar-coefficient}. Since
\(0<c_\alpha<1\), both inequalities in
\eqref{eq:circular-arc-strict-hierarchy} are strict.
\end{proof}

\begin{proof}(of Proposition \ref{prop:profile-scalar-obstruction})
It is straightforward to see that \(q=\sup_Sg\) satisfies
\eqref{eq:scalar-profile-reduction}. 
So it remains to show that no smaller constant is admissible. Fix
 \(x_0\in S\) and define
\[
f_n(x):=-n\,d(x,x_0), \qquad x\in S.
\]
Since \(x_0\in\operatorname{supp}\sigma\), the probability measures
\[
\nu_n(dx) := \frac{e^{f_n(x)}\,\sigma(dx)}{\int_Se^{f_n(y)}\,\sigma(dy)}
\]
converge weakly to \(\delta_{x_0}\). Indeed, for every
\(\varepsilon>0\),
\[
\begin{aligned}
\nu_n\bigl(S\setminus B(x_0,\varepsilon)\bigr)
\le
\frac{e^{-n\varepsilon}\sigma(S)}{\displaystyle \int_{B(x_0,\varepsilon/2)} e^{-nd(y,x_0)}\,\sigma(dy)}
\le \frac{\sigma(S)} {\sigma(B(x_0,\varepsilon/2))} e^{-n\varepsilon/2} \longrightarrow0.
\end{aligned}
\]
Dividing \eqref{eq:scalar-profile-reduction} by
\(\int_Se^{f_n}\,d\sigma\) gives
\[
\int_Se^{g(x)}\,\nu_n(dx)\le e^q.
\]
Since \(g\) is continuous, letting \(n\to\infty\) yields
\(
e^{g(x_0)}\le e^q\).
Thus \(q\ge g(x_0)\). Since \(x_0\in S\) was arbitrary, we conclude
\(
q\ge\sup_{x\in S}g(x)
\). 
\end{proof}

\begin{proof}(of Proposition \ref{prop:exact-profile-reinforced-matching})
We repeat the previous reasoning: the master identity and
\eqref{eq:exact-gibbs-profile-factorization} give
\[
e^{-s\sigma(S)} = \mathbb E_{\bar b,\eta_s}
\left[\exp\left\{Q_s-sE\mathcal A(\eta_s,P_{\bar b})\right\}\right].
\]
For \(a\ge0\), \(E>0\), and \(p\ge1\), we recall the identity
\[
e^{-aE} = \frac{E^p}{\Gamma(p)} \int_0^\infty e^{-uE}(u-a)_+^{p-1}\,du,
\]
which we use this time for
\(a=s\mathcal A(\eta_s,P_{\bar b})\).
Multiplying by \(\psi(s)s^{p-1}\), integrating over \(s\), and using
Tonelli's theorem proves
\eqref{eq:exact-profile-matching-identity}.
Finally,
\[
\mathcal A(\eta_s,P) = \int_S e^{U^{\eta_s}(x)}\,P(dx)
\le e^{\sup_SU^{\eta_s}} = e^{M_s}.
\]
It follows that
\[
\bigl(u-s\mathcal A(\eta_s,P)\bigr)_+^{p-1} \ge \bigl(u-se^{M_s}\bigr)_+^{p-1},
\]
with the corresponding indicator interpretation for \(p=1\).
Substitution into the two kernel definitions proves
\eqref{eq:profile-dominates-scalar-kernel}.
\end{proof}

\begin{proof}(of Theorem \ref{thm:capacity-optimal-matching-envelope})
Since \(h_*\ge1\) on \(S\), the quantity \(R_*(\eta)\) is finite for
every \(\eta\in\mathcal M_+(S)\). By its definition,
\[
U^\eta(x) \le R_*(\eta)h_*(x), \qquad x\in S.
\]
Conversely, if \(U^\eta\le rh_*\) on \(S\), then
\[
\frac{U^\eta(x)}{h_*(x)} \le r, \qquad x\in S,
\]
so \(R_*(\eta)\le r\). This proves the asserted minimality.
Exponentiating the pointwise inequality gives
\[
e^{\bar b(x)+U^\eta(x)} \le e^{\bar b(x)+R_*(\eta)h_*(x)}.
\]
Integration with respect to \(\sigma\) proves
\eqref{eq:capacity-optimal-pathwise-matching}. Since
\[
\int_S e^{\bar b(x)+U^\eta(x)}\,\sigma(dx) = E\,\mathcal A(\eta,P_{\bar b}),
\]
inequality \eqref{eq:capacity-envelope-gibbs-bound} follows as well.

We now compute the variational coefficient. Set \(\nu_*:=\frac{\mu_*}{v_C}\).
Then
\[
U^{\nu_*} = \frac{U^{\mu_*}}{v_C} = h_*,
\]
and consequently
\(R_*(\nu_*)=1\). Moreover,
\[
I_C(\nu_*) = \frac{I_C(\mu_*)}{v_C^2} = \frac1{v_C}.
\]
Thus
\[
\frac12 \sup_{\substack{\nu\in\mathcal M_+(S)\\ R_*(\nu)\le1}} I_C(\nu)
\ge \frac1{2v_C}.
\]
For the reverse inequality, let
\(\nu\in\mathcal M_+(S)\) satisfy \(R_*(\nu)\le1\). Then
\[
U^\nu\le h_*=U^{\nu_*} \qquad\text{on }S.
\]
It follows that
\begin{align*}
I_C(\nu) &= \int_SU^\nu\,d\nu \le \int_SU^{\nu_*}\,d\nu =\int_SU^\nu\,d\nu_*\\
&\le
\int_SU^{\nu_*}\,d\nu_* = I_C(\nu_*) = \frac1{v_C},
\end{align*}
where the middle equality follows from the symmetry of \(C\).
Therefore
\[
\frac12 \sup_{\substack{\nu\in\mathcal M_+(S)\\ R_*(\nu)\le1}} I_C(\nu)
\le \frac1{2v_C}.
\]
Together with the lower bound, this proves the first equality in
\eqref{eq:capacity-envelope-variational-form}.

Finally, both \(I_C\) and \(R_*\) are homogeneous:
\[
I_C(a\nu)=a^2I_C(\nu), \qquad R_*(a\nu)=aR_*(\nu), \qquad a>0.
\]
Hence normalization by \(R_*(\nu)\) gives
\[
\sup_{\substack{\nu\in\mathcal M_+(S)\\ R_*(\nu)\le1}}I_C(\nu)
= \sup_{\substack{\nu\in\mathcal M_+(S)\\ R_*(\nu)>0}} \frac{I_C(\nu)}{R_*(\nu)^2}.
\]
This completes the proof.
\end{proof}

\begin{proof}(of Proposition \ref{prop:joint-gibbs-poisson-balance})
Let \((f,\nu)\in\mathfrak D\). From
\[
\mathcal G(f,\nu)\le1
\]
we obtain
\[
\sup_S(f+U^\nu)
\le
\sup_Sf+1.
\]
Since \(\sup_Sf\le-1\), it follows that
\[
\sup_S(f+U^\nu)\le0,
\]
and therefore
\[
U^\nu\le-f
\qquad\text{on }S.
\]
Integrating against \(\nu\), using the reproducing identity and then
the Cauchy--Schwarz inequality, we obtain
\begin{align*}
I_C(\nu)
&=
\int_S U^\nu\,d\nu
\le
-\int_S f\,d\nu
\\
&=
-\langle f,U^\nu\rangle_{\mathcal H_C}
\le
\|f\|_{\mathcal H_C}
\|U^\nu\|_{\mathcal H_C}.
\end{align*}
Since
\[
\|U^\nu\|_{\mathcal H_C}^2
=
I_C(\nu),
\]
we conclude that
\[
I_C(\nu)
\le
\|f\|_{\mathcal H_C}\sqrt{I_C(\nu)}.
\]
This proves
\eqref{eq:joint-energy-domination}, including the case
\(I_C(\nu)=0\). Hence the supremum in
\eqref{eq:joint-balanced-supremum} is at most zero.

We next consider the equilibrium pair. By construction,
\[
U^{\nu_*}
=
\frac{U^{\mu_*}}{v_C}
=
h_*.
\]
The equilibrium inequality gives
\[
h_*(x)\ge1,
\qquad x\in S.
\]
Moreover,
\[
h_*(x)=1,
\qquad x\in\operatorname{supp}\mu_*,
\]
and hence
\[
\inf_Sh_*=1.
\]
Consequently,
\[
\sup_S(-h_*)=-1.
\]
Since
\[
-h_*+U^{\nu_*}=0,
\]
we have
\[
\mathcal G(-h_*,\nu_*)
=
\sup_S(-h_*+U^{\nu_*})
-
\sup_S(-h_*)
=
0-(-1)
=
1.
\]
Thus
\[
(-h_*,\nu_*)\in\mathfrak D
\]
and the logarithmic amplification constraint is saturated.

Furthermore,
\[
I_C(\nu_*)
=
\frac{I_C(\mu_*)}{v_C^2}
=
\frac1{v_C},
\]
while
\[
\|h_*\|_{\mathcal H_C}^2
=
\frac{\|U^{\mu_*}\|_{\mathcal H_C}^2}{v_C^2}
=
\frac1{v_C}.
\]
Therefore
\[
\frac12I_C(\nu_*)
=
\frac12\|h_*\|_{\mathcal H_C}^2
=
\frac1{2v_C}
=
c_C.
\]
In particular, equality is attained in
\eqref{eq:joint-energy-domination}, which proves
\eqref{eq:joint-balanced-supremum}.

It remains to identify the smallest quadratic level at which equality
can occur. Let \((f,\nu)\in\mathfrak D\) satisfy
\[
I_C(\nu)=\|f\|_{\mathcal H_C}^2.
\]
Since \(\sup_Sf\le-1\), the function \(f\) is nonzero, and hence
\[
I_C(\nu)=\|f\|_{\mathcal H_C}^2>0.
\]
The preceding inequalities now give
\[
I_C(\nu)
\le
-\langle f,U^\nu\rangle_{\mathcal H_C}
\le
\|f\|_{\mathcal H_C}\|U^\nu\|_{\mathcal H_C}
=
I_C(\nu).
\]
Thus equality holds throughout. Equality in the Cauchy--Schwarz
inequality, together with
\[
\|f\|_{\mathcal H_C}
=
\|U^\nu\|_{\mathcal H_C},
\]
implies
\[
f=-U^\nu.
\]
The constraint \(\sup_Sf\le-1\) then gives
\[
U^\nu\ge1
\qquad\text{on }S.
\]
Thus \(U^\nu\) is admissible for the RKHS capacity problem, and
therefore
\[
I_C(\nu)
=
\|U^\nu\|_{\mathcal H_C}^2
\ge
\operatorname{Cap}_C(S)
=
\frac1{v_C}.
\]
Every balanced pair consequently has quadratic level at least
\[
\frac1{2v_C}=c_C.
\]
Since \((-h_*,\nu_*)\) attains this level,
\eqref{eq:joint-minimal-balanced-level} follows.
\end{proof}

\begin{proof}(of Theorem \ref{thm:poissonian-capacity-selection})
Fix \(0<s_0<s_1<\infty\). We first establish the upper bound for the energy. Let
\(\nu\in\mathcal M_+(S)\) and put
\(r:=R_*(\nu)\).
By the definition of \(R_*\),
\[
U^\nu(x)
\le
rh_*(x)
=
\frac{r}{v_C}U^{\mu_*}(x),
\qquad x\in S.
\]
Integrating this inequality with respect to \(\nu\) gives
\begin{align*}
I_C(\nu)
=
\int_S U^\nu(x)\,\nu(dx)
\le
\frac{r}{v_C}
\int_S U^{\mu_*}(x)\,\nu(dx).
\end{align*}
By symmetry of \(C\),
\[
\int_S U^{\mu_*}(x)\,\nu(dx)
=
\iint_{S\times S}
C(x,y)\,\mu_*(dx)\nu(dy).
\]
Since \(C\) is nonnegative definite, its associated energy form
satisfies the Cauchy--Schwarz inequality. Hence
\begin{align*}
\int_S U^{\mu_*}(x)\,\nu(dx) \le
\sqrt{I_C(\mu_*)I_C(\nu)} = \sqrt{v_CI_C(\nu)}.
\end{align*}
It follows that
\[
I_C(\nu)
\le
\frac{r}{\sqrt{v_C}}\sqrt{I_C(\nu)}.
\]
If \(I_C(\nu)=0\), the required inequality is immediate. Otherwise,
dividing by \(\sqrt{I_C(\nu)}\) and squaring gives
\[
I_C(\nu)
\le
\frac{r^2}{v_C}.
\]
Since \(r=R_*(\nu)\) and \(c_C=1/(2v_C)\), we conclude that
\begin{equation}
\label{eq:capacity-profile-energy-envelope}
\frac12I_C(\nu)
\le
c_CR_*(\nu)^2,
\qquad
\nu\in\mathcal M_+(S).
\end{equation}
Equality holds at
\(\nu_*:=\frac{\mu_*}{v_C}\), since
\(U^{\nu_*}=h_*\), \(R_*(\nu_*)=1\), and \(\frac12I_C(\nu_*)=c_C\).

On the event \(\{R_*(\eta_s)\le L\}\),
\eqref{eq:capacity-profile-energy-envelope} gives
\[
Q_s
=
\frac12I_C(\eta_s)
\le
c_CL^2.
\]
Therefore
\[
Z_{s,L}^{\mathrm{cap}}
\le
e^{c_CL^2},
\]
which proves the upper bound in
\eqref{eq:capacity-selection-partition-growth}.

For the reverse bound, fix \(\varepsilon>0\). Since \(R_*(\nu_*)=1\) and
\(\frac12 I_C(\nu_*)=c_C\), we may choose \(\theta\in(0,1)\)
sufficiently close to \(1\) that
\[
R_*(\theta\nu_*)=\theta<1,
\qquad
\frac12 I_C(\theta\nu_*)=\theta^2c_C>c_C-\frac{\varepsilon}{2}.
\]
Finitely supported positive measures are weakly dense in
\(\mathcal M_+(S)\). By weak continuity of \(R_*\) and \(I_C\),
we may therefore choose a finitely supported positive measure
\[
\nu^{(\varepsilon)}=\sum_{j=1}^k a_j\delta_{y_j}
\]
sufficiently close to \(\theta\nu_*\) that
\[
R_*\bigl(\nu^{(\varepsilon)}\bigr)<1,
\qquad
\frac12 I_C\bigl(\nu^{(\varepsilon)}\bigr)\ge c_C-\varepsilon.
\]
Choose pairwise disjoint neighborhoods \(B_j\) of \(y_j\), with
\(\sigma(B_j)>0\), and nonnegative integers \(n_{L,j}\) satisfying
\[
\frac{n_{L,j}}{L}
\longrightarrow
a_j,
\qquad j=1,\ldots,k.
\]
Let \(A_L(s)\) be the event that
\[
\eta_s(B_j)=n_{L,j},
\qquad j=1,\ldots,k,
\]
and that \(\eta_s\) has no atoms outside
\(\bigcup_{j=1}^kB_j\).

Put \(\kappa:=1-R_*(\nu^{(\varepsilon)})>0\). By uniform
continuity of \(C\) and convergence of the normalized counts
\(n_{L,j}/L\to a_j\), we may choose the neighborhoods \(B_j\)
sufficiently small that, for all sufficiently large \(L\), on
\(A_L(s)\),
\[
\bigl\|U^{\eta_s/L}-U^{\nu^{(\varepsilon)}}\bigr\|_\infty
\le \frac{\kappa}{2}.
\]
Since \(h_*\ge1\) on \(S\), it follows that
\[
R_*(\eta_s)
=
L R_*(\eta_s/L)
\le
L\left(R_*(\nu^{(\varepsilon)})+\frac{\kappa}{2}\right)
=
L\left(1-\frac{\kappa}{2}\right)
<L.
\]
Moreover
\[
Q_s
\ge
(c_C-2\varepsilon)L^2.
\]
Independence of the Poisson counts and Stirling's formula give
\[
\log\mathbb P_{\eta_s}(A_L(s))
=
-O(L\log L)
=
o(L^2),
\]
uniformly for \(s\in[s_0,s_1]\). Consequently,
\[
Z_{s,L}^{\mathrm{cap}}
\ge
\exp\left\{
(c_C-2\varepsilon)L^2-o(L^2)
\right\}
\]
uniformly for \(s\in[s_0,s_1]\). Letting
\(\varepsilon\downarrow0\) proves
\eqref{eq:capacity-selection-partition-growth}.

We now prove the large-deviation upper bound. Let
\(F\subseteq\mathcal M_+(S)\) be closed. On the event
\[
\left\{
R_*(\eta_s)\le L,\ 
\frac{\eta_s}{L}\in F
\right\},
\]
homogeneity of \(R_*\) implies
\[
\frac{\eta_s}{L}\in F\cap\mathcal D_*.
\]
Moreover,
\[
Q_s
=
\frac{L^2}{2}
I_C\left(\frac{\eta_s}{L}\right).
\]
It follows that
\begin{align*}
&\mathbb E_{\eta_s}
\left[
e^{Q_s}
\mathbf1_{\{R_*(\eta_s)\le L\}}
\mathbf1_{\{\eta_s/L\in F\}}
\right]
\\
&\qquad\le
\exp\left\{
L^2
\sup_{\nu\in F\cap\mathcal D_*}
\frac12I_C(\nu)
\right\},
\end{align*}
where the supremum over the empty set is understood as
\(-\infty\). Dividing by \(Z_{s,L}^{\mathrm{cap}}\) and using
\eqref{eq:capacity-selection-partition-growth}, we obtain
\begin{align*}
\limsup_{L\to\infty}
\frac1{L^2}
\log
\sup_{s\in[s_0,s_1]}
\mathbb Q_{s,L}^{\mathrm{cap}}
\left(
\frac{\eta_s}{L}\in F
\right)
&\le
-c_C
+
\sup_{\nu\in F\cap\mathcal D_*}
\frac12I_C(\nu)
\\
&=
-\inf_{\nu\in F}\mathcal J_*(\nu).
\end{align*}
This proves the uniform LDP upper bound.

We next prove the lower bound. Let
\(G\subseteq\mathcal M_+(S)\) be open. If
\(G\cap\mathcal D_*=\varnothing\), there is nothing to prove.
Otherwise, fix
\[
\nu\in G\cap\mathcal D_*.
\]
If \(R_*(\nu)=1\), then, since \(G\) is open,
\[
(1-\delta)\nu\in G
\]
for every sufficiently small \(\delta>0\). Moreover,
\[
R_*((1-\delta)\nu)=1-\delta<1
\]
and
\[
I_C((1-\delta)\nu)
=
(1-\delta)^2I_C(\nu).
\]
It is therefore enough, after letting \(\delta\downarrow0\), to
consider measures satisfying
\[
R_*(\nu)<1.
\]

Fix \(\varepsilon>0\). We repeat the previous reasoning and use approximation by a proper point measure. Since finitely supported positive measures
are weakly dense in \(\mathcal M_+(S)\), and since \(I_C\) and
\(R_*\) are continuous on mass-bounded sets, we may choose
\[
\nu^{(\varepsilon)}
=
\sum_{j=1}^k a_j\delta_{y_j}
\]
such that
\[
\nu^{(\varepsilon)}\in G,
\qquad
R_*\bigl(\nu^{(\varepsilon)}\bigr)<1,
\]
and
\[
\frac12I_C\bigl(\nu^{(\varepsilon)}\bigr)
\ge
\frac12I_C(\nu)-\varepsilon.
\]

Choose pairwise disjoint neighborhoods \(B_j\) of \(y_j\), with
\(\sigma(B_j)>0\), and nonnegative integers \(n_{L,j}\) satisfying
\[
\frac{n_{L,j}}{L}
\longrightarrow
a_j,
\qquad j=1,\ldots,k.
\]
Let \(A_L(s)\) be the event that
\[
\eta_s(B_j)=n_{L,j},
\qquad j=1,\ldots,k,
\]
and that there are no atoms outside
\(\bigcup_{j=1}^kB_j\).

By choosing the neighborhoods sufficiently small, continuity of
\(C\) and \(h_*\), openness of \(G\), and the strict inequality
\(R_*(\nu^{(\varepsilon)})<1\) imply that, for all sufficiently
large \(L\), on \(A_L(s)\),
\[
\frac{\eta_s}{L}\in G,
\qquad
R_*(\eta_s)\le L,
\]
and
\[
Q_s
\ge
L^2
\left(
\frac12I_C(\nu)-2\varepsilon
\right).
\]
Furthermore,
\[
\log\mathbb P_{\eta_s}(A_L(s))
=
-O(L\log L)
=
o(L^2),
\]
uniformly for \(s\in[s_0,s_1]\). Hence
\begin{align*}
&\mathbb E_{\eta_s}
\left[
e^{Q_s}
\mathbf1_{\{R_*(\eta_s)\le L\}}
\mathbf1_{\{\eta_s/L\in G\}}
\right]
\\
&\qquad\ge
\exp\left\{
L^2
\left(
\frac12I_C(\nu)-2\varepsilon
\right)
-o(L^2)
\right\},
\end{align*}
uniformly for \(s\in[s_0,s_1]\).

Since
\[
Z_{s,L}^{\mathrm{cap}}
\le
e^{c_CL^2},
\]
we conclude that
\[
\liminf_{L\to\infty}
\frac1{L^2}
\log
\inf_{s\in[s_0,s_1]}
\mathbb Q_{s,L}^{\mathrm{cap}}
\left(
\frac{\eta_s}{L}\in G
\right)
\ge
-c_C+\frac12I_C(\nu)-2\varepsilon.
\]
Letting \(\varepsilon\downarrow0\) and then taking the supremum over
\(\nu\in G\cap\mathcal D_*\) gives
\[
\liminf_{L\to\infty}
\frac1{L^2}
\log
\inf_{s\in[s_0,s_1]}
\mathbb Q_{s,L}^{\mathrm{cap}}
\left(
\frac{\eta_s}{L}\in G
\right)
\ge
-\inf_{\nu\in G}\mathcal J_*(\nu).
\]
This proves the uniform LDP lower bound.

Finally, we show that \(\mathcal J_*\) is a good rate function.
The energy bound \eqref{eq:capacity-profile-energy-envelope}
gives \(\mathcal J_*\ge0\). For \(\nu\in\mathcal D_*\), we have
\(U^\nu\le h_*\) on \(S\). Integrating this inequality against
\(\mu_*\) and using symmetry of \(C\), we obtain
\[
v_C\nu(S)
\le v_C\int_S h_*\,d\nu
=\int_S U^\nu\,d\mu_*
\le\int_S h_*\,d\mu_*
=\frac{I_C(\mu_*)}{v_C}
=1.
\]
Here the first inequality follows from \(h_*\ge1\). Since \(S\)
is compact, the set of positive measures with total mass at most
\(1/v_C\) is weakly compact. By weak continuity of \(R_*\),
\(\mathcal D_*\) is a closed subset of this set and is therefore
weakly compact.

By weak continuity of \(I_C\), for each finite \(a\) the set
\[
\{\mathcal J_*\le a\}
=
\left\{\nu\in\mathcal D_*:
\tfrac12 I_C(\nu)\ge c_C-a\right\}
\]
is a closed subset of \(\mathcal D_*\), hence compact. Thus
\(\mathcal J_*\) is a good rate function.
\end{proof}

\begin{proof}(of Corollary \ref{cor:poissonian-capacity-selection})
The rate function is nonnegative, and its zero set is precisely the
set of maximizers of \(I_C\) over \(\mathcal D_*\). Hence \(\nu_*\)
is its unique zero.

Let \(\mathcal O\) be an open weak neighborhood of \(\nu_*\). Since
\(\mathcal D_*\) is compact,
\(\mathcal D_*\setminus\mathcal O\) is compact. By lower
semicontinuity of \(\mathcal J_*\) and uniqueness of its zero,
\[
\gamma_{\mathcal O}
:=
\inf_{\nu\in\mathcal D_*\setminus\mathcal O}
\mathcal J_*(\nu)
>0.
\]
The uniform LDP upper bound applied to the closed set
\(\mathcal D_*\setminus\mathcal O\) gives
\eqref{eq:capacity-selection-concentration}. More explicitly, for
every \(0<\delta_{\mathcal O}<\gamma_{\mathcal O}\),
\[
\sup_{s\in[s_0,s_1]}
\mathbb Q_{s,L}^{\mathrm{cap}}
\left(
\frac{\eta_s}{L}\notin\mathcal O
\right)
\le
e^{-\delta_{\mathcal O}L^2}
\]
for all sufficiently large \(L\).

It follows that
\[
\frac{\eta_s}{L}
\longrightarrow\nu_*
\]
in probability, uniformly for \(s\in[s_0,s_1]\). The total-mass map
\[
\nu\longmapsto\nu(S)
\]
is continuous for the weak topology on finite measures. Since
\[
\nu_*(S)=\frac1{v_C}>0,
\]
the continuous-mapping theorem gives
\[
\frac{\eta_s(S)}{L}
\longrightarrow
\frac1{v_C}
\]
and
\[
\frac{\eta_s}{\eta_s(S)}
=
\frac{\eta_s/L}{\eta_s(S)/L}
\longrightarrow
\frac{\nu_*}{\nu_*(S)}
=
\mu_*.
\]
Here the normalized measure may be defined arbitrarily on
\(\{\eta_s(S)=0\}\), whose probability under the tilted law tends to
zero.

Finally, weak convergence on the mass-bounded set \(\mathcal D_*\)
implies uniform convergence of covariance potentials. Therefore
\[
\frac1L U^{\eta_s}
=
U^{\eta_s/L}
\longrightarrow
U^{\nu_*}
=
h_*
\]
uniformly on \(S\), in probability.
\end{proof}

\begin{proof}(of Theorem \ref{thm:capacity-profile-matching-transfer})
The Poisson--Cameron--Martin identity gives
\begin{equation}
\label{eq:capacity-profile-master-identity}
e^{-s\sigma(S)}
=
\mathbb E_{\eta_s,\bar b}
\left[
\exp\left\{
Q_s
-
s\int_S
e^{\bar b(x)+U^{\eta_s}(x)}\,\sigma(dx)
\right\}
\right].
\end{equation}
On the event
\[
\{R_*(\eta_s)\le L\},
\]
the definition of \(R_*\) implies
\[
U^{\eta_s}(x)\le Lh_*(x),
\qquad x\in S.
\]
Therefore
\[
\int_S
e^{\bar b(x)+U^{\eta_s}(x)}\,\sigma(dx)
\le
E_*(L).
\]
Restricting the expectation in
\eqref{eq:capacity-profile-master-identity} to this event gives
\begin{align*}
e^{-s\sigma(S)}
&\ge
\mathbb E_{\eta_s,\bar b}
\left[
e^{Q_s-sE_*(L)}
\mathbf 1_{\{R_*(\eta_s)\le L\}}
\right]
\\
&=
\mathbb E_{\eta_s}
\left[
e^{Q_s}
\mathbf 1_{\{R_*(\eta_s)\le L\}}
\right]
\mathbb E_{\bar b}
\left[
e^{-sE_*(L)}
\right]
\\
&=
Z_{s,L}^{\mathrm{cap}}\,
\mathbb E_{\bar b}
\left[
e^{-sE_*(L)}
\right],
\end{align*}
where the second line uses the independence of
\(\eta_s\) and \(\bar b\). This proves
\eqref{eq:capacity-profile-matching-balance}.

By
\eqref{eq:capacity-selection-partition-growth},
\[
\frac1{L^2}
\log Z_{s,L}^{\mathrm{cap}}
\longrightarrow c_C.
\]
It follows from
\eqref{eq:capacity-profile-matching-balance} that
\[
\limsup_{L\to\infty}
\frac1{L^2}
\log
\mathbb E_{\bar b}
\left[
e^{-sE_*(L)}
\right]
\le
-c_C.
\]

For the reverse bound, let \(W(h_*)\) denote the isonormal Gaussian
variable corresponding to \(h_*\). Since
\[
\frac12\|h_*\|_{\mathcal H_C}^2=c_C,
\]
the Cameron--Martin formula yields
\begin{equation}
\label{eq:profile-shifted-cameron-martin}
\mathbb E_{\bar b}
\left[
e^{-sE_*(L)}
\right]
=
e^{-c_CL^2}
\mathbb E_{\bar b}
\left[
e^{-sE}e^{LW(h_*)}
\right].
\end{equation}
Because \(E<\infty\) and \(W(h_*)\in\mathbb R\) almost surely, there
exist \(R,M<\infty\) such that
\[
p_{R,M}
:=
\mathbb P
\left(
W(h_*)\ge-R,\ E\le M
\right)
>0.
\]
On this event,
\[
e^{-sE}e^{LW(h_*)}
\ge
e^{-sM-LR}.
\]
Consequently,
\[
\mathbb E_{\bar b}
\left[
e^{-sE_*(L)}
\right]
\ge
p_{R,M}
\exp\{-c_CL^2-LR-sM\}.
\]
Dividing logarithms by \(L^2\) gives
\[
\liminf_{L\to\infty}
\frac1{L^2}
\log
\mathbb E_{\bar b}
\left[
e^{-sE_*(L)}
\right]
\ge
-c_C.
\]
Together with the upper bound, this proves
\eqref{eq:profile-shifted-laplace-asymptotic}.
\end{proof}

\begin{proof}(of Theorem \ref{thm:poisson-correction})
Put
\(q(x):=\frac12x^{\mathsf T}Cx\), \(x\in[0,\infty)^m\).
The capacity-profile energy inequality
\eqref{eq:capacity-profile-energy-envelope} gives
\[
q(x)=\frac12 I_C(x)\le c_C R_*(x)^2\le c_C,
\qquad x\in\mathcal D_*.
\]
By the uniqueness assumption, equality holds precisely at \(x=\nu_*\).
Moreover,
\[
|\nu_*|_1
:=
\sum_{i=1}^m\nu_{*,i}
=
\nu_*(S)
=
\frac1{v_C}.
\]
We first prove the lower bound of \eqref{eq:poisson-expansion}. Define
\[
n_L
:=
\bigl(
\lfloor L\nu_{*,1}\rfloor,\ldots,
\lfloor L\nu_{*,m}\rfloor
\bigr)
\in\mathbb N_0^m.
\]
By construction, \(n_L\le L\nu_*\) componentwise. Since \(C\)
is entrywise nonnegative, multiplication by \(C\) preserves
this inequality, so
\[
Cn_L\le LC\nu_*=Lh_*.
\]
Thus \(R_*(n_L)\le L\), so the configuration \(N_s=n_L\)
contributes to \(Z_{s,L}^{\mathrm{cap}}\).

By the definition of \(n_L\), we have
\(n_L=L\nu_*+O(1)\), with a bounded rounding error in each
coordinate. Expanding the quadratic form gives
\[
\frac12 n_L^{\mathsf T}Cn_L
=
\frac{L^2}{2}\nu_*^{\mathsf T}C\nu_*+O(L)
=
c_CL^2+O(L).
\]
The coordinates of \(N_s\) are independent, and hence
\[
\mathbb P(N_s=n_L)
=
\prod_{i=1}^m
e^{-s\sigma_i}
\frac{(s\sigma_i)^{n_{L,i}}}{n_{L,i}!}.
\]
Stirling's formula gives, uniformly for
\(s\in[s_0,s_1]\),
\begin{align*}
\log\mathbb P(N_s=n_L)
&=
-\sum_{i=1}^m n_{L,i}\log n_{L,i}
+
O(L) = -|\nu_*|_1L\log L + O(L)
\\
&=
-\frac{L}{v_C}\log L
+
O(L).
\end{align*}
We use the convention \(0\log 0=0\).
Since \(R_*(n_L)\le L\), the event \(\{N_s=n_L\}\) contributes
to \(Z_{s,L}^{\mathrm{cap}}\). Retaining this contribution gives,
for some \(K<\infty\) and all sufficiently large \(L\),
\begin{align}
\log Z_{s,L}^{\mathrm{cap}}
&\ge
\frac12 n_L^{\mathsf T}Cn_L
+\log\mathbb P(N_s=n_L)
\notag\\
&\ge
c_CL^2-\frac{L}{v_C}\log L-KL,
\label{eq:poisson-correction-lower-bound}
\end{align}
uniformly for \(s\in[s_0,s_1]\).

We now prove the upper bound. Fix \(0<\varepsilon<1/(mv_C)\).
The set
\[
\mathcal D_{*,\varepsilon}
:=
\left\{
x\in\mathcal D_*:
\|x-\nu_*\|_\infty\ge\varepsilon
\right\}
\]
is compact because it is a closed subset of \(\mathcal D_*\),
whose compactness was established in the proof of
Theorem~\ref{thm:poissonian-capacity-selection}.
Since \(q\) is continuous and \(\nu_*\) is its unique maximizer
over \(\mathcal D_*\), there exists \(\delta_\varepsilon>0\) such that
\begin{equation}
\label{eq:poisson-correction-energy-gap}
q(x)
\le
c_C-\delta_\varepsilon,
\qquad
x\in\mathcal D_{*,\varepsilon}.
\end{equation}

Writing the expectation as a sum over occupation vectors gives
\[
Z_{s,L}^{\mathrm{cap}}
=
\sum_{\substack{n\in\mathbb N_0^m\\
R_*(n)\le L}}
\exp\left\{
\frac12n^{\mathsf T}Cn
\right\}
\mathbb P(N_s=n).
\]
By homogeneity,
\[
R_*(n)\le L
\quad\Longleftrightarrow\quad
\frac nL\in\mathcal D_*,
\]
and
\[
\frac12n^{\mathsf T}Cn
=
L^2q\left(\frac nL\right).
\]
We separate the occupation vectors according to whether
\[
\left\|
\frac nL-\nu_*
\right\|_\infty
\ge\varepsilon
\quad \text{or}
\quad 
\left\|
\frac nL-\nu_*
\right\|_\infty
<\varepsilon.
\]
For the first class,
\eqref{eq:poisson-correction-energy-gap} gives
\[
\frac12n^{\mathsf T}Cn
\le
(c_C-\delta_\varepsilon)L^2.
\]
Since \(\mathcal D_*\) is compact, it is bounded. Consequently, the
number of lattice points \(n\in\mathbb N_0^m\) satisfying
\(n/L\in\mathcal D_*\) is \(O(L^m)\), so the total contribution of the vectors in
the first class is bounded by
\begin{equation}
\label{eq:poisson-correction-far-contribution}
O(L^m)
\exp\left\{
(c_C-\delta_\varepsilon)L^2
\right\}.
\end{equation}
For vectors of the second class,
\begin{align*}
\left|
\frac{|n|_1}{L}-|\nu_*|_1
\right|
=
\left|
\sum_{i=1}^m
\left(
\frac{n_i}{L}-\nu_{*,i}
\right)
\right|
\le
\sum_{i=1}^m
\left|
\frac{n_i}{L}-\nu_{*,i}
\right|
\le
m\varepsilon.
\end{align*}
Since \(|\nu_*|_1=1/v_C\), it follows that
\begin{equation}
\label{eq:poisson-correction-near-count}
|n|_1
\ge
\left(
\frac1{v_C}-m\varepsilon
\right)L.
\end{equation}
Since the random variable
\(|N_s|_1 = \sum_{i=1}^mN_{s,i}\)
is Poisson with mean
\(s\sum_{i=1}^m\sigma_i = s\sigma(S)\), 
the standard Poisson upper-tail estimate gives
\begin{align}
\mathbb P\left(
|N_s|_1
\ge
\left(
\frac1{v_C}-m\varepsilon
\right)L
\right)
\le
\exp\left\{
-
\left(
\frac1{v_C}-m\varepsilon
\right)L\log L
+
O(L)
\right\},
\label{eq:poisson-correction-count-tail}
\end{align}
uniformly for \(s\in[s_0,s_1]\).
Finally, for every occupation vector \(n\) satisfying the cutoff
\(R_*(n)\le L\) in \(Z_{s,L}^{\mathrm{cap}}\), we have
\(n/L\in\mathcal D_*\) and hence \(q(n/L)\le c_C\).
Therefore the total contribution of the occupation vectors within
\(\varepsilon\) of \(\nu_*\) is at most
\begin{align}
\exp\left\{
c_CL^2
-
\left(
\frac1{v_C}-m\varepsilon
\right)L\log L
+
O(L)
\right\}.
\label{eq:poisson-correction-near-contribution}
\end{align}
Combining
\eqref{eq:poisson-correction-far-contribution} and
\eqref{eq:poisson-correction-near-contribution}, we obtain
\begin{align*}
Z_{s,L}^{\mathrm{cap}}
\le
O(L^m)
\exp\left\{
(c_C-\delta_\varepsilon)L^2
\right\}
+
\exp\left\{
c_CL^2
-
\left(
\frac1{v_C}-m\varepsilon
\right)L\log L
+
O(L)
\right\}.
\end{align*}
The first term is exponentially smaller than the second on the
\(L^2\)-scale. Hence
\begin{equation}
\label{eq:poisson-correction-upper-bound}
\log Z_{s,L}^{\mathrm{cap}}
\le
c_CL^2
-
\left(
\frac1{v_C}-m\varepsilon
\right)L\log L
+
O(L),
\end{equation}
uniformly for \(s\in[s_0,s_1]\).

Combining
\eqref{eq:poisson-correction-lower-bound} and
\eqref{eq:poisson-correction-upper-bound}, dividing by
\(L\log L\), and first letting \(L\to\infty\) and then
\(\varepsilon\downarrow0\), we obtain
\[
\lim_{L\to\infty}
\sup_{s\in[s_0,s_1]}
\left|
\frac{
\log Z_{s,L}^{\mathrm{cap}}-c_CL^2
}{
L\log L
}
+
\frac1{v_C}
\right|
=
0.
\]
This proves
\eqref{eq:poisson-correction}.
\end{proof}

\begin{proof}(of Theorem \ref{thm:poisson-correction-joint-transform})
Identify measures on \(S\) with their mass vectors, and let
\(A=\{i:\nu_{*,i}>0\}\) and \(B=S\setminus A\). For \(i\in A\),
the function
\[
x\longmapsto L\nu_{*,i}x-s\sigma_i e^x
\]
attains its maximum at
\(x=\log L+\log(\nu_{*,i}/(s\sigma_i))\). For \(i\in B\), we have \(\nu_{*,i}=0\), so the function reduces
to \(-s\sigma_i e^x\), whose supremum is zero as \(x\to-\infty\). Summing these bounds and using
\(\sum_i\nu_{*,i}=1/v_C\), we obtain
\begin{equation}
\label{eq:joint-transform-coordinate-bound}
LZ_*-sE
\le
\frac{L}{v_C}\log L
+
L\sum_{i\in A}\nu_{*,i}
\left(\log\frac{\nu_{*,i}}{s\sigma_i}-1\right).
\end{equation}
This proves the upper bound.

For the lower bound, write \(C=(C_{ij})_{i,j=1}^m\) for the
covariance matrix of \(\bar b\), where
\[
C_{ij}:=\mathbb E[\bar b(i)\bar b(j)].
\]
Let
\[
V:=\{Cx:x\in\mathbb R^m\}
\]
be its column space. The Gaussian vector \(\bar b\) has support
\(V\) and a nondegenerate Gaussian density on \(V\). Indeed, \(\bar b\) has the same law as \(C^{1/2}G\), where
\(G\sim N(0,I_m)\), so it has a strictly positive Gaussian density
on \(\operatorname{Ran}C^{1/2}=\operatorname{Ran}C=V\). We will construct a vector in \(V\) that attains
the maximizing values on \(A\) and incurs a Laplace penalty of
order \(o(L)\) on \(B\).

First, \(\nu_*\) is the unique nonnegative solution of
\(C\lambda=h_*\). Indeed, any such \(\lambda\) satisfies
\(R_*(\lambda)=1\), and \(\lambda-\nu_*\in\ker C\) gives
\(I_C(\lambda)=I_C(\nu_*)=2c_C\). Thus \(\lambda\) also maximizes
\(I_C\) over \(\mathcal D_*\), so \(\lambda=\nu_*\).

The coordinate projection \(V\to\mathbb R^A\), \(x\mapsto x_A\),
is surjective. Otherwise, a nonzero vector orthogonal to its image,
extended by zero on \(B\), would give a nonzero vector
\(q\in V^\perp=\ker C\) supported on \(A\). Since \(\nu_*\) is
strictly positive on \(A\), for sufficiently small
\(\varepsilon>0\) the vector \(\nu_*+\varepsilon q\) would be a
distinct nonnegative solution of \(C\lambda=h_*\).

For \(x\in\mathbb R^m\), write \(x_A=(x_i)_{i\in A}\) and
\(x_B=(x_i)_{i\in B}\) for its coordinate restrictions.
If \(B\ne\varnothing\), put
\[
W:=\{x_B:x\in V,\ x_A=0\}\subseteq\mathbb R^B.
\]
Suppose that \(W\) is disjoint from the open negative orthant
\((-\infty,0)^B\). By the Gordan--Stiemke theorem of the
alternative \cite[Lemma~1.2]{SaundersSchneider1979}, there exists
a nonzero vector \(q_B\in W^\perp\) with \(q_B\ge0\) coordinatewise.

If \(x,x'\in V\) have \(x_A=x'_A\), then \((x-x')_B\in W\).
Thus \(q_B^{\mathsf T}x_B=q_B^{\mathsf T}x'_B\), so
\(q_B^{\mathsf T}x_B\) depends only on \(x_A\). By surjectivity
of the projection, it defines a linear functional on
\(\mathbb R^A\). Writing this functional as
\(-q_A^{\mathsf T}x_A\), we obtain
\[
q_A^{\mathsf T}x_A+q_B^{\mathsf T}x_B=0,
\qquad x\in V.
\]
Consequently, \(q=(q_A,q_B)\) belongs to \(V^\perp=\ker C\).
For sufficiently small \(\varepsilon>0\),
\(\nu_*+\varepsilon q\) is nonnegative, because \(\nu_*\) is
strictly positive on \(A\) and \(q_B\ge0\). Since \(q_B\ne0\),
this gives a distinct nonnegative solution of \(C\lambda=h_*\),
a contradiction. Thus there exists \(d\in V\) with \(d_A=0\)
and \(d_i<0\) for every \(i\in B\).

By surjectivity of the projection onto \(\mathbb R^A\), choose
\(f,g\in V\) such that
\[
f_i=1,
\qquad
g_i=\log\frac{\nu_{*,i}}{s\sigma_i},
\qquad i\in A.
\]
When \(B\ne\varnothing\), add a sufficiently large positive
multiple of \(d\) to \(f\) so that \(f_i<1\) for every \(i\in B\).
Set \(x_L=(\log L)f+g\). On \(A\), the coordinates of \(x_L\)
attain the maxima used in
\eqref{eq:joint-transform-coordinate-bound}. On \(B\), we have
\[
s\sum_{i\in B}\sigma_i e^{x_{L,i}}
=
s\sum_{i\in B}\sigma_i e^{g_i}L^{f_i}
=o(L).
\]
Hence the exponent evaluated at \(x_L\) equals the right-hand
side of \eqref{eq:joint-transform-coordinate-bound} minus \(o(L)\).

For \(L>e\), put \(r_L=1/\log L\) and let
\[
D_L:=\{x\in V:\|x-x_L\|_\infty\le r_L\}.
\]
For \(x=(x_1,\ldots,x_m)^{\mathsf T}\in V\), define
\[
P(x):=s\sum_{i=1}^m\sigma_i e^{x_i},
\qquad
\Psi_L(x):=L\nu_*^{\mathsf T}x-P(x).
\]
Then \(\Psi_L(\bar b)=LZ_*-sE\). We bound this exponent from below
on \(\{\bar b\in D_L\}\) by comparing \(\Psi_L(x)\) with
\(\Psi_L(x_L)\) for every \(x\in D_L\).

Since \(|x_i-x_{L,i}|\le r_L\) for each \(i\), we have
\[
\left|L\nu_*^{\mathsf T}(x-x_L)\right|
\le Lr_L\sum_{i=1}^m\nu_{*,i}
=\frac{Lr_L}{v_C},
\qquad
P(x)\le e^{r_L}P(x_L).
\]
On \(A\), the maximizing coordinates satisfy
\(s\sigma_i e^{x_{L,i}}=L\nu_{*,i}\). The contribution from \(B\)
is \(o(L)\), as shown above. Hence
\[
P(x_L)=\frac{L}{v_C}+o(L).
\]
Combining the two estimates, for every \(x\in D_L\) we obtain
\[
\Psi_L(x)
\ge
\Psi_L(x_L)
-\frac{Lr_L}{v_C}
-(e^{r_L}-1)P(x_L).
\]
Both error terms are \(O(Lr_L)=o(L)\), since \(r_L=1/\log L\).
Thus
\[
\inf_{x\in D_L}\Psi_L(x)\ge \Psi_L(x_L)-o(L).
\]

We next estimate the Gaussian probability of \(D_L\).
Let \(d=\dim V\). The density of \(\bar b\) with respect to
\(d\)-dimensional Lebesgue measure on \(V\) is of the form
\[
K\exp\left\{-\frac12
\bigl\langle x,(C|_V)^{-1}x\bigr\rangle\right\},
\qquad x\in V,
\]
where \(K>0\). Since \(\|x_L\|_\infty=O(\log L)\), every
\(x\in D_L\) has Euclidean norm \(O(\log L)\), uniformly over
\(D_L\). Thus the density on \(D_L\) is bounded below by
\(K\exp\{-K_1(\log L)^2\}\) for some \(K_1<\infty\).
Moreover, \(D_L\) is a translate of the unit ball of
\(\|\cdot\|_\infty\) in \(V\), scaled by \(r_L\). Its volume is
therefore a positive constant times \(r_L^d\). Consequently,
\[
\log\mathbb P(\bar b\in D_L)
\ge -K_1(\log L)^2-d\log\log L+O(1)
=-o(L).
\]

Restricting the expectation to \(\{\bar b\in D_L\}\) now yields
\[
\log\mathbb E[e^{LZ_*-sE}]
\ge
\inf_{x\in D_L}\Psi_L(x)
+
\log\mathbb P(\bar b\in D_L)
\ge
\Psi_L(x_L)-o(L).
\]
On \(A\), the coordinates of \(x_L\) attain the individual maxima
used in \eqref{eq:joint-transform-coordinate-bound}. On \(B\),
the linear terms vanish and the total Laplace penalty is \(o(L)\).
Thus
\[
\Psi_L(x_L)
=
\frac{L}{v_C}\log L
+
L\sum_{i\in A}\nu_{*,i}
\left(\log\frac{\nu_{*,i}}{s\sigma_i}-1\right)
-
s\sum_{i\in B}\sigma_i e^{x_{L,i}},
\qquad
s\sum_{i\in B}\sigma_i e^{x_{L,i}}=o(L).
\]
The lower bound obtained by restricting the expectation to
\(\{\bar b\in D_L\}\), together with
\eqref{eq:joint-transform-coordinate-bound}, now proves
\eqref{eq:joint-transform-linear-correction}.
\end{proof}

\begin{proof}(of Theorem \ref{thm:refined-finite-state-asymptotics})
Since \(\mu_*\) has full support, the equilibrium relations give
\[
C\mu_*=v_C\mathbf1.
\]
Consequently,
\[
h_*=\frac{C\mu_*}{v_C}=\mathbf1
\]
and
\[
\nu_*=\frac{\mu_*}{v_C}=C^{-1}\mathbf1.
\]
In particular,
\[
\nu_*^{\mathsf T}\mathbf1=\frac1{v_C},
\qquad
\frac12\mathbf1^{\mathsf T}C^{-1}\mathbf1
=
\frac1{2v_C}
=
c_C.
\]
We first prove the Laplace expansion. Let \(A:=C^{-1}\). Since
\(\bar b\) is a nondegenerate centered Gaussian vector with covariance
\(C\),
\[
\mathbb E[e^{-se^LE}]
=
\frac1{(2\pi)^{m/2}(\det C)^{1/2}}
\int_{\mathbb R^m}
\exp\left\{
-\frac12x^{\mathsf T}Ax
-se^L\sum_{i=1}^m\sigma_i e^{x_i}
\right\}dx.
\]
Make the change of variables
\[
x=-L\mathbf1+(\log L)\mathbf1+y.
\]
Since
\[
A\mathbf1=\nu_*,
\qquad
\mathbf1^{\mathsf T}A\mathbf1=\frac1{v_C},
\]
the exponent becomes
\begin{align*}
&-c_CL^2
+\frac{L}{v_C}\log L
-\frac{(\log L)^2}{2}
\mathbf1^{\mathsf T}A\mathbf1
\\
&\quad
+
L\left(
\nu_*^{\mathsf T}y
-s\sum_{i=1}^m\sigma_i e^{y_i}
\right)
-(\log L)\mathbf1^{\mathsf T}Ay
-\frac12y^{\mathsf T}Ay.
\end{align*}
Define
\[
\Phi_s(y)
:=
\nu_*^{\mathsf T}y
-s\sum_{i=1}^m\sigma_i e^{y_i}.
\]
Because every \(\nu_{*,i}\) is positive, \(\Phi_s\) is strictly
concave and has a unique maximizer \(y^*\), determined by
\[
s\sigma_i e^{y_i^*}=\nu_{*,i}.
\]
Thus
\[
y_i^*
=
\log\frac{\nu_{*,i}}{s\sigma_i},
\]
and
\[
\sup_{y\in\mathbb R^m}\Phi_s(y)
=
\sum_{i=1}^m
\nu_{*,i}
\left(
\log\frac{\nu_{*,i}}{s\sigma_i}-1
\right)
=
\Gamma_s.
\]
Let \(J_L\) denote the integral above. Since
\(\Phi_s(y)\le\Gamma_s\), completing the square gives
\[
J_L
\le
e^{L\Gamma_s+\frac12(\log L)^2\mathbf1^{\mathsf T}A\mathbf1}
\int_{\mathbb R^m}e^{-\frac12 z^{\mathsf T}Az}\,dz.
\]
The Gaussian integral is finite because \(A\) is positive definite.
Thus \(\log J_L\le L\Gamma_s+O((\log L)^2)\).

Conversely, for every \(\varepsilon>0\), continuity of \(\Phi_s\)
gives a fixed ball around its maximizer on which
\(\Phi_s\ge\Gamma_s-\varepsilon\). On that ball, the remaining
terms in the exponent are bounded below by
\(-K_\varepsilon(1+\log L)\) for some \(K_\varepsilon<\infty\).
Integrating over the ball gives
\[
\liminf_{L\to\infty}\frac1L\log J_L
\ge \Gamma_s-\varepsilon.
\]
Letting \(\varepsilon\downarrow0\) and combining the two bounds
yields \(\log J_L=L\Gamma_s+o(L)\).
Since \((\log L)^2=o(L)\), this proves
\eqref{eq:refined-finite-state-laplace}.

We next prove the lower-tail expansion. The event
\(E\le e^{-t}\)
is equivalent, after the change of variables
\(x=-t\mathbf1+y\), to \(\sum_{i=1}^m\sigma_i e^{y_i}\le1\).
Therefore
\begin{align*}
\mathbb P(E\le e^{-t})
=
\frac{e^{-c_Ct^2}}
{(2\pi)^{m/2}(\det C)^{1/2}}
\int_{\mathcal K}
\exp\left\{
t\nu_*^{\mathsf T}y
-\frac12y^{\mathsf T}Ay
\right\}dy,
\end{align*}
where
\[
\mathcal K
:=
\left\{
y\in\mathbb R^m:
\sum_{i=1}^m\sigma_i e^{y_i}\le1
\right\}.
\]
Put \(y_i^*:=\log(\mu_{*,i}/\sigma_i)\). Since
\(\sum_i\mu_{*,i}=1\), we have
\(\sum_i\sigma_i e^{y_i^*}=1\), so \(y^*\in\mathcal K\).
For \(y\in\mathcal K\), the inequality \(\log u\le u-1\) gives
\[
\nu_*^{\mathsf T}(y-y^*)
=
\frac1{v_C}\sum_{i=1}^m\mu_{*,i}
\log\frac{\sigma_i e^{y_i}}{\mu_{*,i}}
\le
\frac1{v_C}\left(\sum_{i=1}^m\sigma_i e^{y_i}-1\right)
\le0.
\]
Thus \(y^*\) maximizes \(\nu_*^{\mathsf T}y\) on \(\mathcal K\),
with maximum
\[
\Lambda=\nu_*^{\mathsf T}y^*
=\sum_{i=1}^m\nu_{*,i}\log\frac{\mu_{*,i}}{\sigma_i}.
\]

Let \(J_t\) denote the integral over \(\mathcal K\) in the
probability formula above. The upper bound
\[
J_t\le e^{t\Lambda}
\int_{\mathbb R^m}e^{-\frac12y^{\mathsf T}Ay}\,dy
\]
gives \(\limsup_{t\to\infty}t^{-1}\log J_t\le\Lambda\).

For the lower bound, fix \(\varepsilon>0\) and choose
\(0<\delta<v_C\varepsilon/2\). Set
\(y_\delta:=y^*-\delta\mathbf1\). Since
\[
\sum_{i=1}^m \sigma_i e^{y_{\delta,i}}
=
e^{-\delta}\sum_{i=1}^m \sigma_i e^{y_i^*}
=
e^{-\delta}<1.
\]
Since the map \(y\mapsto\sum_{i=1}^m \sigma_i e^{y_i}\) is
continuous and its value at \(y_\delta\) is strictly less than
\(1\), some open ball centered at \(y_\delta\) is contained in
\(\mathcal K\). Moreover,
\[
\nu_*^{\mathsf T}y_\delta
=
\Lambda-\delta\sum_{i=1}^m\nu_{*,i}
=
\Lambda-\frac{\delta}{v_C}
>
\Lambda-\frac{\varepsilon}{2}.
\]
By continuity of \(y\mapsto\nu_*^{\mathsf T}y\), we may shrink the
ball so that \(\lvert\nu_*^{\mathsf T}(y-y_\delta)\rvert
<\varepsilon/2\) throughout it. The resulting ball
\(B\subset\mathcal K\) is independent of \(t\) and satisfies
\(\nu_*^{\mathsf T}y>\Lambda-\varepsilon\) for every \(y\in B\). Hence
\[
J_t\ge e^{t(\Lambda-\varepsilon)}
\int_B e^{-\frac12y^{\mathsf T}Ay}\,dy.
\]
The last integral is a fixed positive constant. Taking logarithms,
dividing by \(t\), and letting \(\varepsilon\downarrow0\) gives
\(\liminf_{t\to\infty}t^{-1}\log J_t\ge\Lambda\).

It follows that \(\log J_t=t\Lambda+o(t)\). Substituting into the
probability formula gives
\[
\log\mathbb P(E\le e^{-t})=-c_Ct^2+t\Lambda+o(t),
\]
which proves \eqref{eq:refined-finite-state-tail}.
\end{proof}

\begin{proof}(of Theorem \ref{thm:compact-space-joint-transform})
Put \(m_*:=\nu_*(S)=1/v_C\) and define
\[
F_s(g):=\int_S g\,d\nu_*-s\int_S e^g\,d\sigma,
\qquad g\in C(S).
\]
The exact recentering identity
\[
LZ_*-sE=m_*L\log L+L F_s\bigl(\bar b-(\log L)1\bigr)
\]
bounds the normalized logarithm
\[
\frac{\log\mathbb E[e^{LZ_*-sE}]-m_*L\log L}{L}
\]
from above by \(\sup_{g\in C(S)}F_s(g)\).

For the lower bound, fix \(g\in\mathcal H_C\) and
\(\varepsilon>0\). Set \(u_L=(\log L)1+g\) and let
\(B_\varepsilon\) be the open uniform ball of radius
\(\varepsilon\) about zero in \(C(S)\). The Cameron--Martin
formula and symmetry of the centered Gaussian law give
\[
\mathbb P(\bar b\in u_L+B_\varepsilon)
\ge
e^{-\|u_L\|_{\mathcal H_C}^2/2}
\mathbb P(\bar b\in B_\varepsilon).
\]
Indeed, the first-chaos variable associated with \(u_L\) has
conditional mean zero on \(B_\varepsilon\), so Jensen's inequality
gives the bound. The centered ball has positive probability and
\(\|u_L\|_{\mathcal H_C}^2=O((\log L)^2)=o(L)\).

On the event \(\bar b\in u_L+B_\varepsilon\), set
\(f_L:=\bar b-(\log L)\mathbf 1\). Since
\(u_L=(\log L)\mathbf 1+g\), we have
\(\|f_L-g\|_\infty<\varepsilon\). Thus
\(f_L\ge g-\varepsilon\) and \(e^{f_L}\le e^\varepsilon e^g\)
pointwise on \(S\). Using \(\nu_*(S)=m_*\), we obtain
\begin{align*}
F_s(f_L)
\ge \int_S g\,d\nu_*-m_*\varepsilon
     -s e^\varepsilon\int_S e^g\,d\sigma
=F_s(g)-m_*\varepsilon
     -s(e^\varepsilon-1)\int_S e^g\,d\sigma.
\end{align*}
Restricting the expectation to this ball, taking \(L\to\infty\),
and then letting \(\varepsilon\downarrow0\) gives a lower bound
of \(F_s(g)\) for the limit inferior. Uniform density of
\(\mathcal H_C\) and continuity of \(F_s\) in the uniform norm
identify the limit as \(\sup_{g\in C(S)}F_s(g)\).

To evaluate \(\sup_{g\in C(S)}F_s(g)\), fix \(g\in C(S)\)
and vary the additive constant \(a\in\mathbb R\). We have
\[
F_s(g+a)
=
m_*\int_S g\,d\mu_*+m_*a
-s\sigma(S)e^a\int_S e^g\,d\widehat\sigma.
\]
This is strictly concave in \(a\), and its derivative vanishes at
\[
e^a=\frac{m_*}{s\sigma(S)\int_S e^g\,d\widehat\sigma}.
\]
Substituting this value gives
\[
\sup_{a\in\mathbb R}F_s(g+a)
=
m_*\left[
\int_S g\,d\mu_*
-\log\int_S e^g\,d\widehat\sigma
+\log\frac{m_*}{s\sigma(S)}-1
\right].
\]
Since \(C(S)\) is closed under addition of constants,
\[
\sup_{g\in C(S)}F_s(g)
=
\sup_{g\in C(S)}\sup_{a\in\mathbb R}F_s(g+a).
\]
The variational formula for relative entropy identifies the supremum
of \(\int_S g\,d\mu_*-\log\int_S e^g\,d\widehat\sigma\) over
\(g\in C(S)\) as \(D(\mu_*\Vert\widehat\sigma)\).
Thus \(\sup_{g\in C(S)}F_s(g)=\Gamma_s\), proving
\eqref{eq:compact-space-joint-transform}. The expansion for
\(\log\mathbb E[e^{-sE_*(L)}]\) follows from
\eqref{eq:profile-shifted-cameron-martin}. Inserting this expansion
into \eqref{eq:capacity-profile-matching-balance} gives
\eqref{eq:compact-space-partition-upper}.
\end{proof}

\begin{proof}(of Theorem \ref{thm:refined-compact-space-tail})
Let \(A_*:=\{x\in S:h_*(x)=1\}\). The equilibrium relations give
\(h_*\ge1\) on \(S\) and \(\mu_*(A_*)=1\). Since
\(\mu_*\ll\sigma\), the restricted measure
\(\sigma_*:=\sigma|_{A_*}\) has strictly positive mass. Set
\begin{equation}
\label{eq:def-restr-measure}
\widehat\sigma_*:=\frac{\sigma_*}{\sigma(A_*)}.
\end{equation}
For \(g\in C(S)\), define
\[
F_t(g):=\int_S e^{g(x)-t(h_*(x)-1)}\,\sigma(dx),
\qquad
F_\infty(g):=\int_{A_*}e^{g(x)}\,\sigma(dx).
\]
Then \(F_t(g)\ge F_\infty(g)\), and dominated convergence gives
\(F_t(g)\to F_\infty(g)\) for every fixed \(g\in C(S)\).
Writing \(Z_*=\int_S\bar b\,d\nu_*\), the Cameron--Martin formula
for the shift \(-t h_*\) gives
\begin{equation}
\label{eq:compact-tail-cameron-martin}
\mathbb P(E\le e^{-t})
=
e^{-c_Ct^2}
\mathbb E\!\left[
e^{t Z_*}\mathbf1_{\{F_t(\bar b)\le1\}}
\right].
\end{equation}
Here \(Z_*\) is the Gaussian coordinate associated with \(h_*\),
and \(\|h_*\|_{\mathcal H_C}^2/2=c_C\).

We first evaluate the variational problem for the limiting constraint.
For each \(g\in C(S)\), the function $F_\infty$ composed with
\(g-\log F_\infty(g)\) satisfies
\(F_\infty(g-\log F_\infty(g))=1\). Indeed, since \(\sigma(A_*)>0\), we have \(F_\infty(g)>0\) for every
\(g\in C(S)\). Subtracting the constant \(\log F_\infty(g)\)
from \(g\) gives
\[
F_\infty\bigl(g-\log F_\infty(g)\bigr)
=
\frac{1}{F_\infty(g)}\int_{A_*}e^{g(x)}\,\sigma(dx)
=1.
\]
Recall that \(\nu_*=\mu_*/v_C\) and
\(F_\infty(g)=\sigma(A_*)\int_S e^g\,d\widehat\sigma_*\). We claim that
\begin{align*}
\sup_{\substack{g\in C(S)\\F_\infty(g)\le1}}\int_S g\,d\nu_*
&=
\sup_{g\in C(S)}
\left[
\int_S g\,d\nu_*-\frac1{v_C}\log F_\infty(g)
\right]\\
&=
\frac1{v_C}
\left[D(\mu_*\Vert\widehat\sigma_*)-\log\sigma(A_*)\right].
\end{align*}
For \(g\in C(S)\), set \(\widetilde g:=g-\log F_\infty(g)\).
Since \(F_\infty(\widetilde g)=1\), the function \(\widetilde g\)
satisfies the constraint \(F_\infty(\widetilde g)\le1\).
Using \(\nu_*(S)=1/v_C\), we have
\[
\int_S \widetilde g\,d\nu_*
=
\int_S g\,d\nu_*-\frac1{v_C}\log F_\infty(g).
\] 
Conversely, let \(g\in C(S)\) satisfy \(F_\infty(g)\le1\).
Then \(\log F_\infty(g)\le0\), and hence
\[
\int_S g\,d\nu_*
\le
\int_S g\,d\nu_*-\frac1{v_C}\log F_\infty(g).
\]
Taking the supremum over all \(g\) satisfying \(F_\infty(g)\le1\)
shows that the constrained supremum is bounded above by the
supremum of the right-hand side over all \(g\in C(S)\). Thus the two suprema below agree and our claim is true.

Next, since \(\mu_*(A_*)=1\), using \eqref{eq:def-restr-measure} we get
\[
D(\mu_*\Vert\widehat\sigma_*)
=
D(\mu_*\Vert\widehat\sigma)
+\log\frac{\sigma(A_*)}{\sigma(S)}.
\]
Thus the variational supremum is \(\Lambda\).

For the upper bound, recall that \(F_\infty\le F_t\).
On the event \(\{F_t(\bar b)\le1\}\) in
\eqref{eq:compact-tail-cameron-martin}, we therefore have
\(F_\infty(\bar b)\le1\). Hence \(\bar b\) satisfies the constraint
in the variational problem, and
\[
Z_*=\int_S\bar b\,d\nu_*
\le
\sup_{\substack{g\in C(S)\\F_\infty(g)\le1}}\int_S g\,d\nu_*
=\Lambda.
\] Hence
\[
\mathbb E\!\left[
e^{tZ_*}\mathbf1_{\{F_t(\bar b)\le1\}}
\right]\le e^{t\Lambda}.
\]
For the lower bound, fix \(\varepsilon>0\). Since
\[
\Lambda
=
\sup_{\substack{f\in C(S)\\F_\infty(f)\le1}}
\int_S f\,d\nu_*,
\]
we can choose \(g_0\in C(S)\) such that \(F_\infty(g_0)\le1\) and
\(\int_S g_0\,d\nu_*>\Lambda-\varepsilon/4\).
Choose \(a\in(0,v_C\varepsilon/4)\) and set \(g:=g_0-a\).
Then
\[
F_\infty(g)=e^{-a}F_\infty(g_0)\le e^{-a}<1.
\]
Since \(\nu_*(S)=1/v_C\), we also have
\[
\int_S g\,d\nu_*
=
\int_S g_0\,d\nu_*-\frac{a}{v_C}
>
\Lambda-\frac{\varepsilon}{2}.
\]
Choose \(\delta>0\) such that \(e^\delta F_\infty(g)<1\) and
\(\delta/v_C<\varepsilon/2\). Since \(F_t(g)\to F_\infty(g)\),
we have \(e^\delta F_t(g)<1\) for all sufficiently large \(t\).

Let \(B(g,\delta):=\{f\in C(S):\|f-g\|_\infty<\delta\}\).
For every \(f\in B(g,\delta)\), the pointwise bounds
\(g-\delta\le f\le g+\delta\) give
\[
F_t(f)\le e^\delta F_t(g)<1,
\qquad
\int_S f\,d\nu_*
\ge \int_S g\,d\nu_*-\frac{\delta}{v_C}
>\Lambda-\varepsilon.
\]
The support of the Gaussian law in \(C(S)\) is the uniform closure
of \(\mathcal H_C\), which is \(C(S)\) by assumption. Thus
\(p_{g,\delta}:=\mathbb P(\bar b\in B(g,\delta))>0\).
Restricting the expectation to this fixed ball gives
\[
\mathbb E\!\left[
e^{tZ_*}\mathbf1_{\{F_t(\bar b)\le1\}}
\right]
\ge p_{g,\delta}e^{t(\Lambda-\varepsilon)}
\]
for all sufficiently large \(t\). Since \(p_{g,\delta}\) is
independent of \(t\), taking logarithms, dividing by \(t\), and
then letting \(\varepsilon\downarrow0\) yields
\[
\liminf_{t\to\infty}\frac1t
\log\mathbb E\!\left[
e^{tZ_*}\mathbf1_{\{F_t(\bar b)\le1\}}
\right]
\ge\Lambda.
\]
Together with the upper bound and
\eqref{eq:compact-tail-cameron-martin}, this proves
\eqref{eq:refined-compact-space-tail}.
\end{proof}

\appendix

\section{Proof of Proposition \ref{prop:rkhs-capacity-identity}}
\label{appA}

Since \(S\) is compact, \(\mathcal M_1(S)\) is  compact in the
topology of weak convergence of probability measures. Since
\(C\) is continuous on \(S\times S\), the map
\(\mathcal M_1(S)\ni \mu\longmapsto I_C(\mu)\in[0,+\infty)\)
is   continuous in this topology. Hence there exists
\(\mu_*\in\mathcal M_1(S)\) such that
\(
I_C(\mu_*)=v_C.
\)  
We first prove the lower bound in
\eqref{eq:rkhs-capacity-identity}. Let \(h\in\mathcal H_C(S)\) satisfy
\(h\ge1\) on \(S\). By \eqref{s-pd} we have
\[
\int_Sh(x)\,\mu_*(dx) = \langle h,U^{\mu_*}\rangle_{\mathcal H_C(S)}.
\]
Furthermore,
\[
\|U^{\mu_*}\|_{\mathcal H_C(S)}^{2} = I_C(\mu_*) = v_C.
\]
Therefore, by the Cauchy--Schwarz inequality,
\[
1 \le \int_Sh\,d\mu_* = \langle h,U^{\mu_*}\rangle_{\mathcal H_C(S)}
\le \|h\|_{\mathcal H_C(S)}v_C^{1/2}.
\]
and in conseqeuence
\[
\|h\|_{\mathcal H_C(S)}^{2}\ge\frac1{v_C}.
\]
Taking the infimum over all admissible \(h\) yields
\begin{equation}
  \label{011411-26}
\operatorname{Cap}_C(S)\ge\frac1{v_C}.
\end{equation}
For the reverse inequality, fix \(x\in S\), and, for
\(\varepsilon\in[0,1]\), set
\(
\mu_\varepsilon := (1-\varepsilon)\mu_*+\varepsilon\delta_x.
\)
Since \(\mu_*\) minimizes the energy,
\[
0 \le \left. \frac{d}{d\varepsilon} I_C(\mu_\varepsilon) \right|_{\varepsilon=0+}.
\]
A direct calculation gives
\[
\left.
\frac{d}{d\varepsilon} I_C(\mu_\varepsilon)\right|_{\varepsilon=0+}
= 2\bigl(U^{\mu_*}(x)-I_C(\mu_*)\bigr).
\]
Consequently,
\[
U^{\mu_*}(x)\ge I_C(\mu_*)=v_C, \qquad x\in S.
\]
Thus
\[
h_*(x):=\frac{U^{\mu_*}(x)}{v_C}, \qquad x\in S,
\]
belongs to \(\mathcal H_C(S)\) and satisfies \(h_*\ge1\) on \(S\).
Moreover,
\[
\|h_*\|_{\mathcal H_C(S)}^{2}
= \frac{\|U^{\mu_*}\|_{\mathcal H_C(S)}^{2}}{v_C^2}
= \frac{I_C(\mu_*)}{v_C^2}
=\frac1{v_C}. \]
Hence
\[
\operatorname{Cap}_C(S)\le\frac1{v_C}.
\]
Combining with \eqref{011411-26} it proves
\eqref{eq:rkhs-capacity-identity} and shows that \(h_*\) is a
minimizer. In addition, note that we have $U^{\mu_*}(x)\ge v_C$, $x\in
S$ and, since
$$
\int_S\big(U^{\mu_*}(x) - v_C\big)\mu_*(dx)=I(\mu_*)-v_C=0,
$$
we conclude that $U^{\mu_*}(x)= v_C$, for $\mu_*$ a.e. $x\in
{\rm supp}\,\mu_*$ and since the function $x\mapsto U^{\mu_*}(x)$ is
continuous, the equality holds on the entire ${\rm supp}\,\mu_*$. Therefore $\mu_*$ is an equilibrium measure in the
sense of definition.

\subsection*{Acknowledgement}

T.K acknowledges the support of the NCN
grant 2024/53/B/ST1/00286.

\end{document}